\documentclass[11pt, letterpaper]{amsart}

\usepackage{amsmath, amssymb, amsthm, tikz}
\usepackage[T1]{fontenc}
\usepackage{mlmodern}
\usepackage[
letterpaper,
margin=1in,
headheight=12pt,
headsep=16pt,
footskip=24pt
]{geometry}
\usepackage[final, protrusion=true, expansion=true]{microtype}
\usepackage{enumitem}
\usepackage{needspace}
\usepackage{etoolbox}
\usepackage{xcolor}
\usepackage{eucal}
\usepackage{pdfprivacy}

\definecolor{CitationBurgundy}{HTML}{702137}
\definecolor{LinkBlue}{HTML}{245A81}

\makeatletter
\patchcmd{\@maketitle}{\global\topskip42\p@}{\global\topskip24\p@}{}{}
\patchcmd{\@maketitle}{\dimen@34\p@}{\dimen@24\p@}{}{}
\patchcmd{\@setauthors}{\@topsep30\p@}{\@topsep22\p@}{}{}
\makeatother

\usepackage[pdfencoding=auto, psdextra]{hyperref}
\usepackage{bookmark}
\hypersetup{
	pdftitle={A bifurcation in nearly parallel G2 geometry},
	pdfauthor={Gavin Ball}
}
\hypersetup{
	colorlinks=true,
	citecolor=CitationBurgundy,
	urlcolor=LinkBlue,
	linkcolor=LinkBlue,
	filecolor=LinkBlue
}

\newtheoremstyle{statement}{4pt}{4pt}{\itshape}{}{\bfseries}{.}{.5em}{}
\theoremstyle{statement}
\newtheorem{theorem}{Theorem}[section]
\newtheorem{proposition}[theorem]{Proposition}

\newtheorem{remark}[theorem]{Remark}
\newtheorem{definition}[theorem]{Definition}
\theoremstyle{statement}
\newtheorem{lemma}[theorem]{Lemma}
\theoremstyle{plain}

\newtheoremstyle{researchquestion}{4pt}{4pt}{\normalfont}{}{\bfseries}{.}{.5em}{}
\theoremstyle{researchquestion}

\theoremstyle{plain}
\newtheorem{mainthm}{Theorem}

\newtheorem{maincor}[mainthm]{Corollary}

\setlist[itemize]{leftmargin=1.5em,labelsep=.55em, topsep=3pt,itemsep=4pt,parsep=0pt,partopsep=0pt}

\newcommand{\R}{\mathbb{R}}
\newcommand{\C}{\mathbb{C}}
\newcommand{\Z}{\mathbb{Z}}
\newcommand{\Hh}{\mathbb{H}}
\newcommand{\G}{\mathrm{G}}
\newcommand{\SU}{\mathrm{SU}}
\newcommand{\SO}{\mathrm{SO}}
\newcommand{\vol}{\operatorname{vol}}
\newcommand{\Vol}{\operatorname{Vol}}
\newcommand{\diag}{\operatorname{diag}}
\newcommand{\mean}[2][]{\mathopen{#1\langle\!#1\langle}#2\mathclose{#1\rangle\!#1\rangle}}

\usetikzlibrary{arrows.meta}
\definecolor{ink}{HTML}{2B343C}
\definecolor{axisink}{HTML}{4A545D}
\definecolor{planaxis}{HTML}{A7ADB2}
\definecolor{ground}{HTML}{F2F3F4}
\definecolor{gridlines}{HTML}{CCD0D3}
\definecolor{gridframe}{HTML}{B7BDC2}

\definecolor{outerwall}{HTML}{0072B2}
\definecolor{innerwall}{HTML}{D55E00}
\definecolor{outerface}{HTML}{56B4E9}
\definecolor{innerface}{HTML}{E69F00}
\definecolor{tangency}{HTML}{43213E}
\definecolor{chamber}{HTML}{C2E7F7}
\newcommand{\figurefont}{\rmfamily\fontsize{8.3}{9.5}\selectfont}
\tikzset{ every node/.style={text=ink,font=\figurefont,inner sep=0pt,outer sep=0pt}, base axis/.style={draw=axisink,line width=.41pt,-{Stealth[length=3.6pt,width=2.65pt]}}, section axis/.style={base axis,draw=planaxis,line width=.34pt}, outer rim/.style={draw=outerwall,line width=.99pt}, inner rim/.style={draw=innerwall,line width=.89pt,dash pattern=on 2.8pt off 1.65pt}, contact ray/.style={draw=tangency,opacity=.90,line width=.63pt,dash pattern=on 1.65pt off 1.5pt} }

\newcommand{\delarc}[4]{plot[domain=#2:#3,samples=#4,variable=\u] ({(#1)*(2*cos(\u)+cos(2*\u))},{(#1)*(2*sin(\u)-sin(2*\u))},{#1})}
\newcommand{\circarc}[4]{plot[domain=#2:#3,samples=#4,variable=\u] ({(#1)*cos(\u)},{(#1)*sin(\u)},{#1})}
\newcommand{\cpoint}[2]{({(#1)*cos(#2)},{(#1)*sin(#2)},{#1})}
\newcommand{\dpoint}[2]{({(#1)*(2*cos(#2)+cos(2*(#2)))},{(#1)*(2*sin(#2)-sin(2*(#2)))},{#1})}

\newcommand{\obliqueview}{%
	\begin{scope}
		[shift={(5.06,2.36)}]
		\begin{scope}
			[x={(-1.02cm,-.211cm)},y={(.481cm,-.447cm)},z={(0cm,2.69cm)}]
			\def\xmin{-2.55}\def\xmax{3.86}\def\ymin{-1.86}\def\ymax{2.58} \path[fill=ground]
			(\xmin,\ymin,0)--(\xmax,\ymin,0)-- (\xmax,\ymax,0)--(\xmin,\ymax,0)--cycle; \foreach
			\x in {-2,-1,0,1,2,3} \draw[gridlines,line width=.22pt] (\x,\ymin,0)--(\x,\ymax,0);
			\foreach \y in {-1,0,1,2} \draw[gridlines,line width=.22pt] (\xmin,\y,0)--(\xmax,\y,0);
			\draw[gridframe,line width=.3pt] (\xmin,\ymin,0)--(\xmax,\ymin,0)-- (\xmax,\ymax,0)--(\xmin,\ymax,0)--cycle;
			\draw[base axis] (\xmin,0,0)--(3.48,0,0) coordinate (rehead); \draw[base
			axis] (0,\ymin,0)--(0,2.17,0) coordinate (imhead);
			
			\foreach \lo/\hi/\tone in {0/120/40,120/240/70,240/360/100} \path[fill=outerface!\tone!white,fill
			opacity=.40] \delarc{1}{\lo}{\hi}{65}--(0,0,0)--cycle; \foreach \lo/\hi/\op
			in {-14.659/144.164/.30,144.164/345.341/.17} \path[fill=innerface!92!white,fill
			opacity=\op] \circarc{1}{\lo}{\hi}{65}--(0,0,0)--cycle; \foreach \angle in
			{-14.659,144.164} \draw[innerwall,opacity=.60,line width=.35pt] (0,0,0)--\cpoint{1}{\angle};
			\foreach \height in {.36,.67}{ \draw[outerwall,opacity=.38,line width=.29pt] \delarc{\height}{0}{360}{145}--cycle; \draw[innerwall,opacity=.50,line width=.3pt,dash pattern=on 1.35pt off 1.4pt] \circarc{\height}{0}{360}{95}--cycle; }
			\foreach \angle in {0,120,240} \draw[outerwall,opacity=.73,line width=.46pt]
			(0,0,0)--\dpoint{1}{\angle}; \path[fill=chamber,fill opacity=.26] \delarc{1}{0}{360}{181}--cycle;
			\draw[axisink,opacity=.62,line width=.40pt,dash pattern=on 2.0pt off 1.9pt]
			(0,0,0)--(0,0,1); \foreach \angle in {60,180,300} \draw[contact ray] (0,0,0)--\cpoint{1}{\angle};
			\draw[outer rim] \delarc{1}{0}{360}{241}--cycle; \draw[inner rim] \circarc{1}{0}{360}{145}--cycle;
			\foreach \angle in {60,180,300} \filldraw[fill=tangency,draw=white,line width=.46pt]
			\cpoint{1}{\angle} circle[radius=1.54pt]; \draw[base axis,draw=ink,line
			width=.49pt] (0,0,1)--(0,0,1.63) node[above=2pt] {$t$}; \fill[ink] (0,0,1)
			circle[radius=.94pt]; \fill[ink] (0,0,0) circle[radius=1.47pt]; \coordinate (apex)
			at (0,0,0); \coordinate (rightcusp) at (-1.5,{1.5*sqrt(3)},1);
		\end{scope}
	\end{scope}
	\node[anchor=south west,xshift=-1pt,yshift=5.2pt] at (rehead) {$\operatorname{Re}a$};
	\node[anchor=south west,xshift=1.7pt,yshift=1.3pt] at (imhead) {$\operatorname{Im}a$};
	\draw[axisink,line width=.36pt] (apex)--(6.85,3.21)--(7.47,3.21); \node[anchor=west]
	at (7.56,3.21) {Squashed $N_{1,1}$}; \node[anchor=west] at (5.35,6.73)
	{Aloff--Wallach axis}; \draw[axisink,line width=.36pt] (4.02,1.31)--(4.86,.67)--(5.48,.67);
	\node[anchor=west] at (5.57,.67) {Squashed BGM plane}; \draw[outerwall,line
	width=.36pt] (rightcusp)--++(.26,.16)--++(.26,0); \node[anchor=west,text=outerwall,xshift=1.8pt,yshift=4.55pt]
	at ([xshift=.52cm]rightcusp) {$t=t_{*}$}; }
\newcommand{\sectionview}{%
	\begin{scope}
		[shift={(12.12,4.08)}]
		\begin{scope}
			[x={(1.02cm,0cm)},y={(0cm,1.02cm)},z={(0cm,0cm)}] \path[fill=chamber]
			\delarc{1}{0}{360}{241}--cycle; \draw[section axis] (-2.14,0,0)--(3.52,0,0) node[anchor=north
			east,xshift=0pt,yshift=-3.0pt] {$\operatorname{Re}b$}; \draw[section axis] (0,-2.79,0)--(0,2.81,0)
			node[anchor=west,xshift=2.4pt] {$\operatorname{Im}b$}; \draw[outer rim]
			\delarc{1}{0}{360}{241}--cycle; \draw[inner rim] \circarc{1}{0}{360}{145}--cycle;
			\foreach \angle in {60,180,300} \filldraw[fill=tangency,draw=white,line width=.62pt]
			\cpoint{1}{\angle} circle[radius=2.25pt]; \fill[ink] (0,0,0) circle[radius=.77pt];
		\end{scope}
	\end{scope}
	\node[anchor=east] at (15.68,6.81) {$b=a/t_{*}$}; }

\newcommand{\figurekey}{%
	\begin{scope}
		[shift={(10.89,.67)}] \path[draw=outerwall!82,fill=chamber,line width=.45pt] (0,-.078)
		rectangle (.26,.078); \node[anchor=west] at (.36,0) {Four roots}; \path[draw=axisink!75,fill=white,line
		width=.45pt] (2.15,-.078) rectangle (2.41,.078); \node[anchor=west] at (2.51,0)
		{Two roots};
	\end{scope}
}

\begin{document}
	\title{A bifurcation in nearly parallel $\G_{2}$ geometry}
	
	\author{Gavin Ball}
	
	\begin{abstract}
		We study the deformations of the squashed nearly parallel $\G_{2}$-structure
		$\varphi$ on the exceptional Aloff--Wallach space $N_{1,1}$ under simultaneous
		variation of the $\G_{2}$-structure and the circle defining $N_{1,1}$ as a quotient
		of $\SU(3).$ We observe that $\varphi$ undergoes a bifurcation under a class
		of such variations. This allows us to demonstrate the existence of four
		geometrically distinct proper nearly parallel $\G_{2}$-metrics of positive
		sectional curvature on each of infinitely many Eschenburg spaces. We also obtain
		an inhomogeneous proper nearly parallel $\G_{2}$-metric of positive sectional
		curvature on the Aloff--Wallach spaces $N_{k,\ell}$ with
		$0<|k-\ell|/(k+\ell)$ sufficiently small.
	\end{abstract}
	
	\maketitle
	
	\setcounter{tocdepth}{1}
	\tableofcontents
	
	\section{Introduction}
	\label{sect:intro}
	
	A $\G_{2}$-structure on a $7$-manifold $M$ is a $3$-form
	$\varphi \in \Omega^{3}(M)$ that is pointwise equivalent to the $3$-form on
	$\mathrm{Im}\mathbb{O}\cong \R^{7}$ constructed from the multiplication table
	of the octonions. A $\G_{2}$-structure $\varphi$ on $M$ induces a Riemannian metric
	$g_{\varphi},$ an orientation $\mathrm{vol}_{\varphi},$ a Hodge star operator ${*}
	_{\varphi}$ and a $4$-form $*_{\varphi}\varphi$ on $M.$ The $\G_{2}$-structure
	$\varphi$ is said to be \emph{nearly parallel} if it satisfies the non-linear
	first-order condition
	\begin{equation}
		d \varphi = \tau *_{\varphi}\varphi
	\end{equation}
	for some non-zero $\tau \in \R.$ The metric $g_{\varphi}$ induced by a nearly
	parallel $\G_{2}$-structure has remarkable properties: it is Einstein, with
	$\mathrm{Ric}(g_{\varphi}) = \tfrac{3}{8}\tau^{2} g_{\varphi},$ and admits a
	Killing spinor.
	
	The condition that $\varphi$ be nearly parallel is equivalent to the condition
	that the $4$-form $\Psi_{C}$ on $X= M \times \R_{>0}$ defined by
	$\Psi_{C} = h^{3} dr \wedge \varphi + h^{4} *_{\varphi}\varphi$, where $h(r)=\tau
	r/4$, defines a torsion-free $\mathrm{Spin}(7)$-structure. This $\mathrm{Spin}(
	7)$-structure induces a conical metric $g_{C} = dr^{2} + h^{2} g_{\varphi}$ on
	$X,$ and nearly parallel $\G_{2}$-structures may be roughly categorized according
	to the holonomy group of $g_{C}$: if
	$\mathrm{Hol}(g_{C}) = \mathrm{Sp}(2), \mathrm{SU}(4),$ or $\mathrm{Spin}(7),$
	then $\varphi$ is said to be \emph{3-Sasakian,} \emph{Sasaki-Einstein,} or
	\emph{proper nearly parallel} respectively. These cases correspond to
	$g_{\varphi}$ having $3,$ $2,$ or $1$ linearly independent Killing spinors
	respectively \cite{Bar,FKMS}.
	
	The homogeneous proper nearly parallel $\G_{2}$-structures on compact simply connected
	$7$-manifolds have been classified by Friedrich, Kath, Moroianu and Semmelmann
	\cite{FKMS}. Among these, there are three examples where the metric
	$g_{\varphi}$ is a normal homogeneous metric:
	\begin{equation}
		\label{eq:normhomogegs}S^{7}, \qquad B = \SO(5)/\SO(3), \quad N_{1,1}= \SU(3)
		/ S^{1}_{1,1}.
	\end{equation}
	Here $B$ is the Berger space, where $\SO(3)$ acts irreducibly on $\R^{5}$. The
	metrics on $S^{7}$ and $N_{1,1}$ are obtained by squashing their homogeneous $3$-Sasakian
	metrics. On $N_{1,1}$ the squashed metric is normal homogeneous for the action
	of $\SU(3)\times\SO(3)$ \cite{Wilking}. Jentsch and Weingart \cite{JentschWeingart}
	showed that the three examples in \eqref{eq:normhomogegs} also exhaust the
	compact simply connected proper nearly parallel $\G_{2}$-structures whose
	metrics are naturally reductive.
	
	One natural approach to the construction of new nearly parallel $\G_{2}$-structures
	is to deform known structures. The study of the deformation theory of proper nearly
	parallel $\G_{2}$-structures on compact manifolds was initiated by Alexandrov and
	Semmelmann in \cite{AS}, where they identify the space of infinitesimal nearly
	parallel deformations modulo diffeomorphisms and scaling with the eigenspace
	\begin{equation*}
		\left\lbrace \gamma \in \Omega^{3}_{27}(M) \mid *_{\varphi}d \gamma = - \tau
		\gamma \right\rbrace,
	\end{equation*}
	where $\Omega^{3}_{27}(M)$ denotes the space of sections of the $\G_{2}$-invariant
	$27$-dimensional summand of $\Lambda^{3} T^{*}M.$ Alexandrov and Semmelmann
	also computed the space of first-order deformations for the normal homogeneous
	examples \eqref{eq:normhomogegs}. They show that the space of first-order
	deformations vanishes for both the squashed $7$-sphere and the Berger space, while
	the Aloff--Wallach space $N_{1,1}$ has an $8$-dimensional space of first-order deformations
	isomorphic to $\mathfrak{su}(3)$ under the action of $\SU(3).$ Later, Nagy and
	Semmelmann \cite{NS} and Dwivedi and Singhal \cite{DS} independently showed
	that all of these first-order deformations are obstructed at second order. Therefore,
	the squashed nearly parallel $\G_{2}$-structure on $N_{1,1}$ is isolated (up to
	diffeomorphism and rescaling).
	
	In this article we show that, in spite of what is written above, there \emph{is}
	a sense in which the squashed nearly parallel $\G_{2}$-structure on $N_{1,1}$ admits
	deformations. The additional ingredient is to allow the underlying topology to
	deform along with the $\G_{2}$-structure. Concretely, we think of $N_{1,1}$ as
	the leaf space of a foliation of $\SU(3)$ by circles, and we allow the foliation
	to vary. In order to make sense of this, we formulate the notion of a \emph{transverse
		nearly parallel $\G_{2}$-structure} on a corank-$7$ foliation of a $k+7$-dimensional
	manifold $P.$ Much of the standard theory of $\G_{2}$-structures carries over
	to the transverse case, as we explain in \S\ref{sect:transG2}.
	
	The circle defining the Aloff--Wallach space $N_{1,1}$ is generated by right
	multiplication by $\exp(\rho E_{8})$, $\rho\in\R$, for
	\begin{equation}
		\label{eq:AWvect}E_{8} = i\, \mathrm{diag}(1,1,-2) \in \mathfrak{su}(3).
	\end{equation}
	Let
	\begin{equation*}
		W = \left\lbrace x \in \R^{3} \mid x_{1} + x_{2} + x_{3} = 0 \right\rbrace, \quad
		s = (x, \varepsilon) \in W \times \R,
	\end{equation*}
	and let $\mathcal{F}_{s}$ be the orbit foliation of the flow on $\SU(3)$
	\begin{equation}
		\label{eq:SU3flowaction}g(\rho) = \exp(\rho A_{x}) g \exp(\rho H_{\varepsilon}
		), \:\: \text{ where }A_{x} = i \, \mathrm{diag}(x_{1},x_{2},x_{3}), \:\: H_{\varepsilon}
		= i \, \mathrm{diag}(1-\varepsilon, 1+ \varepsilon, -2).
	\end{equation}
	For $s = (0,0)$ this is the action defining $N_{1,1}.$ Let
	$\mathrm{T}^{2} < \SU(3)$ denote the diagonal maximal torus. Then $\mathrm{T}^{4}
	= \mathrm{T}^{2} \times \mathrm{T}^{2}$ acts on $\SU(3)$
	\begin{equation*}
		(t_{L}, t_{R}) \cdot g = t_{L} g t_{R}^{-1}
	\end{equation*}
	and each flow in \eqref{eq:SU3flowaction} corresponds to the action of a $1$-parameter
	subgroup of $\mathrm{T}^{4}$ on $\SU(3).$ When the flow \eqref{eq:SU3flowaction}
	is periodic and the resulting circle action is free, the leaf space of the
	foliation $\mathcal{F}_{s}$ is an Eschenburg space, a biquotient $\SU(3) \! \mathbin
	{/\!\!/}\! S^{1}$ \cite{Eschenburg}.
	
	We seek $\mathrm{T}^{4}$-invariant solutions of the transverse nearly parallel
	$\G_{2}$ system on $\mathcal{F}_{s}$ for $s$ small. For $s=(0,\varepsilon),$
	the flow acts by right translations and admits a homogeneous solution
	\cite{CMS,CGLP}. For $s=(x,0),$ a solution is obtained by squashing a family of
	$3$-Sasakian structures arising from $3$-Sasakian reduction of $S^{11}$ \cite{BGM,FKMS}.
	Both families pass through the squashed structure on $N_{1,1}$ at $s=(0,0)$. In
	addition to these known families of solutions, we find that when the
	underlying foliation is allowed to vary, the squashed nearly parallel $\G_{2}$-structure
	on $N_{1,1}$ undergoes bifurcation. To describe this, note that the $\mathrm{T}
	^{4}$-invariant infinitesimal deformations at $s=0$ correspond to the diagonal
	matrices $\mathfrak{t}^{2} < \mathfrak{su}(3)$, which we identify with $W$ by
	writing them as $i\,\mathrm{diag}(u_{1},u_{2},u_{3})$. Using Lyapunov--Schmidt
	reduction, we obtain a function on a neighbourhood of the origin in $W$ whose critical
	points give the nearby solutions for each $s$.
	
	To state the result, write
	\begin{equation*}
		a=\frac{x_{1}}{2}+\frac{i(x_{2}-x_{3})}{2\sqrt{3}}, \quad t=\frac{95}{1452}\,
		\varepsilon^{2}, \quad \mathcal{D}=\{\mathrm{tr}\,U\mid U\in\SU(3)\}\subset\mathbb{C}
		.
	\end{equation*}
	The boundary of $\mathcal{D}$ is a deltoid. We count solutions to the transverse
	nearly parallel system \eqref{eq:transNPeqn} in a local slice for the action
	of foliation-preserving diffeomorphisms (see Proposition \ref{prop:sliceprop}).
	The reference $4$-form $\chi_{s}$ through which the slice is taken is chosen to
	agree with the $4$-forms of the known solutions on the axes $s=(0,\varepsilon)$
	and $s=(x,0).$
	
	\begin{mainthm}
		\label{thm:bifurcation} Fix a constant $\tau.$ In a fixed neighbourhood of of
		the squashed nearly parallel $\G_{2}$-structure on $N_{1,1}$, consider the
		transverse nearly parallel $\G_{2}$-structures on $(\SU(3),\mathcal{F}_{s})$
		whose dual $4$-forms lie in the $\mathrm{T}^{4}$-invariant slice through
		$\chi_{s}$.
		\begin{enumerate}
			\item At $s=0$ the squashed structure is isolated. For every sufficiently
			small $s \neq 0$ there are at least two transverse nearly parallel
			$\G_{2}$-structures on $(\SU(3),\mathcal{F}_{s})$. After identifying the
			normal bundle of $\mathcal{F}_{s}$ with that of $\mathcal{F}_{0}$, their
			dual $4$-forms $\psi$ satisfy
			\begin{equation*}
				\|\psi-\chi_{s}\|_{C^m}\leq C_{m}(|x|+\varepsilon^{2}),\qquad m\ge0.
			\end{equation*}
			In particular, these structures converge smoothly on transverse discs to
			the squashed structure as $s \to 0$.
			
			\item Let $K$ be a compact subset of $\mathbb{C}\setminus(\partial\mathcal{D}
			\cup S^{1})$. For all sufficiently small $t>0$ with $a/t\in K$, there are
			exactly four transverse nearly parallel $\G_{2}$-structures on $(\SU(3),\mathcal{F}
			_{s})$ in the slice if $a/t\in\mathrm{int}\,\mathcal{D}$ and exactly two
			if $a/t\notin\mathcal{D}$.
			
			\item There is a constant $c>0$ such that, for all sufficiently small $s$
			with $a\ne0$ and $0\le t\le c|a|$, there are exactly two transverse nearly
			parallel $\G_{2}$-structures on $(\SU(3),\mathcal{F}_{s})$ in the slice.
		\end{enumerate}
	\end{mainthm}
	
	This result gives distinct transverse nearly parallel $\G_{2}$-structures on a
	fixed $\mathcal{F}_{s}$, but a priori it is possible that they induce
	isometric metrics. A more detailed study of their geometry yields the following
	results in the case where the flow generates a free circle action.
	
	\begin{maincor}
		\label{cor:eschenburg} There are infinitely many Eschenburg spaces of distinct
		homotopy types, each carrying four proper nearly parallel $\G_{2}$-metrics
		of positive sectional curvature. On each space the four metrics have distinct
		volumes at fixed Einstein constant, connected isometry group
		$\mathrm{T}^{3}$, and cohomogeneity four.
	\end{maincor}
	
	The four metrics in Corollary~\ref{cor:eschenburg} belong to different connected components of the unit-volume Einstein moduli space (after rescaling). Positivity of sectional curvature and properness follow from smooth local convergence to the positively curved squashed metric on $N_{1,1}$ \cite{Puttmann,Wilking}. The circle weights can be chosen so that none of the
	spaces is homotopy equivalent to a compact homogeneous space.
	
	On the axis $s=(0,\varepsilon)$ the flow $g(\rho)$ acts by right translations.
	For relatively prime positive integers $k,\ell$, the choice
	$\varepsilon=(\ell-k)/(k+\ell)$ gives a circle action with weights
	$(k,\ell,-k-\ell)$, so the quotient is the Aloff--Wallach space
	$N_{k,\ell}\cong \SU(3)/\mathrm{S}^{1}_{k,\ell}$ \cite{AW}. For $\varepsilon \neq
	0$ sufficiently small there are four solutions in the slice. One gives a
	homogeneous metric, and the left Weyl group permutes the other three transitively.
	
	\begin{maincor}
		\label{cor:aloffwallach} Let $k,\ell$ be distinct relatively prime positive integers.
		For $(k,\ell)$ with $|k-\ell|/(k+\ell)$ sufficiently small, the Aloff--Wallach
		space $N_{k,\ell}$ admits an inhomogeneous proper nearly parallel $\G_{2}$-metric
		of positive sectional curvature and with cohomogeneity two under the action of
		$\mathrm{U}(2) \times \mathrm{S}^{1}$.
	\end{maincor}
	
	In particular, for all sufficiently large $n$, the Aloff--Wallach space $N_{n,n+1}$
	admits at least three proper nearly parallel $\G_{2}$-metrics up to isometry and
	rescaling. Two are homogeneous, and the third is the metric of Corollary~\ref{cor:aloffwallach}.
	This phenomenon, wherein a homogeneous $7$-manifold admits both homogeneous and
	inhomogeneous nearly parallel $\G_{2}$-structures, is also observed on the
	Berger space $B = \SO(5)/\SO(3),$ on which Salamon and Singhal
	\cite{SalamonSinghal} recently constructed a nearly parallel $\G_{2}$-structure
	of cohomogeneity one.
	
	\subsection*{AI declaration}
	The central idea behind the results in this paper (to wit, pairing
	deformations of a geometric structure with deformations of a foliation) is due
	to the author, without AI assistance. Furthermore, the calculations on
	$\SU(3)$ proving the main results were first done independently by the author (using
	the computer algebra system Maple). AI assistance was used to help in drafting
	the article, creating figures, and checking proofs for correctness.
	
	This work was supported in part by OpenAI through the provision of a ChatGPT Pro
	subscription under the ChatGPT for Academic Researchers program.
	
	\section{\texorpdfstring{Transverse $\G_{2}$ geometry}{Transverse G2 geometry}}
	\label{sect:transG2}
	
	Let $\mathcal{F}$ be an oriented foliation of codimension $7$ on a closed
	oriented manifold $P.$ Let $Q = TP/T\mathcal{F}$ denote the normal bundle of
	the foliation. Let $\Omega^{\bullet}_{B}(P,\mathcal{F}), d_{B}$ denote the complex
	of basic differential forms for $\mathcal{F}$:
	\begin{equation*}
		\begin{aligned}
			\Omega_{B}^{j}(P,\mathcal{F}) = & \left\lbrace \beta \in \Omega^{j}(P) \mid X \lrcorner \beta = \mathcal{L}_{X} \beta = 0 \text{ for all }X \in \Gamma(T \mathcal{F}) \right\rbrace, \\
			d_{B}                           & : \Omega^{j}_{B}(P,\mathcal{F}) \to \Omega_{B}^{j+1}(P,\mathcal{F}), \quad d_{B} \beta = d \beta.
		\end{aligned}
	\end{equation*}
	
	\begin{definition}
		\label{defn:transNPG2} A \emph{transverse $\G_{2}$-structure} on
		$(P,\mathcal{F})$ is a basic $3$-form
		$\varphi \in \Omega^{3}_{B}(P,\mathcal{F})$ which is positive on each fibre
		of the vector bundle $Q \to P.$ A transverse $\G_{2}$-structure is called
		\emph{nearly parallel} if it satisfies
		\begin{equation}
			\label{eq:transNPeqn}d_{B} \varphi = \tau \, \psi,
		\end{equation}
		for some nonzero $\tau \in \R$, where $\psi$ is the $4$-form
		$\psi = *_{\varphi}\varphi \in \Omega^{4}_{B}(P,\mathcal{F}).$
	\end{definition}
	
	If the leaf space of $\mathcal{F}$ is a smooth $7$-manifold $M$, then a transverse
	nearly parallel $\G_{2}$-structure is simply the pullback of an ordinary nearly
	parallel $\G_{2}$-structure along the submersion $P \to M.$ More generally, a
	transverse nearly parallel $\G_{2}$-structure on $(P,\mathcal{F})$ defines an
	ordinary nearly parallel $\G_{2}$-structure on any transverse disc, i.e., on any
	embedded $7$-disc $D\subset P$ such that $TP|_{D}=TD\oplus T\mathcal{F}|_{D}$.
	Therefore, the local aspects of the theory of transverse nearly parallel $\G_{2}$-structures
	exactly mirror those of ordinary nearly parallel $\G_{2}$-structures.
	
	Transverse torsion-free $\G_{2}$-structures, i.e., those satisfying
	$d_{B}\varphi=d_{B}\psi=0$, have also been considered by Moriyama \cite{Moriyama1,Moriyama2}
	in the context of his deformation theory of transverse calibrations.
	
	\subsection{The Hitchin functional}
	\label{ssect:hitchinfunc}
	
	Hitchin \cite{Hitchin} gave a variational formulation of the nearly parallel
	condition on a $7$-manifold $M$. For a prescribed constant $\tau \neq 0$, the
	critical points of the functional
	\begin{equation}
		\label{eq:smoothHitchin}\mathcal{H}_{M}(\psi) =4\int_{M}\mathrm{vol}_{\psi}-\frac{\tau}{2}
		\int_{M}\alpha\wedge\psi, \qquad \psi=d\alpha>0
	\end{equation}
	are the Hodge duals $\psi = *_{\varphi}\varphi$ with $\varphi$ nearly parallel
	(for this value of $\tau$). Here $\psi$ ranges over the positive exact $4$-forms
	and $\alpha$ is any primitive of $\psi$. The Hessian of this functional was
	studied further by Sol\'e-Farr\'e \cite{Sole}.
	
	Extending the Hitchin functional \eqref{eq:smoothHitchin} to the transverse setting
	requires a choice of transverse integral
	\begin{equation*}
		I : \Omega^{7}_{B}(P,\mathcal{F}) \to \R.
	\end{equation*}
	We require $I$ to be linear, strictly positive on non-zero nonnegative basic
	$7$-forms, and to satisfy Stokes's theorem, $I(d_{B}\eta)=0$ for
	$\eta\in\Omega^{6}_{B}(P,\mathcal{F})$. In our setting, existence of such an
	integral is straightforward and will be shown in \S\ref{ssect:LSred}.
	
	\begin{definition}
		Fix a constant $\tau \neq 0,$ a transverse orientation, and a transverse
		integration $I$ as above. Let
		\begin{equation*}
			\mathcal{U}_{\mathcal{F}}= \left\lbrace \psi \in d_{B} \Omega_{B}^{3}(P,\mathcal{F}
			) \mid \psi \text{ is positive }\right\rbrace.
		\end{equation*}
		For $\psi \in \mathcal{U}_{\mathcal{F}}$ denote the $3$-form $\varphi$ satisfying
		$\psi = *_{\varphi}\varphi$ by $\Theta(\psi)$ and the volume form of the induced
		metric by $\mathrm{vol}_{\psi}.$ The \emph{transverse Hitchin functional} is
		\begin{equation*}
			\mathcal{H}_{\mathcal{F}}: \mathcal{U}_{\mathcal{F}}\to \R, \quad \mathcal{H}
			_{\mathcal{F}}(\psi) = I(4 \, \mathrm{vol}_{\psi}- \tfrac{1}{2}\tau \alpha
			\wedge \psi),
		\end{equation*}
		where $\alpha \in \Omega^{3}_{B}(P,\mathcal{F})$ is any primitive for
		$\psi,$ $\psi = d_{B} \alpha.$
	\end{definition}
	Repeating Hitchin's calculation in \cite{Hitchin} shows that the derivative of
	$\mathcal{H}_{\mathcal{F}}$ satisfies
	\begin{equation*}
		D \mathcal{H}_{\mathcal{F}}(\psi)[d_{B} \beta] = I \left( \beta \wedge \left(
		d_{B} \Theta(\psi) - \tau \psi \right) \right), \quad \beta \in \Omega^{3}_{B}
		(P, \mathcal{F}),
	\end{equation*}
	so the critical points of $\mathcal{H}_{\mathcal{F}}$ are precisely the dual $4$-forms
	of transverse nearly parallel $\G_{2}$-structures (for this particular value
	of $\tau$). For later use, note that at a critical point $\psi,$ we have
	\begin{equation}
		\label{ann:H-volume}\mathcal{H}_{\mathcal{F}}(\psi) = \tfrac{1}{2}I \left( \mathrm{vol}
		_{\psi}\right).
	\end{equation}
	
	\subsection{Action by diffeomorphisms}
	\label{ssect:diffeo}
	
	Let $\mathrm{Diff}^{0}_{\mathcal{F}}(P)$ be the identity component of the group
	of diffeomorphisms of $P$ preserving the foliation $\mathcal{F}.$ This group acts
	on $\mathcal{U}_{\mathcal{F}}$ by pullback and preserves the transverse Hitchin
	functional $\mathcal{H}_{\mathcal{F}}: \mathcal{U}_{\mathcal{F}}\to \R.$
	
	A vector field $\widetilde{Y}\in \mathcal{X}(P)$ generating an element of
	$\mathrm{Diff}^{0}_{\mathcal{F}}(P)$ induces a \emph{basic normal field} $Y \in
	\Gamma(Q),$ a section of $Q$ which is represented in a foliation chart by an expression
	solely in the transverse coordinates. Write $\Gamma_{B}(Q)$ for the space of
	such basic normal fields. Differentiating the pullback action of $\mathrm{Diff}
	^{0}_{\mathcal{F}}(P)$ at a closed positive basic $4$-form $\chi$ gives an operator
	\begin{equation*}
		D_{\chi}: \Gamma_{B}(Q) \to d_{B} \Omega^{3}_{B}(P,\mathcal{F}), \quad D_{\chi}
		Y = d_{B}( Y \lrcorner \chi).
	\end{equation*}
	Taking adjoints with respect to the $L^{2}$ pairing on basic forms determined by
	$g_{\chi}$ and $I,$ set
	\begin{equation*}
		\mathfrak{k}_{\chi} = \ker D_{\chi}, \quad Z_{\chi}= d_{B} \Omega^{3}_{B}(P,\mathcal{F}
		) \cap \ker D_{\chi}^{*}.
	\end{equation*}
	The following result, an analogue of Ebin's slice theorem \cite{Ebin}, gives a
	local slice for the pullback action of $\mathrm{Diff}^{0}_{\mathcal{F}}(P)$ at
	$\chi.$ A similar argument appears in the deformation theory of transverse calibrations
	developed by Moriyama \cite[Lemma 5.2]{Moriyama2}.
	
	\begin{proposition}
		\label{prop:sliceprop} Let $\chi$ be a closed positive basic $4$-form for $(P
		,\mathcal{F}).$ Choose a bundle-like metric on $P$ agreeing with $g_{\chi}$ on
		the normal bundle $Q.$ For a small basic normal field $Y \in \Gamma_{B}(Q),$
		let $E_{Y}$ denote the pointwise exponential map of its horizontal lift to $P
		,$ which acts by the exponential of $Y$ on transverse discs. There exist
		neighbourhoods $U$ of $0 \in \mathfrak{k}^{\perp}_{\chi} < \Gamma_{B}(Q)$
		and $S$ of $\chi \in \chi + Z_{\chi}$ such that the map
		\begin{equation}
			\label{eq:sliceforward}U \times S \to \chi + d_{B} \Omega^{3}_{B}, \quad (Y
			, \sigma) \mapsto (E_{Y}^{-1})^{*} \sigma
		\end{equation}
		is a homeomorphism onto a neighbourhood of $\chi$ in the smooth topology. If
		$f \in \mathrm{Diff}^{0}_{\mathcal{F}}(P)$ is sufficiently close to the identity
		and $f^{*} \sigma' = \sigma$ for $\sigma, \sigma' \in S,$ then $f^{*} \chi =
		\chi.$
	\end{proposition}
	
	\begin{proof}
		Given $\beta$ near $\chi$ with $[\beta] = [\chi] \in H^{4}_{B}(P,\mathcal{F})$,
		we look for $Y$ orthogonal to $\mathfrak{k}_{\chi}$ satisfying
		\begin{equation}
			\label{eq:slicecondition}D_{\chi}^{*}(E_{Y}^{*}\beta-\chi)=0.
		\end{equation}
		The derivative in $Y$ at $(0,\chi)$ is $D_{\chi}^{*}D_{\chi}$, which has positive-definite
		transverse symbol. Indeed, if $\xi$ is a unit transverse covector, the
		symbol of $D_{\chi}$ satisfies
		\begin{equation*}
			|\xi\wedge(Y\lrcorner\chi)|^{2}=2|Y|^{2}+2\xi(Y)^{2}.
		\end{equation*}
		Basic elliptic theory \cite{ElKacimi} thus gives an inverse for
		$D_{\chi}^{*}D_{\chi}$ on $\mathfrak{k}_{\chi}^{\perp}$. The implicit function
		theorem in Sobolev spaces and elliptic regularity imply the existence of a unique,
		smooth, small $Y$ satisfying \eqref{eq:slicecondition} and depending smoothly
		on $\beta$. The map $\beta \mapsto (Y,E_{Y}^{*}\beta)$ is thus a local inverse
		to \eqref{eq:sliceforward}. Moreover, we may take the neighbourhood $S$ to
		be invariant under the stabilizer of $\chi$ in
		$\mathrm{Diff}^{0}_{\mathcal{F}}(P)$ since this group acts by transverse
		isometries and preserves $Z_{\chi}.$
		
		Finally, suppose $f \in \mathrm{Diff}^{0}_{\mathcal{F}}(P)$ is sufficiently
		close to the identity and $f^{*} \sigma' = \sigma$ for
		$\sigma, \sigma' \in S.$ Factor $f$ as $E_{Y}\circ a$, where $a$ preserves $\chi$
		and $Y\perp\mathfrak{k}_{\chi}$. This factorization follows by projecting
		the transverse logarithm onto $\mathfrak{k}_{\chi}$ and applying the finite-dimensional
		implicit function theorem. Invariance of $S$ under the stabilizer of $\chi$ gives
		$E_{Y}^{*}\sigma'=(a^{-1})^{*}\sigma\in S$ and uniqueness in \eqref{eq:slicecondition}
		implies $Y = 0,$ so $f^{*} \chi = \chi$.
	\end{proof}
	
	\subsection{Lyapunov--Schmidt reduction}
	\label{ssect:LSred}
	
	Let $\psi$ be the dual $4$-form of a transverse nearly parallel $\G_{2}$-structure
	for $(P,\mathcal{F}).$ Adapting the calculations of Sol\'e-Farr\'e \cite{Sole}
	to this setting, one can show that at $\psi$ the Hessian (with respect to the
	$L^{2}$-pairing) of the Hitchin functional $\mathcal{H}_{\mathcal{F}}$ restricted
	to the slice $\psi+Z_{\psi}$ of Proposition \ref{prop:sliceprop} is a self-adjoint
	operator
	\begin{equation*}
		\begin{aligned}
			L_{\psi}:    & \: Z_{\psi} \to Z_{\psi},                                                                    \\
			L_{\psi} \Xi & = \Pi_{\psi} *_{\varphi}\left( D \Theta_{\psi}[\Xi] - \tau d_{B}^{*}G_{\psi}^{4}\Xi \right),
		\end{aligned}
	\end{equation*}
	where $\Pi_{\psi}$ is the $L^{2}$-orthogonal projection onto $Z_{\psi}$, and
	$G_{\psi}^{4}$ is the Green's operator for the Laplacian on $4$-forms. This operator
	$L_{\psi}$ has order zero, and its transverse principal symbol on the slice
	has eigenvalues $+1$ and $-1$. Thus $K=\ker L_{\psi}$ is finite-dimensional and
	$L_{\psi}$ is invertible on $Z_{\psi}\cap K^{\perp}$. This is then an
	appropriate setting to use Lyapunov--Schmidt reduction \cite{Kielhofer} to describe
	the nearby transverse nearly parallel $\G_{2}$-structures on a fixed $(P,\mathcal{F}
	)$ in the slice $\psi+Z_{\psi}$ as the critical points of a function on a neighbourhood
	of $0$ in $K$.
	
	In our intended application, however, the foliation itself depends on a parameter
	$s \in \R^{d}$, so the space of basic forms can then change with $s$, since the
	dimension of the closure of a leaf can change. This presents a difficulty for
	Lyapunov--Schmidt reduction because, in order to apply the implicit function
	theorem with $s$ as a parameter, we need to write the critical point equations
	for nearby values of $s$ on a fixed space. We overcome this difficulty by
	restricting to basic forms invariant under a fixed compact group.
	
	Suppose a compact connected group $\G$ acts on $P^{k+7}$. For $s$ in a ball $B$
	around $0$ in $\R^{d}$, suppose $\mathcal{F}_{s}$ is generated by $k$
	everywhere linearly independent vector fields $X_{s,1},\ldots,X_{s,k}$ arising
	from a smooth family of elements in the centre of the Lie algebra of $\G$. Orient
	the leaves of $\mathcal{F}_{s}$ by $X_{s,1}, \ldots, X_{s,k}$ and use the induced
	transverse orientation.
	
	A $\G$-invariant differential form on $P$ is basic precisely when its contractions
	with the $X_{s,i}$ vanish. Let $(\mathcal{B}^{\bullet}_{s},d_{s})$ denote the
	complex of $\G$-invariant basic forms on $P$:
	\begin{equation*}
		\mathcal{B}_{s}^{j} = \Omega^{j}_{B}(P,\mathcal{F}_{s})^{\G}, \qquad d_{s}=d|
		_{\mathcal{B}_s^j}: \mathcal{B}_{s}^{j} \to \mathcal{B}_{s}^{j+1}.
	\end{equation*}
	Choose $\G$-invariant $1$-forms $\theta_{s}^{i}$, smooth in $s$, with $\theta_{s}
	^{i}(X_{s,j})=\delta^{i}_{j}$. The formula
	\begin{equation*}
		I_{s}(\nu)=\int_{P}\theta_{s}^{1}\wedge\cdots\wedge\theta_{s}^{k}\wedge\nu
	\end{equation*}
	then defines a transverse integral satisfying the condition required in \S\ref{ssect:hitchinfunc}.
	Write $\mathcal{H}_{s}$ for the corresponding transverse Hitchin functional, with
	$\tau$ fixed.
	
	Let $\chi_{s}\in d_{s}\mathcal{B}_{s}^{3}$ be a smooth family of positive reference
	$4$-forms, and suppose $d_{0}\Theta(\chi_{0})=\tau\chi_{0}$, so $\chi_{0}$ arises
	from a transverse nearly parallel $\G_{2}$-structure. Let
	$Q_{s} = TP/T\mathcal{F}_{s}$ and write $\mathcal{N}_{s}=\Gamma(Q_{s})^{\G}$
	for the space of $\G$-invariant normal fields. Such fields are automatically basic.
	Let
	\begin{equation*}
		D_{s}: \mathcal{N}_{s} \to d_{s} \mathcal{B}_{s}^{3}, \quad D_{s} Y=d_{s}(Y \lrcorner
		\chi_{s})
	\end{equation*}
	be the restriction of the operator $D_{\chi_s}$ of \S\ref{ssect:diffeo} to $\mathcal{N}
	_{s}$, and set $Z_{s}=d_{s}\mathcal{B}_{s}^{3}\cap\ker D_{s}^{*}$. Write $\langle
	\cdot,\cdot\rangle_{s}$ for the $L^{2}$-pairing induced by $\chi_{s}$ and $I_{s}$.
	For $\Xi\in Z_{s}$ with $\chi_{s}+\Xi$ positive, define the slice gradient $F_{s}
	(\Xi)\in Z_{s}$ and Hessian $L_{s}$ of the Hitchin functional by
	\begin{equation*}
		\langle F_{s}(\Xi), \Xi' \rangle_{s} = D \mathcal{H}_{s} (\chi_{s}+\Xi)[\Xi']
		\quad (\Xi'\in Z_{s}), \:\: \quad L_{s}=DF_{s}(0).
	\end{equation*}
	
	The following result carries out Lyapunov--Schmidt reduction in this set-up.
	
	\begin{theorem}
		\label{thm:transverseLS} In the setting above, suppose that
		\begin{equation}
			\label{eq:constdimhyp}\dim H^{4}(\mathcal{B}_{s}^{\bullet},d_{s}) \quad \text{
				and }\quad \dim\ker D_{s}
		\end{equation}
		are constant for $s$ near $0$. Choose $\delta>0$ so that $[-\delta,\delta]$ contains
		no non-zero spectrum of $L_{0}$. After possibly shrinking $B \subset \R^{d}$,
		the spectral subspaces $V_{s}$ of $L_{s}$ for $(-\delta,\delta)$ form a smooth
		vector bundle $V\to B$ of rank $\dim\ker L_{0}$, with $V_{0}=\ker L_{0}$. Let
		$p_{s}$ denote the orthogonal projection from the $L^{2}$-closure of $Z_{s}$
		to $V_{s}.$
		
		There is a neighbourhood $U_{s}$ of $0$ in $V_{s}$ and a unique small map
		$w_{s}: U_{s} \to Z_{s} \cap V_{s}^{\perp}$ with
		\begin{equation*}
			(1 - p_{s}) F_{s}(\Psi + w_{s}(\Psi))=0,
		\end{equation*}
		depending smoothly on $(s,\Psi)$. The critical points of the function
		\begin{equation*}
			e_{s}:U_{s} \to \R,\qquad e_{s}(\Psi)=\mathcal{H}_{s}(\chi_{s}+\Psi+w_{s}(\Psi
			))
		\end{equation*}
		correspond bijectively under the map $\Psi\mapsto\chi_{s}+\Psi+w_{s}(\Psi)$ to
		the nearby $\G$-invariant transverse nearly parallel $4$-forms of scalar torsion
		$\tau$ in the slice through $\chi_{s}$.
	\end{theorem}
	
	\begin{proof}
		Pick an auxiliary $\G$-invariant metric on $P$ and let $E=(T\mathcal{F}_{0})^{\perp}$.
		For $s$ small, $E$ is complementary to $T\mathcal{F}_{s}$. Let
		$q_{s}:TP\to E$ be projection along $T\mathcal{F}_{s}$. A horizontal form for
		$\mathcal{F}_{s}$ is determined by its restriction to $E$, so the map
		\begin{equation*}
			\Phi_{s}:\mathcal{B}_{0}^{j} \to \mathcal{B}_{s}^{j}, \quad \Phi_{s}\beta=q
			_{s}^{*}(\beta|_{E})
		\end{equation*}
		identifies the spaces of invariant basic forms for $\mathcal{F}_{0}$ and
		$\mathcal{F}_{s}$. Similarly, each normal bundle $Q_{s}$ may be identified
		with $E$.
		
		Consider the Hodge Laplacian on $4$-forms and the normal operator of $D_{s}$,
		\begin{equation*}
			\Delta_{s,4}= d_{s} d_{s}^{*} + d_{s}^{*} d_{s}: \mathcal{B}_{s}^{4} \to \mathcal{B}
			_{s}^{4}, \quad D_{s}^{*}D_{s}: \mathcal{N}_{s} \to \mathcal{N}_{s}.
		\end{equation*}
		We wish to extend these to elliptic operators on $P$. To do this, write $d_{H,s}
		\beta=q_{s}^{*}((d\beta)|_{E})$ for the horizontal differential and $D_{H,s}Y
		=d_{H,s}(Y\lrcorner\chi_{s})$. The elliptic extensions are
		\begin{equation*}
			\begin{aligned}
				\widetilde\Delta_{s,4} & =d_{H,s}d_{H,s}^{*}+d_{H,s}^{*}d_{H,s}-\sum_{i=1}^{k}\mathcal{L}_{X_{s,i}}^{2} &  & \text{on }\Gamma(\Lambda^{4} Q_{s}^{*}), \\
				\widetilde A_{s}       & =D_{H,s}^{*}D_{H,s}-\sum_{i=1}^{k}\mathcal{L}_{X_{s,i}}^{2}                    &  & \text{on }\Gamma(Q_{s}),
			\end{aligned}
		\end{equation*}
		where adjoints are taken using the metrics induced by $\chi_{s}$ and the
		volume form
		$\theta_{s}^{1}\wedge\cdots\wedge\theta_{s}^{k}\wedge\mathrm{vol}_{\chi_s}$.
		The constant-dimension hypotheses (\ref{eq:constdimhyp}) imply the existence
		of smoothly varying Green's operators $G_{s}^{4}$ for $\Delta_{s,4}$ and $G_{s}
		^{Q}$ for $D_{s}^{*}D_{s}$ on the invariant spaces. In particular, the orthogonal
		projection onto the tangent space of the slice is given by
		\begin{equation*}
			\Pi_{s}: \mathcal{B}_{s}^{4} \to Z_{s}, \quad \Pi_{s}= d_{s} d_{s}^{*} G_{s}
			^{4} - D_{s} G_{s}^{Q} D_{s}^{*}.
		\end{equation*}
		The first term projects onto the exact forms and the second onto the infinitesimal
		pullbacks, which are themselves exact. The projections $\Pi_{s}$ smoothly identify
		the nearby slice spaces via the isomorphisms $\Pi_{s}|_{Z_0}:Z_{0}\to Z_{s}$.
		Since the coexact primitive $d_{s}^{*}G_{s}^{4}$ also varies smoothly, the slice
		gradients and their linearizations $L_{s}$ vary smoothly in these identifications.
		Taking $p_{s}$ to be the spectral projection of $L_{s}$ associated to the
		interval $(-\delta,\delta)$ and $V_{s}$ to be its image proves the first
		part of the result.
		
		For each $s$, the spectral projection $p_{s}$ gives an $L^{2}$-orthogonal splitting
		\begin{equation*}
			Z_{s} = V_{s} \oplus( Z_{s} \cap V_{s}^{\perp}).
		\end{equation*}
		Accordingly, a variation $\Xi\in Z_{s}$ splits as $\Xi=\Psi+\Psi^{\perp}$, where
		$\Psi=p_{s} \Xi\in V_{s}$ and $\Psi^{\perp}=(1-p_{s})\Xi\in Z_{s}\cap V_{s}^{\perp}$.
		The derivative in $\Psi^{\perp}$ of $(1-p_{s})F_{s}(\Psi+\Psi^{\perp})$ at
		$(s,\Psi,\Psi^{\perp})=(0,0,0)$ is the restriction of $L_{0}$ to
		$Z_{0}\cap V_{0}^{\perp}$. On this space the Hessian $L_{0}$ is invertible by
		construction, since $V_{0}=\ker L_{0}$. The implicit function theorem in a $H
		^{m}$ completion, with $m>\dim(P)/2+3$, therefore implies the existence of a
		unique small solution $\Psi^{\perp}=w_{s}(\Psi)$ depending smoothly on $(s,\Psi
		)$. These solutions are smooth by elliptic regularity for the equation on
		the slice, since $F_{s}(\Psi+w_{s}(\Psi))$ lies in the space $V_{s}$ of smooth
		eigenforms.
		
		For fixed $s$, let $e_{s}(\Psi)=\mathcal{H}_{s}(\chi_{s}+\Psi+w_{s}(\Psi))$
		(this is the \emph{reduced function} in the Lyapunov--Schmidt terminology).
		Differentiating $e_{s}$ in the direction $\Psi'\in V_{s}$ gives
		\begin{equation*}
			de_{s}(\Psi)[\Psi'] =\left\langle F_{s}(\Psi+w_{s}(\Psi)),\,\Psi'+dw_{s}(\Psi
			)[\Psi']\right\rangle_{s} =\left\langle F_{s}(\Psi+w_{s}(\Psi)),\,\Psi'\right
			\rangle_{s}.
		\end{equation*}
		The last equality follows because $F_{s}(\Psi+w_{s}(\Psi))\in V_{s}$ by the
		equation defining $w_{s}$, while $dw_{s}(\Psi)[\Psi']\in V_{s}^{\perp}$.
		Thus $\Psi$ is a critical point of $e_{s}$ precisely when
		$F_{s}(\Psi+w_{s}(\Psi))=0$. Suppose this is the case and put $\psi=\chi_{s}+
		\Psi+w_{s}(\Psi)$. Since $\dim\ker D_{s}$ is constant, $D_{s}^{*}D_{s}$ is uniformly
		invertible on $(\ker D_{s})^{\perp}$ for small $s$, and hence so is
		$D_{s}^{*}D_{\psi}$ for $\psi$ sufficiently close to $\chi_{s}$. Thus every invariant
		exact variation is the sum of a variation in $Z_{s}$ and an infinitesimal pullback
		of $\psi$. By diffeomorphism invariance, $\psi$ is therefore a critical point
		of $\mathcal{H}_{s}$ restricted to the invariant forms, and hence a critical
		point of $\mathcal{H}_{s}$ by the principle of symmetric criticality
		\cite{Palais}.
	\end{proof}
	
	\section{\texorpdfstring{Calculations on $\SU(3)$}{Calculations on SU(3)}}
	\label{sect:SU3}
	
	We now apply the set-up of \S\ref{sect:transG2} to the specific case of foliations
	of $\SU(3)$ by $1$-parameter subgroups of $\mathrm{T}^{4} = \mathrm{T}^{2} \times
	\mathrm{T}^{2}$ acting on the left and right via
	\begin{equation*}
		(t_{L}, t_{R}) \cdot g = t_{L} g t_{R}^{-1}.
	\end{equation*}
	
	In the notation of \S\ref{ssect:LSred} we take $P=\SU(3)$, $\G=\mathrm{T}^{4}$
	and $k=1$.
	
	\subsection{\texorpdfstring{Invariant forms on $N_{1,1}$}{Invariant forms on N(1,1)}}
	\label{ssect:movingframesbiquot}
	
	Let $\mu$ denote the (left-invariant) Maurer--Cartan form on $\SU(3),$
	\begin{equation*}
		\mu =
		\begin{bmatrix}
			i(\alpha_{1} + \alpha_{8}) & \zeta_{1}                   & \overline{\zeta_2} \\
			- \overline{\zeta_1}       & i(-\alpha_{1} + \alpha_{8}) & \zeta_{3}          \\
			-{\zeta_2}                 & - \overline{\zeta_3}        & - 2i \alpha_{8}
		\end{bmatrix}, \quad \zeta_{j} = \alpha_{2j}+ i \alpha_{2j+1},
	\end{equation*}
	and define the basis $(E_{a})$ for $\mathfrak{su}(3)$ by $\mu = \sum_{a} E_{a}
	\alpha_{a}.$ In particular, $E_{1}=i\diag(1,-1,0)$ and $E_{8}=i\diag(1,1,-2)$
	span the Lie algebra $\mathfrak{t}^{2} < \mathfrak{su}(3)$ of the standard
	diagonal maximal torus $\mathrm{T}^{2} < \SU(3).$ We write $E_{a}$ also for
	the left-invariant field $g\mapsto gE_{a}$.
	
	The \emph{exceptional Aloff--Wallach space $N = N_{1,1}$} is the quotient of $\SU
	(3)$ by the right action of the circle subgroup $S^{1}_{1,1}$ generated by $E_{8}
	.$ Let $\pi: \SU(3) \to N$ denote the quotient map. The form
	$\theta = \alpha_{8}$ furnishes a connection for the circle bundle
	$\SU(3) \to N_{1,1}$ with curvature $\Omega\in\Omega^{2}(N)$ given by
	\begin{equation*}
		\pi^{*}\Omega=d\theta=\alpha_{45}-\alpha_{67}.
	\end{equation*}
	
	Write $W=\{x\in\R^{3}:\sum_{i} x_{i}=0\}$ and let $x=(x_{1},x_{2},x_{3})\in W$.
	Let $\varepsilon\in\R$. Set $s=(x,\varepsilon)$ near $(0,0)$. Define elements
	$A_{x}, H_{\varepsilon}$ in $\mathfrak{t}^{2}$ by
	\begin{equation*}
		A_{x}=i\diag(x_{1},x_{2},x_{3}),\qquad H_{\varepsilon}=E_{8}-\varepsilon E_{1}
		.
	\end{equation*}
	The vector field $X_{s}(g)=A_{x}g+gH_{\varepsilon}$ generates the flow
	\begin{equation*}
		f_{\rho}(g) = \exp(\rho A_{x}) g \exp(\rho H_{\varepsilon})
	\end{equation*}
	on $\SU(3).$ Let
	$E_{s}$ denote the leaf space of the resulting foliation $\mathcal{F}_{s}$ of
	$\SU(3).$ In the case when the flow is periodic and the induced circle action
	is free, $E_{s}$ is an \emph{Eschenburg space}, a biquotient $\SU(3) \! \mathbin
	{/\!\!/}\! S^{1}.$ As $s$ varies near $(0,0),$ the line fields $\R X_{s}$ give
	a smooth deformation of the foliation defining $N$ and in this way we may think
	of $E_{s}$ for $s$ small as a topological deformation of the Aloff--Wallach space
	$N.$
	
	Since $X_{s}$ commutes with $X_{0}$ and preserves $\theta$,
	\begin{equation*}
		Y_{s}=\pi_{*}X_{s},\qquad \lambda_{s}=\theta(X_{s})
	\end{equation*}
	define a vector field and a function on $N$, respectively. As $\lambda_{0}=1$,
	we may take $E=\ker \theta$ as the common complement of the line fields
	$\R X_{s}$ and $\vartheta_{s}=\theta / \lambda_{s}$ as the $1$-form dual to
	$X_{s}$ with kernel $E$.
	
	The action of $\mathrm{T}^{4}$ descends to $N$, since it commutes with the right
	action of $S^{1}_{1,1}$. In what follows, invariant means $\mathrm{T}^{4}$-invariant
	unless otherwise specified. In the notation of the proof of Theorem~\ref{thm:transverseLS},
	restriction to $E$ gives the identification
	\begin{equation}
		\label{eq:basident}\Phi_{s}\pi^{*}:\Omega^{j}(N)^{\mathrm{T^4}}\to \mathcal{B}
		_{s}^{j},\qquad \gamma \mapsto \pi^{*}\gamma-\vartheta_{s}\wedge\pi^{*}(Y_{s}
		\lrcorner \gamma).
	\end{equation}
	Indeed, the form on the right agrees with $\pi^{*}\gamma$ on $E$ and
	annihilates $X_{s}$. We use $d_{s}$ also for the differential on $\Omega^{\bullet}
	(N)^{\mathrm{T^4}}$ induced by this identification. Differentiating \eqref{eq:basident}
	and restricting to $E$ gives the formula
	\begin{equation}
		\label{ann:ds}d_{s}\gamma=d\gamma-\lambda_{s}^{-1}\Omega\wedge(Y_{s} \lrcorner
		\gamma).
	\end{equation}
	The upshot here is that we are working on a fixed space of differential forms,
	but varying the differential with $s$.
	
	Orient $P$ by $\theta\wedge\alpha_{1}\wedge\cdots\wedge\alpha_{7}$. The form $\vartheta
	_{s}$ is $\mathrm{T}^{4}$-invariant and satisfies $\vartheta_{s}(X_{s})=1$, so
	we may take $\theta_{s}^{1}=\vartheta_{s}$ in \S\ref{ssect:LSred}. If
	$\Upsilon$ is an invariant $7$-form on $N$ then, integrating along the fibres of
	$\pi$, we have
	\begin{equation*}
		I_{s}(\Phi_{s}\pi^{*}\Upsilon)=\int_{P}\vartheta_{s}\wedge\pi^{*}\Upsilon =2\pi
		\int_{N}\frac{\Upsilon}{\lambda_{s}}.
	\end{equation*}
	Thus the differential and the integral vary with $s$, while the exterior algebra
	and all the pointwise operations on positive forms take place on $N$. In what
	follows we suppress the pullback $\pi^{*}$ and write forms on $N$ in the
	coframe $\alpha_{1},\ldots,\alpha_{7}$ on $E$.
	
	In this identification, write the transverse Hitchin functional as $\mathcal{H}
	_{s} : \mathcal{U}^{\mathrm{T}^4}_{s} \to \R$, where
	\begin{equation*}
		\mathcal{U}^{\mathrm{T}^4}_{s} = \Omega^{4}_{+}(N) \cap d_{s}(\Omega^{3}(N)^{\mathrm{T}^4}
		).
	\end{equation*}
	Unwinding the identifications above, if $\sigma\in\Omega^{3}(N)^{\mathrm{T^4}}$
	has $d_{s}\sigma=\psi,$ then
	\begin{equation*}
		\mathcal{H}_{s}(\psi) = 2 \pi \int_{N} \frac{1}{\lambda_{s}}\left(4 \mathrm{vol}
		_{\psi}- \tfrac{\tau}{2}\sigma \wedge \psi \right).
	\end{equation*}
	For invariant $3$-forms $\beta_{1},\beta_{2}$ we have the first and second variation
	formulas
	\begin{equation}
		\label{eq:Hitchin-variations}
		\begin{aligned}
			D\mathcal{H}_{s}(\psi)[d_{s}\beta_{2}]                    & =2\pi\int_{N}\frac{d_s\beta_2\wedge(\Theta(\psi)-\tau\sigma)}{\lambda_s},               \\
			D^{2}\mathcal{H}_{s}(\psi)[d_{s}\beta_{1},d_{s}\beta_{2}] & =2\pi\int_{N}\frac{d_s\beta_2\wedge(D\Theta_\psi[d_s\beta_1]-\tau \beta_1)}{\lambda_s}.
		\end{aligned}
	\end{equation}
	The first formula follows from \S\ref{ssect:hitchinfunc} by integration by
	parts with respect to $I_{s}$. For the second, replace $\sigma$ by
	$\sigma+t\beta_{1}$ in the first formula and differentiate at $t=0$.
	
	Recall that the differential of the duality map $\Theta(\psi)=*_{\psi}\psi$
	sending a positive $4$-form to its dual $3$-form is
	\begin{equation}
		\label{eq:dual-differential}D\Theta_{\psi}[\Xi]=*_{\psi}\bigl(\tfrac34\pi_{1}
		+\pi_{7}-\pi_{27}\bigr)\Xi.
	\end{equation}
	
	\subsection{Reference structures}
	\label{ssect:reference}
	
	The Aloff--Wallach space $N$ carries a well-known $\SU(3)$-invariant proper
	nearly parallel $\G_{2}$-structure obtained by squashing a $3$-Sasakian
	structure \cite{FKMS}. The fields $E_{1},E_{2},E_{3}$ descend to $N$ since they
	commute with $E_{8}$. They are the Reeb fields of this $3$-Sasakian structure.
	Put
	\begin{equation*}
		\nu=\alpha_{123},\qquad \sigma_{1}=\alpha_{45}+\alpha_{67},\quad \sigma_{2}=\alpha
		_{46}-\alpha_{57},\quad \sigma_{3}=-\alpha_{47}-\alpha_{56}.
	\end{equation*}
	For $(i,j,k)$ cyclic in $(1,2,3)$ the Maurer--Cartan equations give
	$d\alpha_{i}=-2\alpha_{jk}+\sigma_{i}$. In particular, if
	$\Sigma=\sum_{i=1}^{3}\alpha_{i}\wedge\sigma_{i}$, then
	\begin{equation*}
		\varphi_{0}=\nu+\tfrac52\Sigma,\qquad g_{0}=\sum_{i=1}^{3}\alpha_{i}^{2}+\tfrac
		52\sum_{i=4}^{7}\alpha_{i}^{2},\qquad \vol_{g_0}=\tfrac{25}{4}\alpha_{1234567}
		.
	\end{equation*}
	Write $\chi_{0}=*_{0}\varphi_{0}$, where $*_{0}$ is the Hodge star of $g_{0}$,
	and fix $\tau=12/5$ throughout. The Maurer--Cartan equations imply
	\begin{equation*}
		\chi_{0}=\tfrac52d\nu+\tfrac{25}{4}\alpha_{4567},\qquad d\varphi_{0}=\tfrac{12}
		{5}\,\chi_{0}.
	\end{equation*}
	
	The structure $\varphi_{0}$ belongs to two families of previously known nearly
	parallel $\G_{2}$-structures, which may in fact be thought of as two continuously
	varying families of transverse nearly parallel $\G_{2}$-structures. One family
	(the Aloff--Wallach family \S\ref{sssect:AWfam}) $\varphi_{\varepsilon}$ lives on
	the foliations $\mathcal{F}_{s}$ with $s = (0,\varepsilon)$ and the other family
	(the squashed BGM family \S\ref{sssect:BGMfam}) $\overline{\varphi_x}$ on the
	foliations $\mathcal{F}_{s}$ with $s = (x,0).$
	
	Use the identification $\Phi_{s}\pi^{*}$ of \eqref{eq:basident} on each axis
	to regard the $3$-forms $\varphi_{\varepsilon}$ and $\overline{\varphi}_{x}$
	of these two families as $\mathrm{T}^{4}$-invariant $3$-forms on $N.$ For each
	$s = (x,\varepsilon)$ small let $\chi_{s}$ be the reference $4$-form defined
	by
	\begin{equation}
		\label{eq:referencefour}\chi_{s}=d_{s}\sigma_{s},\qquad \tau\sigma_{s}=\overline
		\varphi_{x}+\varphi_{\varepsilon}-\varphi_{0}.
	\end{equation}
	This form is $d_{s}$-exact and positive for small $s$. After the identification
	$\Phi_{s}\pi^{*}$ it will function as the reference structure in our application
	of Theorem \ref{thm:transverseLS}. On the axes $(0,\varepsilon)$ and $(x,0)$
	it is the Hodge dual of a transverse nearly parallel $\G_{2}$-structure, so $\Theta
	(\chi_{s})=\tau\sigma_{s}$. Thus on each axis the known solution corresponds
	to the critical point $0\in V_{s}$ of the reduced function $e_{s}$.
	
	\subsubsection{The Aloff--Wallach family}
	\label{sssect:AWfam} Let $s=(0,\varepsilon),$ so that
	$X_{s}(g)=gH_{\varepsilon}$. The corresponding flow on $\SU(3)$ is given by right-multiplication
	by $\exp(\rho H_{\varepsilon}).$ When $\varepsilon$ is rational, the flow
	generates a free circle action and the quotient is the Aloff--Wallach space
	$N_{k,\ell},$ where $\varepsilon = (\ell-k)/(k+\ell)$. For all small real $\varepsilon$
	we have $\lambda_{0,\varepsilon}=1$ and $Y_{0,\varepsilon}=-\varepsilon E_{1}$,
	so \eqref{ann:ds} gives
	\begin{equation}
		\label{eq:hom-d}d_{0,\varepsilon}=d+\varepsilon K,\qquad K\alpha=\Omega\wedge
		(E_{1} \lrcorner \alpha).
	\end{equation}
	
	Let $A, B, C, D$ be positive constants and let $P_{\varepsilon}$ be the map
	which scales the covectors $\alpha_{1},\ldots,\alpha_{7}$ by
	\begin{equation}
		\label{eq:aw-coframe}D,\quad A,\quad A,\quad \sqrt{\tfrac25}\,B,\quad\sqrt{\tfrac25}
		\,B,\quad \sqrt{\tfrac25}\,C,\quad\sqrt{\tfrac25}\,C,
	\end{equation}
	respectively. Extend $P_{\varepsilon}$ multiplicatively to act on forms. The
	$3$-form $\varphi_{\varepsilon}=P_{\varepsilon}\varphi_{0}$ defines a
	transverse $\G_{2}$-structure on $(\SU(3), \mathcal{F}_{(0,\varepsilon)})$
	with dual $4$-form $P_{\varepsilon}\chi_{0}$. The nearly parallel equation $d_{0,\varepsilon}
	\varphi_{\varepsilon}=\tau P_{\varepsilon}\chi_{0}$ is equivalent to the algebraic
	equations \cite{CMS}
	\begin{equation}
		\label{eq:AWNPG2}
		\begin{aligned}
			A^{2}+B^{2}+C^{2}                                         & = \tau ABC,       \\
			4ABC+D\big((1+\varepsilon)A^{2}-2B^{2}\big)               & =\tau A^{2}B^{2}, \\
			4ABC+D\big((1-\varepsilon)A^{2}-2C^{2}\big)               & =\tau A^{2}C^{2}, \\
			4ABC+D\big((1-\varepsilon)B^{2}+(1+\varepsilon)C^{2}\big) & =\tau B^{2}C^{2}.
		\end{aligned}
	\end{equation}
	
	When $\varepsilon = 0,$ the squashed nearly parallel structure $\varphi_{0}$
	corresponds to the solution $(A,B,C,D) = (1,\sqrt{5/2}, \sqrt{5/2},1)$ of
	\eqref{eq:AWNPG2}. The Jacobian determinant of the system \eqref{eq:AWNPG2} at
	this solution is $-5280$, so the implicit function theorem guarantees the
	existence of a $1$-parameter family of homogeneous transverse nearly parallel
	$\G_{2}$-structures $\varphi_{\varepsilon}$ on
	$(P,\mathcal{F}_{(0,\varepsilon)})$ passing through $\varphi_{0},$
	corresponding to a quadruple of functions
	$(A(\varepsilon), B(\varepsilon), C(\varepsilon), D(\varepsilon)).$ In fact, Martín
	Cabrera, Monar and Swann \cite[Theorem~3.2]{CMS} showed that for $k>\ell>0$
	there are two inequivalent homogeneous nearly parallel structures on
	$N_{k,\ell}$ up to scale. Cveti\v c, Gibbons, L\"u and Pope \cite[\S3.1]{CGLP}
	give an explicit parametrization of the corresponding Einstein metrics.
	
	We will need the Taylor expansion of
	$(A(\varepsilon), B(\varepsilon), C(\varepsilon), D(\varepsilon))$ through
	order two. Changing the sign of $\varepsilon$ and swapping $B$ and $C$ interchanges
	the second and third equations in \eqref{eq:AWNPG2}. By uniqueness, $A,D$ are
	even in $\varepsilon$ and $C(\varepsilon)=B(-\varepsilon)$. Substituting Taylor
	series for $A, B, C, D$ in \eqref{eq:AWNPG2} and equating coefficients gives
	\begin{equation}
		\label{eq:AW-expansion}
		\begin{aligned}
			(A,\sqrt{\tfrac25}\,B,\sqrt{\tfrac25}\,C,D) ={} & (1,1,1,1)+\varepsilon(0,\tfrac1{22},-\tfrac1{22},0)                                                   \\
			& +\varepsilon^{2}(\tfrac4{363},-\tfrac{31}{2904},-\tfrac{31}{2904},-\tfrac2{363}) +O(\varepsilon^{3}).
		\end{aligned}
	\end{equation}
	Write $P_{j}$ for the coefficient of $\varepsilon^{j}$ in the corresponding
	expansion of $P_{\varepsilon}$. For the coefficients of $\varphi_{\varepsilon}=
	P_{\varepsilon}\varphi_{0}$, \eqref{eq:AW-expansion} gives
	\begin{equation}
		\label{eq:AW-form-coefficients}P_{1}\varphi_{0}=\tfrac5{22}\alpha_{1}\wedge\Omega
		,\qquad P_{2}\varphi_{0}=\tfrac2{121}\nu-\tfrac{15}{484}(\Sigma+\alpha_{1}\wedge
		\sigma_{1}).
	\end{equation}
	
	\subsubsection{The squashed BGM family}
	\label{sssect:BGMfam} Let $s=(x,0).$ Boyer, Galicki and Mann show in \cite{BGM}
	that the $3$-Sasakian structure on $N$ arises from the $3$-Sasakian quotient
	of $S^{11}\subset \Hh^{3}$ by the circle acting with weights $(1,1,1)$. In fact,
	they analyze a more general family of quotients arising from more general
	circle actions on $S^{11}.$ We will describe our second family of known
	solutions using their reduction procedure and squashing the resulting
	structures.
	
	Write an element $g \in \SU(3)$ as $g=(U,w),$ where $U$ is a $3 \times 2$
	complex matrix and $w \in \C^{3}.$ The flow associated to the vector field
	$X_{(x,0)}$ on $\SU(3)$ is $g(\rho) = \exp(\rho A_{x}) g \exp(\rho E_{8}),$ so
	we have
	\begin{equation*}
		U(\rho) = \exp(i\rho \Lambda_{x}) U, \quad \text{where }\Lambda_{x}=\mathrm{Id}
		-iA_{x}=\diag(1+x_{1},1+x_{2},1+x_{3}).
	\end{equation*}
	This formula extends to define a flow $V \mapsto \exp(i\rho \Lambda_{x})V$ on
	the entire unit sphere $S^{11}\subset \mathrm{Mat}_{3\times2}(\C)$ with inner
	product $\langle V,W\rangle=\Re\operatorname{tr}(V^{*}W)$.
	
	Let $I_{j}$ denote the upper left $2\times2$ block of $E_{j}$ for $1\le j\le3$,
	so
	\begin{equation*}
		I_{1} =
		\begin{bmatrix}
			i & 0  \\
			0 & -i
		\end{bmatrix}, \:\: I_{2} =
		\begin{bmatrix}
			0  & 1 \\
			-1 & 0
		\end{bmatrix}, \:\: I_{3} =
		\begin{bmatrix}
			0 & i \\
			i & 0
		\end{bmatrix}.
	\end{equation*}
	The standard $3$-Sasakian structure on $S^{11}\subset \mathrm{Mat}_{3\times2}(\C
	)$ arising from the identification $\mathrm{Mat}_{3\times2}(\C) \cong \Hh^{3}$
	has Reeb fields $\xi_{j}$ and contact forms $\widehat{\eta_j}$ given by
	\begin{equation*}
		\xi_{j}(V) = V I_{j}, \quad \widehat{\eta_j}= \langle V I_{j}, dV \rangle.
	\end{equation*}
	The $3$-Sasakian moment map $\underline{\mu_x}: S^{11}\to \R^{3}$ of the flow $V
	\mapsto \exp(i\rho \Lambda_{x})V$ has components
	\begin{equation*}
		\mu_{x,j}(V) = \tfrac{1}{2}\widehat{\eta_j}(i \Lambda_{x} V) = - \tfrac{i}{2}
		\operatorname{tr}(I_{j} V^{*} \Lambda_{x} V),
	\end{equation*}
	so $\underline{\mu_x}(V) = 0$ if and only if $i \Lambda_{x} V$ is orthogonal to
	the Reeb fields $VI_{j}$, i.e.,
	\begin{equation}
		\label{eq:momentzero}\langle i\Lambda_{x}V,VI_{j}\rangle=0,\quad j=1,2,3, \qquad
		\text{or equivalently}\qquad V^{*}\Lambda_{x}V\ \text{is scalar}.
	\end{equation}
	
	When $x=0,$ \eqref{eq:momentzero} reads $V^{*}V=\tfrac12\mathrm{Id}$, so $V=U/\sqrt{2}$
	for a unique $g=(U,w)\in\SU(3)$. For $x$ small we may still identify the zero
	set with $\SU(3)$ by polar decomposition. Indeed, $V^{*}\Lambda_{x}V$ is a
	positive multiple of $\mathrm{Id}$, so $V$ has rank two and we may write $V=UR$
	with $U^{*}U=\mathrm{Id}$ and $R$ positive Hermitian. Setting
	$G_{x} = U^{*} \Lambda_{x} U,$ the condition $V \in \underline{\mu_x}^{-1}(0)$
	then becomes
	\begin{equation*}
		R G_{x} R = c \, \mathrm{Id}, \qquad \text{or equivalently}\qquad R^{2} = c G
		_{x}^{-1},
	\end{equation*}
	for some $c > 0.$ Since $\operatorname{tr}(R^{2})=1,$ we then have a
	diffeomorphism
	\begin{equation}
		\label{eq:weight-map}\SU(3) \to \underline{\mu_x}^{-1}(0), \quad g \mapsto V_{x}
		= U R_{x}, \quad R_{x} = \frac{G_{x}^{-1/2}}{\sqrt{\operatorname{tr}(G_{x}^{-1})}}
		.
	\end{equation}
	One can check that \eqref{eq:weight-map} intertwines the flow of $X_{(x,0)}$ on
	$\SU(3)$ and the flow $V \mapsto \exp(i\rho \Lambda_{x})V$ restricted to $\underline
	{\mu_x}^{-1}(0).$ Moreover, \eqref{eq:weight-map} is equivariant for the right
	$\mathrm{U}(2)$ action, so the Reeb fields $V_{x} I_{j}$ correspond to
	$gE_{j}$ for every $x$.
	
	Restricting the contact forms $\widehat{\eta}_{j}$ to
	$\underline{\mu_x}^{-1}(0)$ and pulling back along \eqref{eq:weight-map} gives
	$1$-forms $\eta_{i}$ on $\SU(3)$ defined by
	\begin{equation*}
		\eta_{i}(x)=\langle V_{x} I_{i},dV_{x}\rangle=\Re\operatorname{tr}(I_{i}^{*}
		V_{x}^{*}dV_{x}).
	\end{equation*}
	These forms are $\mathcal{F}_{(x,0)}$-basic, since they are preserved by the
	flow and $\eta_{i}(x)(X_{s})=0$ by the moment map equations. For $(i,j,k)$ cyclic
	set
	\begin{equation*}
		\sigma_{i}(x)=d\eta_{i}(x)+2\eta_{j}(x)\wedge\eta_{k}(x).
	\end{equation*}
	For $x=0$ we have $\eta_{i}(0)=\alpha_{i}$ and $\sigma_{i}(0)=\sigma_{i}$.
	
	For $(x_{1},x_{2},x_{3})$ rational the flow of $X_{(x,0)}$ generates a locally
	free circle action and $3$-Sasakian reduction \cite{BGM} gives a $3$-Sasakian structure
	on the quotient orbifold $E_{(x,0)}$ with contact forms $\eta_{i}(x).$ The associated
	squashed proper nearly parallel $\G_{2}$-structure is given by
	\begin{equation}
		\label{eq:BGM}\overline{\varphi_x}=\eta_{1}(x) \wedge \eta_{2}(x) \wedge \eta
		_{3}(x) + \tfrac{5}{2}\sum_{i=1}^{3} \eta_{i}(x) \wedge \sigma_{i}(x).
	\end{equation}
	This agrees with $\varphi_{0}$ at $x=0$ and has the same nearly parallel constant
	$\tau = 12/5$. More generally, for $x$ real, \eqref{eq:BGM} defines a transverse
	proper nearly parallel $\G_{2}$-structure $\overline{\varphi_x}$ on $(P,\mathcal{F}
	_{x,0})$ invariant under the action of $\mathrm{T}^{2}$ on the left and $\mathrm{U}
	(2)$ on the right.
	
	\subsection{The reduced function}
	\label{ann:diagram}
	
	Before applying the Lyapunov--Schmidt reduction of Theorem \ref{thm:transverseLS},
	it remains to check the constant-dimension hypotheses \eqref{eq:constdimhyp}.
	First, we have $H^{4}(N;\R)=0$ \cite{EscCoh}, so averaging gives
	$H^{4}(\mathcal{B}_{0}^{\bullet},d_{0})=0$. Second, note that the generic
	orbits of the $\mathrm{T}^{4}$ action on $P$ have dimension four, with one direction
	spanned by $X_{s}$. The generators of this action thus give three linearly
	independent invariant normal fields in $\ker D_{s}$. For $s=0$ the image of $\mathrm{T}
	^{4}$ on $N$ is a maximal torus in the connected automorphism group of the squashed
	structure \cite{FKMS}, so its invariant subalgebra is three-dimensional. Upper
	semicontinuity of the nullities of $\Delta_{s,4}$ and $D_{s}^{*}D_{s}$ then gives
	\eqref{eq:constdimhyp}.
	
	The space of first order deformations of the squashed structure $\varphi_{0}$
	on $N$ was first described by Alexandrov and Semmelmann \cite{AS}, who showed it
	is an $8$-dimensional vector space isomorphic to $\mathfrak{su}(3)$ under the (left)
	action of $\SU(3).$ The (right) $\mathrm{U}(2)$ acts trivially on this space.
	In our $\mathrm{T}^{4}$-invariant setting then, we have
	\begin{equation*}
		V_{0} \cong \mathfrak{su}(3)^{\mathrm{T}^2}\cong \left\lbrace i\,\diag(u_{1},
		u_{2},u_{3})\mid u\in W\right\rbrace \cong W.
	\end{equation*}
	Let $U\mapsto\gamma_{U}\in\Omega^{3}_{27}(N)$ be the $\SU(3)$-equivariant identification
	of Alexandrov and Semmelmann \cite{AS}, normalized by
	\begin{equation*}
		(\gamma_{E_8})_{[e]}(E_{1},E_{2},E_{3})=1.
	\end{equation*}
	In particular $d\gamma_{U}=-\tau *_{0}\gamma_{U}$. The corresponding identification
	of $W$ with the kernel of the slice Hessian is
	\begin{equation}
		\label{eq:kernel-coordinate}\Psi:W \to V_{0},\qquad \Psi(u)=-*_{0}\gamma_{A_u}
		=\tau^{-1}d\gamma_{A_u}.
	\end{equation}
	
	To use the same coordinates on all the small spectral spaces, define
	\begin{equation*}
		J_{s}:V_{0} \to V_{s},\qquad J_{s} \Xi=p_{s}(\Pi_{s} \Xi),
	\end{equation*}
	where $\Pi_{s}$ projects an invariant $4$-form to $Z_{s}$ and $p_{s}$ projects
	$Z_{s}$ to $V_{s}$. Since $J_{0}$ is the identity and the two spaces have the
	same dimension, $J_{s}$ is an isomorphism for small $s$. For $u$ in a
	neighbourhood of zero in $W$, put
	\begin{equation}
		\label{eq:reducedfunction}f_{s}(u)=e_{s}(J_{s}\Psi(u)) =\mathcal{H}_{s}\bigl(
		\chi_{s}+J_{s}\Psi(u)+w_{s}(J_{s}\Psi(u))\bigr).
	\end{equation}
	
	We use the real linear isomorphism
	\begin{equation*}
		c:W \to \C,\qquad c(u)=\tfrac12u_{1}+\tfrac{i}{2\sqrt{3}}(u_{2}-u_{3}),
	\end{equation*}
	and write $a=c(x)$ and $z=c(u)$. With $\omega=\exp(2\pi i/3)$ the left Weyl group
	$\mathrm{S}_{3}$ acts by
	\begin{equation}
		\label{eq:leftweylact}(a,\varepsilon,z) \mapsto (\omega a,\varepsilon,\omega
		z),\qquad (a,\varepsilon,z) \mapsto (\overline a,\varepsilon,\overline z),
	\end{equation}
	while the right Weyl reflection acts by
	\begin{equation}
		\label{eq:rightweylact}(a,\varepsilon,z) \mapsto (a,-\varepsilon,z).
	\end{equation}
	
	\subsubsection{The Taylor expansion}
	\label{ssect:taylor}
	
	Write $f_{a,\varepsilon}(z)=f_{x,\varepsilon}(u)$ and put $q=\varepsilon^{2}$.
	
	\begin{proposition}
		\label{prop:reduced-hitchin} Put $\mathcal{V}=2\pi\Vol(N,g_{0})$ and $\rho=|a
		|+q+|z|$. For $(a,\varepsilon,z)$ near the origin, we have an expansion
		\begin{equation}
			\label{eq:taylorexp}
			\begin{aligned}
				\frac{f_{a,\varepsilon}(z)-f_{a,\varepsilon}(0)}{\mathcal{V}}={} & \tfrac{\kappa_0}{3}\Re(z^{3})+\tfrac{\kappa_a}{2}\Re(az^{2})        \\
				& +\tfrac{\kappa_q}{2}q|z|^{2}+\kappa_{aq}q\Re(\bar a z)+O(\rho^{4}),
			\end{aligned}
		\end{equation}
		where
		\begin{equation*}
			\kappa_{0} = \frac{19}{288}, \quad \kappa_{a} = -\frac{1}{6}, \quad \kappa_{q}
			= -\frac{95}{8712}, \quad \kappa_{aq}= \frac{10}{363}.
		\end{equation*}
	\end{proposition}
	
	The remainder of this subsection is devoted to the proof of Proposition~\ref{prop:reduced-hitchin}.
	
	\begin{lemma}
		\label{lem:monomials} The expansion has the form \eqref{eq:taylorexp} for
		some real constants $\kappa_{0},\kappa_{a},\kappa_{q},\kappa_{aq}$.
	\end{lemma}
	
	\begin{proof}
		The reference structures and hence the orthogonal projections are equivariant,
		as are the $w_{s}$ by uniqueness in Theorem~\ref{thm:transverseLS}. Thus $f_{a,\varepsilon}
		(z)$ is invariant under both \eqref{eq:leftweylact} and \eqref{eq:rightweylact}.
		In particular, we can use $q=\varepsilon^{2}$ as a smooth parameter up to $q=
		0$. Write $f(a,q,z)=f_{a,\varepsilon}(z)$.
		
		Representation theory and the properties of the reference structures
		restrict which terms can occur in the degree three Taylor expansion of
		$f(a,q,z)-f(a,q,0),$ where $a$, $q$, and $z$ are treated as degree one. Since
		$f(a,q,z)-f(a,q,0)$ is identically zero at $z=0$, every term in its Taylor
		expansion must involve $z$ or $\overline z$. In particular, there is no
		linear term, since the only $\mathrm{S}_{3}$-invariant linear functions of $(
		a,q,z)$ are the multiples of $q$. The possible quadratic terms are $|z|^{2}$
		and $\Re(\overline a z)$, while the possible cubic terms are
		\begin{equation*}
			\Re(z^{3}),\quad \Re(az^{2}),\quad \Re(a^{2}z),\quad q|z|^{2}, \quad q\Re(\overline
			a z).
		\end{equation*}
		The Hessian at the origin vanishes on $V_{0}$, so the coefficient of
		$|z|^{2}$ is zero. Moreover, $\chi_{x,0}$ is a solution for every small $x$,
		so $d_{z} f_{a,0}(0)=0$ for every small $a$. This rules out both
		$\Re(\overline a z)$ and $\Re(a^{2}z)$, leaving the four terms in \eqref{eq:taylorexp}.
	\end{proof}
	
	Our choice of reference forms $\chi_{s}$ means that we can compute all four
	coefficients in \eqref{eq:taylorexp} without solving for $w_{s}$. Fix
	$v=(2,-1,-1)$, so that $c(v)=1$. Take $x=rv$ and $u=yv$ with $r,y$ real. The four
	monomials appearing in \eqref{eq:taylorexp} then become
	$y^{3},ry^{2},\varepsilon^{2}y^{2},r\varepsilon^{2}y$. Let
	\begin{equation*}
		s=(rv,\varepsilon),\qquad \gamma=\gamma_{A_v}, \qquad \beta=\gamma / \tau, \qquad
		\Psi_{0} = \Psi(v) = d\beta = -*_{0} \gamma, \qquad \Psi_{s}=J_{s}\Psi_{0}.
	\end{equation*}
	Since $J_{s} \Psi(yv) = y \Psi_{s},$ we have
	\begin{equation*}
		f_{r,\varepsilon}(y) = e_{s}(y \Psi_{s}) = \mathcal{H}_{s}(\chi_{s} + y \Psi_{s}
		+ w_{s}(y \Psi_{s})).
	\end{equation*}
	
	\begin{lemma}
		\label{lem:fourderivatives} The four coefficients in \eqref{eq:taylorexp}
		are given by
		\begin{equation}
			\label{eq:reduced-coefficient-derivatives}
			\begin{aligned}
				2\mathcal{V}\kappa_{0}  & = D^{3}\mathcal{H}_{0}(\chi_{0})[\Psi_{0},\Psi_{0},\Psi_{0}],                                                \\
				\mathcal{V}\kappa_{a}   & = \left.\partial_{r}\bigl(D^{2}\mathcal{H}_{s}(\chi_{s})[\Psi_{s},\Psi_{s}]\bigr)\right|_{s=0},              \\
				2\mathcal{V}\kappa_{q}  & =\left.\partial_{\varepsilon}^{2}\bigl(D^{2}\mathcal{H}_{s}(\chi_{s})[\Psi_{s},\Psi_{s}]\bigr)\right|_{s=0}, \\
				2\mathcal{V}\kappa_{aq} & =\left.\partial_{\varepsilon}^{2}\partial_{r}\bigl(D\mathcal{H}_{s}(\chi_{s})[\Psi_{s}]\bigr)\right|_{s=0}.
			\end{aligned}
		\end{equation}
		Here $D$ acts on $\mathcal{H}_{s}$, while the derivatives $\partial_{r}$ and
		$\partial_{\varepsilon}$ act on the whole expression, including $\Psi_{s}$.
	\end{lemma}
	
	\begin{proof}
		Since $L_{s}$ preserves $V_{s},$ we have
		\begin{equation*}
			D^{2} \mathcal{H}_{s}(\chi_{s})[\Psi_{s}, \Xi] = \left\langle L_{s} \Psi_{s}
			, \Xi \right\rangle = 0
		\end{equation*}
		for all $\Xi \in Z_{s} \cap V_{s}^{\perp}.$ Also, the formula for $de_{s}$
		in the proof of Theorem \ref{thm:transverseLS} gives
		\begin{equation}
			\label{eq:d1yf}\partial_{y} f_{r,\varepsilon}(y) = D \mathcal{H}_{s}(\chi_{s}
			+ y \Psi_{s} + w_{s}(y \Psi_{s}))[\Psi_{s}].
		\end{equation}
		
		Suppose $r \varepsilon = 0.$ The reference form $\chi_{s}$ is a solution for
		both $s = (x, 0)$ and $s = (0, \varepsilon)$, so $w_{s}(0)=0$. Differentiating
		the range equation in the direction $\Psi' \in V_{s}$ gives
		\begin{equation*}
			(1-p_{s})L_{s}\bigl(\Psi'+Dw_{s}(0)[\Psi']\bigr)=0.
		\end{equation*}
		The Hessian $L_{s}$ preserves $V_{s}$ and is invertible on $Z_{s}\cap V_{s}^{\perp}$,
		so it follows that $Dw_{s}(0)=0$.
		
		For the first identity, taking $s = 0$ and differentiating the expression \eqref{eq:d1yf}
		twice with respect to $y$ at $y=0$ gives
		\begin{equation*}
			\begin{aligned}
				\partial^{3}_{y} f_{0,0}(0) & = D^{3} \mathcal{H}_{0}(\chi_{0})[\Psi_{0},\Psi_{0},\Psi_{0}] + D^{2} \mathcal{H}_{0}(\chi_{0})[\Psi_{0}, D^{2}w_{0}(0)[\Psi_{0},\Psi_{0}]] \\
				& = D^{3} \mathcal{H}_{0}(\chi_{0})[\Psi_{0},\Psi_{0},\Psi_{0}],
			\end{aligned}
		\end{equation*}
		since $D^{2} w_{0}(0)$ takes values in $Z_{0} \cap V_{0}^{\perp}.$
		
		For the second and third identities, differentiating \eqref{eq:d1yf} once with
		respect to $y$ at $y = 0$ gives, for $r \varepsilon = 0,$
		\begin{equation}
			\label{eq:d2yf}\partial^{2}_{y} f_{r,\varepsilon}(0) = D^{2} \mathcal{H}_{s}
			(\chi_{s})[\Psi_{s},\Psi_{s}].
		\end{equation}
		Differentiating \eqref{eq:d2yf} with respect to $r$ along the squashed BGM family
		gives the second identity, while differentiating \eqref{eq:d2yf} twice with respect
		to $\varepsilon$ along the Aloff--Wallach family gives the third identity.
		
		Finally, fix $\varepsilon$ and let $r$ vary. Since $w_{0,\varepsilon}(0) = 0,$
		we have $w_{s}(0) = O(r),$ so by Taylor's theorem
		\begin{equation*}
			\begin{aligned}
				\partial_{y} f_{r,\varepsilon}(0) & = D \mathcal{H}_{s}(\chi_{s} + w_{s}(0))[\Psi_{s}]                                                       \\
				& = D \mathcal{H}_{s}(\chi_{s})[\Psi_{s}] + D^{2} \mathcal{H}_{s}(\chi_{s})[\Psi_{s}, w_{s}(0)] + O(r^{2}) \\
				& = D \mathcal{H}_{s}(\chi_{s})[\Psi_{s}] + O(r^{2})
			\end{aligned}
		\end{equation*}
		where the last equality is because $w_{s}(0) \in Z_{s} \cap V_{s}^{\perp}.$ Differentiating
		with respect to $r$ at $r=0$ and twice with respect to $\varepsilon$ at $\varepsilon
		= 0$ gives the fourth identity.
	\end{proof}
	
	\smallskip
	\noindent
	\emph{The infinitesimal deformation.} To evaluate these derivatives we need to
	express $\gamma$ in our coframe. Write
	\begin{equation*}
		Z_{v}(g)=g^{-1}A_{v}g=\sum_{a=1}^{8}m_{a}E_{a}, \quad Y=\pi_{*}(A_{v}g),
	\end{equation*}
	so the functions $m_{a}$ are quadratic functions of the entries of
	$g \in \SU(3).$ The horizontal lift of $Y$ is given by
	$\sum_{i=1}^{7}m_{i}E_{i}$. Since $A_{v}g$ generates left translations, Cartan's
	formula gives $dm_{8}=-(Y \lrcorner \Omega)$. We have $\lambda_{s}=1+rm_{8}$,
	$Y_{s}=rY-\varepsilon E_{1}$, so \eqref{ann:ds} becomes
	\begin{equation}
		\label{eq:d-restricted}d_{s}\alpha=d\alpha+\frac{\varepsilon K\alpha-r\Omega\wedge(Y
			\lrcorner \alpha)}{1+rm_{8}}.
	\end{equation}
	
	Put $\alpha_{\mathrm{V}}=\sum_{i=1}^{3}m_{i}\alpha_{i}$. The deformation
	corresponding to $A_{v}$ in the normalization of \eqref{eq:kernel-coordinate} is
	\begin{equation}
		\label{eq:AS-form}\gamma=\tfrac{m_8}{6}(7\nu-\varphi_{0})+\tfrac{25}{36}\alpha
		_{\mathrm{V}}\wedge\Omega+\tfrac5{36}*_{0}\big(dm_{8}\wedge(\varphi_{0}-4\nu)
		\big).
	\end{equation}
	It is straightforward to check that each summand in \eqref{eq:AS-form} has
	type $27$. To verify the eigenvalue
	equation we use $dZ_{v}=[Z_{v},\mu]$. Writing
	$[E_{i},E_{j}]=\sum_{k} C^{k}_{ij}E_{k}$, the product rule for forms $\rho_{k}$
	with constant coefficients in the coframe gives
	\begin{equation}
		\label{eq:diff-linear}d\Big(\sum_{k}m_{k}\rho_{k}\Big) =\sum_{i} m_{i}\Big(d\rho
		_{i}+\sum_{j,k}C^{k}_{ij}\alpha_{j}\wedge\rho_{k}\Big).
	\end{equation}
	Applying this formula to \eqref{eq:AS-form}, with $dm_{8}=-\sum_{a=4}^{7}m_{a}(
	E_{a} \lrcorner \Omega)$, gives $d\gamma=-\tau *_{0}\gamma$.
	
	The formula is horizontal and invariant under the right $E_{8}$ circle. Replacing
	$Z_{v}$ by $g^{-1}Ug$ gives an equivariant map on $\mathfrak{su}(3)$, and the
	same calculation gives $d\gamma_{U}=-\tau *_{0}\gamma_{U}$. Since $\mathfrak{su}
	(3)$ is an irreducible representation, Schur's lemma gives uniqueness up to
	scale. At $g=e$ and $U=E_{8}$ the expression has the required value on the Reeb
	triple.
	
	\smallskip
	\noindent
	\emph{Integration.} Let $\mean{\,\cdot\,}$ denote integration of a function
	with respect to the biinvariant volume form on $\SU(3)$ with total volume $1$.
	For a function $f$ on $N$ we write $\mean{f}= \mean{\pi^* f},$ which is the average
	value of $f$ with respect to $g_{0}$ by $\SU(3)$-invariance. Similarly, for a $7$-form
	$\Upsilon$ on $N$ let
	\begin{equation*}
		\mean{\Upsilon}=\frac{1}{\Vol(N,g_{0})}\int_{N}\Upsilon .
	\end{equation*}
	
	Put $p=|g_{13}|^{2}$. Let $e_{1}=(1,0,0)^{t}$ and $w=g^{-1}e_{1}$. Since
	$A_{v}=i(3e_{1}e_{1}^{*}-I)$, we have $Z_{v}=i(3ww^{*}-I)$ and $|w_{3}|^{2}=p$.
	Right multiplication by $\diag(B,(\det B)^{-1})$, $B\in\mathrm{U}(2)$, sends
	$w$ to $\diag(B^{*},\det B)w$. Thus, in evaluating a right $\mathrm{U}(2)$-invariant
	function of $Z_{v}$, we may take $w=(\sqrt{1-p},0,\sqrt{p})^{t}$, giving the
	representative
	\begin{equation}
		\label{eq:orbit-representative}
		\begin{gathered}
			Z_v=m_1E_1+m_5E_5+m_8E_8,\\ m_1=\tfrac32(1-p),\qquad m_5=-3\sqrt{p(1-p)},\qquad
			m_8=\tfrac12(1-3p).
		\end{gathered}
	\end{equation}
	
	The function $p$ is constant on the fibres of the map
	\begin{equation*}
		\SU(3) \to S^{5},\qquad g \mapsto g^{-1}e_{1}.
	\end{equation*}
	Thus, by $\SU(3)$-invariance, to compute the mean of $p^{j}$ it suffices to compute
	the mean of $|w_{3}|^{2j}$ on the round $S^{5}$. Write
	$w=(\cos t\,\xi,\sin t\,e^{i\lambda})$ with $\xi\in S^{3}$. The round metric is
	$dt^{2}+\cos^{2}t\,g_{S^3}+\sin^{2}t\,d\lambda^{2}$, so the volume element has
	factor $\cos^{3}t\sin t\,dt=\tfrac12(1-p)\,dp$ for $p=\sin^{2}t$. Normalizing gives
	\begin{equation}
		\label{eq:moments}\mean{p^j}=2\int_{0}^{1} p^{j}(1-p)\,dp=\frac{2}{(j+1)(j+2)}
		.
	\end{equation}
	
	\begin{lemma}
		\label{lem:ka} We have $\kappa_{0}=19/288$ and $\kappa_{a}=-1/6$.
	\end{lemma}
	
	\begin{proof}
		Differentiating \eqref{eq:Hitchin-variations} gives
		\begin{equation*}
			2\kappa_{0}=\mean[\big]{\Psi_0\wedge D^2\Theta_{\chi_0}[\Psi_0,\Psi_0]}.
		\end{equation*}
		This equals the obstruction cubic of Nagy and Semmelmann \cite[\S5]{NS} and
		Dwivedi and Singhal \cite[\S5]{DS}. To compute both $\kappa_{0}$ and $\kappa_{a}$,
		it will be useful to express
		$\Psi_{0}\wedge D^{2}\Theta_{\chi_0}[\dot\psi,\Psi_{0}]$ in terms of the
		corresponding variation of the metric.
		
		Let $\psi(t)$ be a curve of positive $4$-forms through $\chi_{0}$ and keep
		$\Psi_{0}$ fixed. Use a dot for $\partial_{t}|_{t=0}$. By \eqref{eq:dual-differential},
		\begin{equation*}
			\Psi_{0}\wedge D\Theta_{\psi(t)}[\Psi_{0}] =-\Psi_{0}\wedge *_{t} \Psi_{0}+
			\bigl(\tfrac74|\pi_{1}^{t} \Psi_{0}|_{t}^{2}+2|\pi_{7}^{t} \Psi_{0}|_{t}^{2}
			\bigr)\vol_{t} .
		\end{equation*}
		Since $\Psi_{0}$ has type $27$ at $t=0$, both squared norms vanish to second
		order. Differentiating $*_{t} *_{t}\gamma=\gamma$ and using
		$\Psi_{0}=-*_{0}\gamma$, we have
		\begin{equation}
			\label{eq:star-pair}\Psi_{0}\wedge D^{2}\Theta_{\chi_0}[\dot\psi,\Psi_{0}]
			=-\Psi_{0}\wedge\dot *\Psi_{0}=\gamma\wedge\dot *\gamma .
		\end{equation}
		For $S=g_{0}^{-1}\dot g$, differentiating
		$\gamma\wedge *_{t}\gamma=|\gamma|_{t}^{2}\vol_{t}$ gives
		\begin{equation}
			\label{eq:star-contraction}\frac{\gamma\wedge\dot *\gamma}{\vol_{g_0}}=\tfrac
			12\operatorname{tr}(S)|\gamma|^{2} -\langle S\cdot\gamma,\gamma\rangle_{g_0}
			.
		\end{equation}
		Here $S\cdot\gamma$ denotes the sum of insertions of $S$ in each argument of
		$\gamma$.
		
		To compute $\kappa_{0}$, we apply \eqref{eq:star-pair} to the curve
		$\psi(t)=\chi_{0}+t\Psi_{0}$. Since $\gamma$ and $\varphi_{0}$ are right $\mathrm{U}
		(2)$-invariant, we can use \eqref{eq:orbit-representative}. For this
		representative, \eqref{eq:AS-form} gives
		\begin{equation}
			\label{eq:gamma-p}
			\begin{aligned}
				\gamma={} & \tfrac{m_8}{6}(7\alpha_{123}-\varphi_{0}) +\tfrac{25m_1}{36}\alpha_{1}\wedge\Omega              \\
				& +\tfrac{5m_5}{36}\left(\alpha_{127}+\alpha_{136}-\alpha_{235}+\tfrac{15}{2}\alpha_{567}\right).
			\end{aligned}
		\end{equation}
		Up to symmetry, the nonzero entries of the corresponding metric variation $\dot
		g$ are
		\begin{equation*}
			\begin{aligned}
				\dot g_{11}=\dot g_{22}=\dot g_{33} & =\tfrac23m_{8},                      & \dot g_{15}=\dot g_{26}=-\dot g_{37} & =\tfrac5{18}m_{5},                   \\
				\dot g_{44}=\dot g_{55}             & =-\tfrac54m_{8}+\tfrac{25}{36}m_{1}, & \dot g_{66}=\dot g_{77}              & =-\tfrac54m_{8}-\tfrac{25}{36}m_{1}.
			\end{aligned}
		\end{equation*}
		Substituting in \eqref{eq:star-contraction} gives
		\begin{equation*}
			\begin{aligned}
				\frac{\Psi_0\wedge D^2\Theta_{\chi_0}[\Psi_0,\Psi_0]}{\vol_{g_0}} & =\tfrac5{1944}\bigl(60m_{1}^{2}m_{8}+25m_{1}m_{5}^{2}+99m_{5}^{2}m_{8}-756m_{8}^{3}\bigr) \\
				& =\tfrac5{72}\bigl(149p^{3}-168p^{2}+48p-1\bigr).
			\end{aligned}
		\end{equation*}
		Averaging by \eqref{eq:moments} gives $\kappa_{0}=\tfrac{19}{288}.$
		
		On the BGM axis $(rv,0)$ write $d_{r}=d_{rv,0}$ and $\chi_{r}=\chi_{rv,0}$. Use
		a dot for $\partial_{r}|_{r=0}$. In differentiating the Hessian once we may
		replace $\Psi_{rv,0}$ by $\widetilde\Psi_{r}=d_{r}\beta$, i.e., keep the primitive
		fixed. Indeed, $\Psi_{rv,0}-\widetilde\Psi_{r}$ is $d_{r}$-closed and vanishes
		at $r=0$, so its derivative at $r=0$ is closed, hence exact since $H^{4}(N;\R
		)=0$. By \eqref{eq:Hitchin-variations}, every exact $4$-form pairs to zero
		with $\Psi_{0}$ under the Hessian at $\chi_{0}$, since $D\Theta_{\chi_0}[\Psi
		_{0}]=\tau\beta$.
		
		Taking $\beta_{1}=\beta_{2}=\beta$ in the second formula in \eqref{eq:Hitchin-variations},
		we have
		\begin{equation*}
			\frac{1}{\mathcal{V}}D^{2}\mathcal{H}_{rv,0}(\chi_{r})[\widetilde\Psi_{r},\widetilde
			\Psi_{r}] =\mean[\Big]{(1+rm_8)^{-1}\widetilde\Psi_r\wedge \bigl(D\Theta_{\chi_r}[\widetilde\Psi_r]-\tau\beta\bigr)}
			.
		\end{equation*}
		The factor $D\Theta_{\chi_r}[\widetilde\Psi_{r}]-\tau\beta$ vanishes pointwise
		at $r=0$. Thus, differentiating in $r$ at $r=0$ and using \eqref{eq:reduced-coefficient-derivatives},
		we find
		\begin{equation*}
			\begin{aligned}
				\kappa_{a} & =\left.\frac{1}{\mathcal{V}}\partial_{r}\bigl(D^{2}\mathcal{H}_{rv,0}(\chi_{r})[\widetilde\Psi_{r},\widetilde\Psi_{r}]\bigr)\right|_{r=0} \\
				& =\mean[\Big]{\Psi_0\wedge D^2\Theta_{\chi_0}[\dot\chi_0,\Psi_0] +\Psi_0\wedge D\Theta_{\chi_0}[\dot{\widetilde\Psi}_0]}.
			\end{aligned}
		\end{equation*}
		The first summand is $\gamma\wedge\dot *\gamma$ by \eqref{eq:star-pair} and
		the second is $\dot{\widetilde\Psi}_{0}\wedge\gamma$ by symmetry. Since $\dot{\widetilde\Psi}
		_{0}=-\Omega\wedge(Y \lrcorner \beta)$ by \eqref{eq:d-restricted}, we obtain
		\begin{equation}
			\label{eq:BGM-hessian-derivative}\kappa_{a}=\mean[\Big]{ \gamma\wedge\dot *\gamma-\tfrac1\tau\gamma\wedge\Omega\wedge(Y \lrcorner \gamma) }
			.
		\end{equation}
		
		To compute $\dot *$ we need the first variation of the squashed BGM
		structure. In the notation of \S\ref{sssect:BGMfam}, we have
		\begin{equation*}
			G_{rv}=\mathrm{Id}+r\Big(m_{8}\mathrm{Id}-i\sum_{j=1}^{3}m_{j} I_{j}\Big),
			\qquad R_{0}=\tfrac1{\sqrt{2}}\mathrm{Id},\qquad \dot R=\tfrac{i}{2\sqrt{2}}
			\sum_{j=1}^{3}m_{j} I_{j}.
		\end{equation*}
		To differentiate the contact forms on $P$ write
		\begin{equation*}
			V_{x}^{*} dV_{x} = R_{x} (U^{*} dU) R_{x} + R_{x} dR_{x}, \qquad U^{*} dU =
			i \theta \, \mathrm{Id}+ \sum_{j=1}^{3} \alpha_{j} I_{j}.
		\end{equation*}
		The derivative of $R_{x}dR_{x}$ is Hermitian, and
		$I_{i}I_{j}+I_{j}I_{i}=-2\delta_{ij}\mathrm{Id}$. Thus only the $i\theta$ term
		contributes to $\dot\eta_{i}$, giving $\dot\eta_{i}=-m_{i}\theta$. In particular
		$\dot\eta_{i}$ vanishes on $E$, whereas $d\dot\eta_{i}|_{E}=-m_{i}\Omega$. It
		follows from \eqref{eq:BGM} that, on $E$,
		\begin{equation}
			\label{eq:BGM-first}\dot{\overline{\varphi}}= -\tfrac{5}{2}\alpha_{\mathrm{V}}
			\wedge \Omega, \qquad \left. \partial_{r} \chi_{rv,0}\right|_{r=0}= \tfrac{5}
			{2}*_{0}(\alpha_{\mathrm{V}}\wedge \Omega),
		\end{equation}
		where the second equality uses that $\alpha_{\mathrm{V}}\wedge\Omega$ has
		type $27$.
		
		The right $\mathrm{U}(2)$ action rotates the triples $\eta_{i}(x)$ and
		$\sigma_{i}(x)$ together, so we may again use \eqref{eq:gamma-p}. Here $Y = m
		_{1} E_{1} + m_{5} E_{5}$ and $\dot{\overline{\varphi}}= -\tfrac{5}{2}m_{1} \alpha
		_{1} \wedge \Omega$. Solving
		$\tfrac{1}{2}S \cdot \varphi_{0} = \dot{\overline{\varphi}}$ gives
		$S = \diag(0,0,0,-m_{1},-m_{1},m_{1},m_{1})$. For the second term we use
		\begin{equation*}
			*_{0}(\gamma\wedge\Omega) = -m_{8} \Omega - \tfrac{2}{9}m_{1} \alpha_{23}+
			\tfrac{1}{18}m_{5} (\alpha_{14}+ \alpha_{27}+ \alpha_{36}).
		\end{equation*}
		Taking the inner product with $Y \lrcorner \gamma$ and using \eqref{eq:star-contraction}
		for the metric term, we find
		\begin{equation*}
			\begin{aligned}
				\frac{\gamma\wedge(\dot *)\gamma}{\vol_{g_0}}                            & = -\tfrac{10}{27}m_{1}^{2} m_{8} - \tfrac{25}{324}m_{1} m_{5}^{2}, \\
				-\frac{\gamma \wedge \Omega \wedge(Y \lrcorner \gamma)}{\tau \vol_{g_0}} & = \tfrac{5}{144}(1-p)(49p^{2}-40p+6).
			\end{aligned}
		\end{equation*}
		Averaging by \eqref{eq:moments} gives $\kappa_{a}=-\tfrac16.$
	\end{proof}
	
	\smallskip
	\noindent
	\emph{The primitive correction.} On the homogeneous axis $s = (0,\varepsilon)$
	write $d_{\varepsilon} = d_{0,\varepsilon}= d + \varepsilon K$,
	$\chi_{\varepsilon}=\chi_{0,\varepsilon}$ and
	$\Psi_{\varepsilon}=J_{0,\varepsilon}\Psi_{0}$. The factor $\Theta(\chi_{s})-\tau
	\sigma_{s}$ in \eqref{eq:Hitchin-variations} vanishes on both axes. Put
	\begin{equation}
		\label{eq:mixed}\varrho_{\varepsilon} =\left.\partial_{r}\bigl(\Theta(\chi_{s}
		)-\tau\sigma_{s}\bigr)\right|_{r=0}=D\Theta_{\chi_\varepsilon}[\dot\chi_{\varepsilon}
		]-\dot{\overline\varphi}, \qquad \dot\chi_{\varepsilon}=\left.\partial_{r}\chi
		_{s}\right|_{r=0}.
	\end{equation}
	Since the factor vanishes along $r=0$, the derivatives of $\lambda_{s}^{-1}$
	and $\Psi_{s}$ drop out when differentiating
	$D\mathcal{H}_{s}(\chi_{s})[\Psi_{s}]$ in $r$ at $r=0$. Since the factor also vanishes
	along $\varepsilon=0$, we have $\varrho_{0}=0$. By \eqref{eq:reduced-coefficient-derivatives},
	$\kappa_{q}$ and $\kappa_{aq}$ are the coefficients of $\varepsilon^{2}$ in
	\begin{equation}
		\label{eq:two-pairings}\frac{1}{\mathcal{V}}D^{2}\mathcal{H}_{0,\varepsilon}(
		\chi_{\varepsilon}) [\Psi_{\varepsilon},\Psi_{\varepsilon}] \qquad\text{and}\qquad
		\mean{\Psi_\varepsilon\wedge \varrho_\varepsilon},
	\end{equation}
	respectively.
	
	For $\kappa_{a}$ we could replace the variation $\Psi_{s}$ by $d_{s}\beta$ because
	the error in the Hessian was quadratic in $r$. In \eqref{eq:two-pairings},
	however, it is precisely the quadratic terms in $\varepsilon$ that we wish to compute.
	We therefore seek a correction $\beta+\varepsilon\eta$ such that
	$d_{\varepsilon}(\beta+\varepsilon\eta)$ agrees with $\Psi_{\varepsilon}$ to
	first order in $\varepsilon$, up to an infinitesimal pullback.
	
	\begin{lemma}
		\label{lem:primitive} Suppose $\eta$ is an invariant $3$-form, odd under the
		right Weyl reflection, and put $\widehat\Psi_{\varepsilon}=d_{\varepsilon}(\beta
		+\varepsilon\eta)$. If there is an invariant $2$-form $\zeta$ such that
		\begin{equation}
			\label{eq:primitive-correction}D\Theta_{\chi_\varepsilon}[\widehat\Psi_{\varepsilon}
			]-\tau(\beta+\varepsilon\eta) =\varepsilon d\zeta+O(\varepsilon^{2}),
		\end{equation}
		then replacing $\Psi_{\varepsilon}$ by $\widehat\Psi_{\varepsilon}$ in
		\eqref{eq:two-pairings} leaves both coefficients of $\varepsilon^{2}$ unchanged.
	\end{lemma}
	
	\begin{proof}
		Both expressions in \eqref{eq:two-pairings} are unchanged on adding an
		infinitesimal pullback to the test form. For the Hessian this follows from diffeomorphism
		invariance at a critical point. For the second expression, extend an invariant
		normal field $X$ to invariant normal fields $X(s)$ using the common complement.
		The flows of their invariant lifts preserve the foliations, so diffeomorphism
		invariance gives
		\begin{equation*}
			D\mathcal{H}_{s}(\chi_{s})[d_{s}(X(s) \lrcorner \chi_{s})]=0
		\end{equation*}
		for every $s$. Differentiating in $r$ at $r=0$ as above gives
		$\mean{d_\varepsilon(X(0,\varepsilon) \lrcorner \chi_\varepsilon)\wedge \varrho_\varepsilon}
		=0$. Since $\widehat\Psi_{\varepsilon}$ is $d_{\varepsilon}$-exact, it
		differs from its slice projection by an infinitesimal pullback. Put
		\begin{equation*}
			\Xi_{\varepsilon}=\Pi_{0,\varepsilon}\widehat\Psi_{\varepsilon}-\Psi_{\varepsilon}
			.
		\end{equation*}
		We claim that $\Xi_{\varepsilon}=O(\varepsilon^{2})$.
		
		In \eqref{eq:primitive-correction} we may replace $\varepsilon d\zeta$ by
		$\varepsilon d_{\varepsilon}\zeta$ with an error of order two. This term pairs
		to zero with all $d_{\varepsilon}$-exact $4$-forms by Stokes's theorem, so
		\eqref{eq:Hitchin-variations} gives $L_{0,\varepsilon}\Pi_{0,\varepsilon}\widehat
		\Psi_{\varepsilon}=O(\varepsilon^{2})$. Since
		$\Psi_{\varepsilon}\in V_{0,\varepsilon}$ and $L_{0,\varepsilon}$ preserves
		this space, we have
		\begin{equation*}
			(1-p_{0,\varepsilon})L_{0,\varepsilon}\Xi_{\varepsilon}=O(\varepsilon^{2}).
		\end{equation*}
		Differentiating this relation and $\Pi_{0,\varepsilon}\Xi_{\varepsilon}=\Xi_{\varepsilon}$
		at $\varepsilon=0$ and using $\Xi_{0}=0$, we obtain
		\begin{equation*}
			(1-p_{0})L_{0}\Xi'_{0}=0,\qquad \Xi'_{0}\in Z_{0}.
		\end{equation*}
		Thus $\Xi'_{0}\in V_{0}$, since $L_{0}$ is invertible on $Z_{0}\cap V_{0}^{\perp}$.
		On the other hand, the right Weyl reflection takes $\Xi_{\varepsilon}$ to $\Xi
		_{-\varepsilon}$, so $\Xi'_{0}$ is odd. Since the reflection fixes $V_{0}$ pointwise,
		$\Xi'_{0}=0$, as claimed.
		
		It follows that $L_{0,\varepsilon}\Psi_{\varepsilon}=O(\varepsilon^{2})$ also,
		so the error in the first expression in \eqref{eq:two-pairings} is $O(\varepsilon
		^{4})$. The error in the second is $O(\varepsilon^{3})$ since
		$\varrho_{0}=0$.
	\end{proof}
	
	We now exhibit a correction satisfying \eqref{eq:primitive-correction}. Write
	\begin{equation*}
		D\Theta_{\chi_\varepsilon}=T_{0}+\varepsilon T_{1}+\varepsilon^{2} T_{2}+O(\varepsilon
		^{3}).
	\end{equation*}
	Recall the change of coframe $P_{\varepsilon}$ of \eqref{eq:aw-coframe} and
	its expansion \eqref{eq:AW-expansion}. Since
	$\chi_{\varepsilon}=P_{\varepsilon}\chi_{0}$, differentiating $\Theta(P_{\varepsilon}
	\psi)=P_{\varepsilon}\Theta(\psi)$ at $\psi=\chi_{0}$ gives $D\Theta_{\chi_\varepsilon}
	P_{\varepsilon}=P_{\varepsilon} T_{0}$. Comparing coefficients yields
	\begin{equation}
		\label{eq:T-coefficients}T_{1}=P_{1}T_{0}-T_{0}P_{1},\qquad T_{2}=P_{2}T_{0}-
		T_{0}P_{2}-T_{1}P_{1} .
	\end{equation}
	In our coframe \eqref{eq:dual-differential} reads
	\begin{equation}
		\label{eq:T-zero}T_{0}[\Xi]=-*_{0}\Xi+\tfrac14\langle *_{0}\Xi,\varphi_{0}\rangle
		_{g_0}\varphi_{0}+ \sum_{i=1}^{7} \frac{\langle *_{0}\Xi,E_{i} \lrcorner \chi_{0}\rangle_{g_0}}{2(g_{0})_{ii}}
		\,(E_{i} \lrcorner \chi_{0}) .
	\end{equation}
	Here we have used $|\varphi_{0}|^{2}=7$ and $|E_{i} \lrcorner \chi_{0}|^{2}=4(g
	_{0})_{ii}$. The $P_{j}$ act diagonally on the forms $\alpha_{I}$, with eigenvalues
	given by the coefficients of $\varepsilon^{j}$ in the corresponding products of
	the factors in \eqref{eq:aw-coframe}. For example, \eqref{eq:AW-expansion} gives
	$P_{1}\Omega=\tfrac1{11}\sigma_{1}$ and $P_{1}\sigma_{1}=\tfrac1{11}\Omega$.
	
	Put
	\begin{equation*}
		\nu_{1}=m_{1}\nu,\qquad \nu_{2}=\sum_{i=2}^{3}(m_{1}\alpha_{i}-m_{i}\alpha_{1}
		)\wedge\sigma_{i} .
	\end{equation*}
	For the correction in Lemma~\ref{lem:primitive} we take
	\begin{equation}
		\label{eq:correction}
		\begin{aligned}
			\eta  & =\tfrac5{36}\nu_{1}+\tfrac{175}{9504}\nu_{2},                                                                                               \\
			\zeta & =\tfrac5{9504}\big(82\alpha_{1}\wedge \alpha_{\mathrm{V}}+108\alpha_{1}\wedge \alpha_{\mathrm{H}}+19(m_{2}\sigma_{3}-m_{3}\sigma_{2})\big),
		\end{aligned}
	\end{equation}
	where $\alpha_{\mathrm{V}}=\sum_{i=1}^{3}m_{i}\alpha_{i}$ and $\alpha_{\mathrm{H}}
	=\sum_{a=4}^{7}m_{a}\alpha_{a}$. The forms $\eta$ and $\zeta$ are invariant, and
	$\eta$ is odd under the right Weyl reflection. Using \eqref{eq:diff-linear} and
	\eqref{eq:T-coefficients}--\eqref{eq:T-zero}, one checks that
	\begin{equation*}
		T_{1}[\Psi_{0}]+T_{0}[K\beta+d\eta]-\tau\eta=d\zeta,
	\end{equation*}
	so that \eqref{eq:primitive-correction} holds.
	
	\Needspace{7\baselineskip}
	\begin{lemma}
		\label{lem:kq} We have $\kappa_{q}=-95/8712$ and $\kappa_{aq}=10/363$.
	\end{lemma}
	
	\begin{proof}
		For invariant $3$-forms $\beta_{1},\beta_{2}$ denote by $\Upsilon_{j}(\beta_{1}
		,\beta_{2})$ and $\widetilde\Upsilon_{j}(\beta_{2})$ the coefficients of $\varepsilon
		^{j}$ in the $7$-forms
		\begin{equation*}
			d_{\varepsilon} \beta_{2}\wedge\big(D\Theta_{\chi_\varepsilon}[d_{\varepsilon}
			\beta_{1}]-\tau \beta_{1}\big), \qquad d_{\varepsilon} \beta_{2}\wedge \varrho
			_{\varepsilon},
		\end{equation*}
		respectively. By Lemma~\ref{lem:primitive} we may use
		$d_{\varepsilon}(\beta+\varepsilon\eta)$ in \eqref{eq:two-pairings}. This
		gives
		\begin{equation}
			\label{eq:paired-coefficients}
			\begin{aligned}
				\kappa_{q}  & =\mean{\Upsilon_2(\beta,\beta)+\Upsilon_1(\beta,\eta)},         \\
				\kappa_{aq} & =\mean{\widetilde\Upsilon_2(\beta)+\widetilde\Upsilon_1(\eta)}.
			\end{aligned}
		\end{equation}
		Indeed \eqref{eq:primitive-correction} gives $\mean{\Upsilon_0(\eta,\beta_2)+\Upsilon_1(\beta,\beta_2)}
		=0$ by Stokes's theorem. Taking $\beta_{2}=\eta$ and using the symmetry of
		the integrated Hessian gives the first line. The second uses $\varrho_{0}=0$.
		
		To calculate the forms in \eqref{eq:paired-coefficients}, write $\varrho_{j}$
		for the coefficient of $\varepsilon^{j}$ in $\varrho_{\varepsilon}$. Since
		$d_{\varepsilon}\beta=\Psi_{0}+\varepsilon K\beta$, we obtain
		\begin{equation*}
			\begin{aligned}
				\Upsilon_{2}(\beta,\beta)     & =K\beta\wedge T_{0}[K\beta] +2K\beta\wedge T_{1}[\Psi_{0}]+\Psi_{0}\wedge T_{2}[\Psi_{0}],                                   \\
				\Upsilon_{1}(\beta,\beta_{2}) & =d\beta_{2}\wedge\big(T_{1}[\Psi_{0}]+T_{0}[K\beta]\big),                                                                    \\
				\widetilde\Upsilon_{2}(\beta) & =\Psi_{0}\wedge \varrho_{2}+K\beta\wedge \varrho_{1},\qquad \widetilde\Upsilon_{1}(\beta_{2})=d\beta_{2}\wedge \varrho_{1} .
			\end{aligned}
		\end{equation*}
		Here we used the symmetry of $T_{1}$ in the wedge pairing, obtained by
		differentiating that of $D\Theta_{\chi_\varepsilon}$.
		
		It remains to compute $\varrho_{1}$ and $\varrho_{2}$. Differentiating the reference
		form \eqref{eq:referencefour} using \eqref{eq:d-restricted} gives
		\begin{equation}
			\label{eq:dotchi}\tau\dot\chi_{\varepsilon} =d_{\varepsilon}\dot{\overline\varphi}
			-\Omega\wedge(Y \lrcorner \varphi_{\varepsilon})-\varepsilon m_{8} K\varphi
			_{\varepsilon} .
		\end{equation}
		The last term comes from differentiating $\lambda_{s}^{-1}$. The constant
		coefficient of $\dot\chi_{\varepsilon}$ is
		$\tfrac52 *_{0}(\alpha_{\mathrm{V}}\wedge\Omega)$ by \eqref{eq:BGM-first}.
		For the next two coefficients use \eqref{eq:AW-form-coefficients}.
		Multiplying out $D\Theta_{\chi_\varepsilon}[\dot\chi_{\varepsilon}]$ in
		\eqref{eq:mixed} gives
		\begin{equation*}
			\varrho_{1}=T_{1}[\dot\chi^{(0)}]+T_{0}[\dot\chi^{(1)}],\qquad \varrho_{2}=
			T_{2}[\dot\chi^{(0)}]+T_{1}[\dot\chi^{(1)}]+T_{0}[\dot\chi^{(2)}],
		\end{equation*}
		where $\dot\chi^{(j)}$ denotes the coefficient of $\varepsilon^{j}$ in $\dot\chi
		_{\varepsilon}$.
		
		Using \eqref{eq:diff-linear} to perform the differentiations, we may regard the
		integrands, divided by $\vol_{g_0}$, as quadratic forms on $\mathfrak{su}(3)$
		with coordinates $m_{1},\ldots,m_{8}$. The right $\mathrm{T}^2$ action rotates each of the
		pairs $(m_{2},m_{3})$, $(m_{4},m_{5})$ and $(m_{6},m_{7})$ with distinct weights
		up to sign, while the right Weyl reflection swaps $(m_{4},m_{5})$ and $(m_{6},m_{7})$ and
		sends $m_{1}$ to $-m_1$. It preserves the integrands, since
		$\Upsilon_{2},\widetilde\Upsilon_{2}$ are even and
		$\Upsilon_{1},\widetilde\Upsilon_{1}$ and the $\nu_{i}$ are odd. Thus each of
		the quadratic forms is a linear combination of the four expressions at the head
		of the following table. The four columns are obtained by evaluating these
		quadratic forms on $E_{1},E_{2},E_{4},E_{8}$, respectively. The factors in
		the left-hand column have been chosen to clear denominators.
		\begin{equation*}
			\renewcommand{\arraystretch}{1.18}
			\begin{array}{l|rrrr}
				& m_1^2 & m_2^2+m_3^2 & \sum_{j=4}^7m_j^2 & m_8^2 \\
				\hline
				(470448/5)\,\Upsilon_2(\beta,\beta) & -165  & -200        & 99                & -9288 \\
				594\,\Upsilon_1(\beta,\nu_1)        & -27   & 0           & 13                & 0     \\
				1485\,\Upsilon_1(\beta,\nu_2)       & -46   & 60          & -23               & 0     \\
				\hline
				78408\,\widetilde\Upsilon_2(\beta)  & 750   & 720         & 55                & 5940  \\
				132\,\widetilde\Upsilon_1(\nu_1)    & 24    & 0           & -1                & 0     \\
				165\,\widetilde\Upsilon_1(\nu_2)    & 24    & -24         & -2                & 0
			\end{array}
		\end{equation*}
		
		\Needspace{15\baselineskip} To illustrate how these entries are calculated, we compute the first entry in the
		second row. To evaluate at $E_{1}$, we may replace $A_{v}$ by $E_{1}$ in the
		definition of $Z_{v}$ and evaluate at $g=e$. Then $\alpha_{\mathrm{V}}=\alpha
		_{1}$, $m_{8}=0$, and $dm_{1}=dm_{8}=0$ since $dZ_{v}=[E_{1},\mu]$ has zero diagonal
		at $e$. Thus $d\nu_{1}=d\nu$ and \eqref{eq:AS-form} gives
		\begin{equation*}
			\gamma=\tfrac{25}{36}\alpha_{1}\wedge\Omega,\qquad \Psi_{0}=\tfrac{25}{36}\alpha
			_{23}\wedge\Omega,\qquad K\beta=-\tfrac{125}{216}\alpha_{4567}.
		\end{equation*}
		Using $P_{1}\Omega=\tfrac1{11}\sigma_{1}$ in \eqref{eq:T-coefficients} and
		applying \eqref{eq:T-zero}, we get
		\begin{equation*}
			\begin{aligned}
				T_{1}[\Psi_{0}] & =\tfrac{25}{396}\bigl(\alpha_{1}\wedge\sigma_{1}-T_{0}[\alpha_{23}\wedge\sigma_{1}]\bigr) \\
				& =\tfrac{25}{396}\left(2\alpha_{1}\wedge\sigma_{1}-\tfrac15\varphi_{0}\right),             \\
				T_{0}[K\beta]   & =\tfrac5{54}\left(\nu-\tfrac14\varphi_{0}\right).
			\end{aligned}
		\end{equation*}
		Hence
		\begin{equation*}
			\frac{\Upsilon_{1}(\beta,\nu_{1})}{\vol_{g_0}}=\frac{d\nu\wedge\bigl(T_{1}[\Psi_{0}]+T_{0}[K\beta]\bigr)}{\vol_{g_0}}
			= -\tfrac{27}{594}.
		\end{equation*}
		
		To average the columns, note that $m_{1}^{2}+m_{2}^{2}+m_{3}^{2}$, $\sum_{j=4}
		^{7}m_{j}^{2}$ and $m_{8}^{2}$ are right $\mathrm{U}(2)$-invariant. By
		\eqref{eq:orbit-representative} they are $\tfrac94(1-p)^{2}$, $9p(1-p)$ and
		$\tfrac14(1-3p)^{2}$, respectively. The averages of
		$m_{1}^{2},m_{2}^{2},m_{3}^{2}$ are equal by right $\SU(2)$-symmetry, so \eqref{eq:moments}
		gives the four column averages $(3,6,12,1)/8$. Substituting \eqref{eq:correction}
		in \eqref{eq:paired-coefficients} gives
		\begin{equation*}
			\kappa_{q} = -\tfrac{95}{8712}, \quad \kappa_{aq}= \tfrac{10}{363}. \qedhere
		\end{equation*}
	\end{proof}
	
	This completes the proof of Proposition~\ref{prop:reduced-hitchin}.
	
	\subsection{The bifurcation diagram}
	\label{ssect:bif-diagram}
	
	By Theorem~\ref{thm:transverseLS}, the nearby $\mathrm{T}^{4}$-invariant transverse
	nearly parallel structures in the slice correspond to the critical points of $f
	_{s}$. We begin the analysis of these critical points by rescaling $z$ and $q$ to clear coefficients. Let
	\begin{equation*}
		c(u)=\tfrac{48}{19}z,\qquad t=\tfrac{95}{1452}\varepsilon^{2}.
	\end{equation*}
	In these coordinates the Taylor expansion of Proposition \ref{prop:reduced-hitchin} becomes
	\begin{equation}\label{eq:nicefexpand}
		\Re(\tfrac{1}{3} z^3 - \tfrac{1}{2} a z^2 + t \overline{a} z) - \tfrac{1}{2} t \left\lvert z \right\rvert^2 + O((\lvert z \rvert + \lvert a \rvert + t))^4.
	\end{equation}
	Writing $z = x + i y$ and applying $\partial_x + i \partial_y,$ the critical
	point equation reads
	\begin{equation}\label{eq:nicefcritexpand}
		\overline{z(z-a)}-t(z-a)+R(a,t,z)=0,\qquad R=O\big((|z|+|a
		|+t)^{3}\big).
	\end{equation}
	Since $f$ is smooth in $q=\varepsilon^{2}$, Taylor's theorem also gives
	$D_{z}R=O((|z|+|a|+t)^{2})$.
	
	To study \eqref{eq:nicefcritexpand} along a ray $a=tb$, $t>0$, put $z=t\zeta$. The expansion 
	\eqref{eq:nicefexpand} becomes $t^3 h_b(\zeta) + O(t^4),$ where
	\begin{equation*}
		h_{b}(\zeta)=\Re\bigl(\tfrac13\zeta^{3}-\tfrac12 b\zeta^{2}+\bar b\zeta\bigr)
		-\tfrac12|\zeta|^{2}.
	\end{equation*}
	The critical points of $h_{b}$ turn out to have a particularly simple description in terms
	of the spectrum of an element of $\SU(3)$.
	
	An element $U \in \SU(3)$ is determined up to conjugacy by its trace $\beta = \operatorname{tr}U,$ since the equations $\det U = 1$ and $U^* = U^{-1}$ imply the characteristic polynomial of $U$ is given by
	\begin{equation*}
		p_\beta(\lambda) = \lambda^3 - \beta \lambda^2 + \overline{\beta} \lambda - 1.
	\end{equation*}
	Recall the solid deltoid
	\begin{equation*}
		\mathcal{D}=\{\operatorname{tr}U\mid U\in\SU(3)\}.
	\end{equation*}
	For $\beta \in \C,$ we have $\beta \in \mathcal{D}$ if and only if the three roots of $p_\beta$ lie on the unit circle $\lvert \lambda \rvert =1$. On the other hand, if $\beta \notin \mathcal{D},$ then because the map $\lambda \mapsto 1/ \overline{\lambda}$ permutes the roots of $p_\beta,$ precisely one of the roots of $p_{\beta}$ lies on the unit circle. Moreover, $\beta \in \partial \mathcal{D}$ if and only if $p_\beta$ has a repeated root.
	
	\def\HBpalette{A} 
\begin{figure}[!tbp]
	\centering
	\providecommand{\HBpalette}{A}
	\providecommand{\HBshading}{1}
	\definecolor{HBink}{HTML}{2B343C}
	\definecolor{HBrim}{HTML}{D55E00}
	\definecolor{HBpoint}{HTML}{43213E}
	\definecolor{HBblue}{HTML}{0072B2}
	\def\HBset#1#2#3{%
		\definecolor{HBline}{HTML}{#1}\definecolor{HBheavy}{HTML}{#2}%
		\def\HBnext{0}%
		\HBcolours#3 END }
	\def\HBstop{END}
	\def\HBcolours#1 {%
		\def\HBthis{#1}%
		\ifx\HBthis\HBstop\else
		\definecolor{HBc\HBnext}{HTML}{#1}%
		\edef\HBnext{\the\numexpr\HBnext+1\relax}%
		\expandafter\HBcolours
		\fi}
	\def\HBpaletteA{\HBset{294E63}{005C8F}{346787 5295BF 7BBDE0 9DD6F1 C2E7F7 D9F0F9 EFF8FC FDFCF5 FFF2D2 FDE3A2 F8C563 E69F00}}
	\def\HBpaletteB{\HBset{25475F}{43213E}{294357 365F7D 4D82A4 71A7C6 95C6DF B2DDF2 C2E7F7 D1EFFB E1F4FD EFF9FF F7FCFF FFFFFF}}
	\def\HBpaletteC{\HBset{544359}{43213E}{472B4C 785379 9B7F9D BCA3BB D6C4D5 E9DCE5 F6EFF4 FFFBF6 FDECD8 FBD7B2 F1B684 DE8851}}
	\def\HBpaletteD{\HBset{284954}{174D62}{194F5A 307681 59A0A5 87C6C3 ABDED4 D3EFE4 EBF7EB FFFDF0 F7EDC6 EDD696 DEBA73 CE974C}}
	\csname HBpalette\HBpalette\endcsname
	\tikzset{
		HB picture/.style={x=1bp,y=1bp,line join=round,line cap=round,
			every node/.style={font=\rmfamily\fontsize{9.5}{11}\selectfont,
				text=HBink,inner sep=0pt,outer sep=0pt}},
		HB legend/.style={anchor=west,font=\rmfamily\fontsize{9.2}{11}\selectfont},
		HB thin/.style={draw=HBline,draw opacity=.72,line width=.28pt},
		HB level/.style={draw=HBheavy,line width=.58pt},
		HB unit/.style={draw=HBrim,line width=.54pt,dash pattern=on 1.95pt off 1.4pt,
			preaction={draw=white,solid,line width=.92pt}}
	}
	\def\HBmark#1#2#3{%
		\begin{scope}[shift={(#1,#2)},scale=\HBinverse]
			\ifcase#3\relax
			\filldraw[fill=HBink,draw=white,line width=.47pt] (0,0) circle (1.56bp);
			\or
			\filldraw[fill=HBblue,draw=white,line width=.17pt] (0,0) circle (1.295bp);
			\fill[white] (0,0) circle (.59bp);
			\or
			\filldraw[fill=HBpoint,draw=white,line width=.54pt]
			(0,2.70)--(-2.70,0)--(0,-2.70)--(2.70,0)--cycle;
			\fi
	\end{scope}}
	\def\HBinverse{1}
	\def\HBkeyWide{%
		\HBmark{0}{0}{1}\node[HB legend] at (10,0) {local maximum};
		\HBmark{0}{-18.5}{0}\node[HB legend] at (10,-18.5) {saddle};
		\HBmark{0}{-37}{2}\node[HB legend] at (10,-37) {degenerate point};
		\draw[HB level] (103,-9.25)--(116,-9.25);
		\node[HB legend] at (123,-9.25) {critical level};
		\draw[HB unit] (103,-27.75)--(116,-27.75);
		\node[HB legend] at (123,-27.75) {$|\zeta|=1$};}
	
	\def\Hm#1 #2 {\pgfpathmoveto{\pgfqpoint{#1bp}{#2bp}}}
	\def\Hl#1 #2 {\pgfpathlineto{\pgfqpoint{#1bp}{#2bp}}}
	\def\Hc#1 #2 #3 #4 #5 #6 {\pgfpathcurveto
		{\pgfqpoint{#1bp}{#2bp}}{\pgfqpoint{#3bp}{#4bp}}{\pgfqpoint{#5bp}{#6bp}}}
	\def\HBmix#1#2#3{%
		\colorlet{HBcurrent}{HBc#1!#3!HBc#2}%
		\convertcolorspec{named}{HBcurrent}{HTML}\HBvalue
		\expandafter\let\csname HBpixel\the\count255\endcsname\HBvalue
		\advance\count255 by 1\relax}
	\def\HBspan#1#2{%
		\HBmix{#1}{#2}{100}\HBmix{#1}{#2}{95}\HBmix{#1}{#2}{90}\HBmix{#1}{#2}{85}\HBmix{#1}{#2}{80}%
		\HBmix{#1}{#2}{75}\HBmix{#1}{#2}{70}\HBmix{#1}{#2}{65}\HBmix{#1}{#2}{60}\HBmix{#1}{#2}{55}%
		\HBmix{#1}{#2}{50}\HBmix{#1}{#2}{45}\HBmix{#1}{#2}{40}\HBmix{#1}{#2}{35}\HBmix{#1}{#2}{30}%
		\HBmix{#1}{#2}{25}\HBmix{#1}{#2}{20}\HBmix{#1}{#2}{15}\HBmix{#1}{#2}{10}\HBmix{#1}{#2}{5}}
	\def\HBshade#1{\csname HBpixel\number\numexpr
		\ifnum#1<-90000 0\else\ifnum#1<-50000 (#1+90000)*20/40000\else
		\ifnum#1<-30000 20+(#1+50000)*20/20000\else\ifnum#1<-18000 40+(#1+30000)*20/12000\else
		\ifnum#1<-10000 60+(#1+18000)*20/8000\else\ifnum#1<-4500 80+(#1+10000)*20/5500\else
		\ifnum#1<-1600 100+(#1+4500)*20/2900\else\ifnum#1<0 120+(#1+1600)*20/1600\else
		\ifnum#1<20000 140+#1*20/5000\else 220\fi\fi\fi\fi\fi\fi\fi\fi\fi\relax\endcsname}
	\def\HBaxis#1{%
		#1{00}{-18000}#1{03}{-17576}#1{06}{-17153}#1{09}{-16729}#1{0C}{-16306}%
		#1{0F}{-15882}#1{12}{-15459}#1{15}{-15035}#1{18}{-14612}#1{1B}{-14188}%
		#1{1E}{-13765}#1{21}{-13341}#1{24}{-12918}#1{27}{-12494}#1{2A}{-12071}%
		#1{2D}{-11647}#1{30}{-11224}#1{33}{-10800}#1{36}{-10376}#1{39}{-9953}%
		#1{3C}{-9529}#1{3F}{-9106}#1{42}{-8682}#1{45}{-8259}#1{48}{-7835}%
		#1{4B}{-7412}#1{4E}{-6988}#1{51}{-6565}#1{54}{-6141}#1{57}{-5718}%
		#1{5A}{-5294}#1{5D}{-4871}#1{60}{-4447}#1{63}{-4024}#1{66}{-3600}%
		#1{69}{-3176}#1{6C}{-2753}#1{6F}{-2329}#1{72}{-1906}#1{75}{-1482}%
		#1{78}{-1059}#1{7B}{-635}#1{7E}{-212}#1{81}{212}#1{84}{635}%
		#1{87}{1059}#1{8A}{1482}#1{8D}{1906}#1{90}{2329}#1{93}{2753}%
		#1{96}{3176}#1{99}{3600}#1{9C}{4024}#1{9F}{4447}#1{A2}{4871}%
		#1{A5}{5294}#1{A8}{5718}#1{AB}{6141}#1{AE}{6565}#1{B1}{6988}%
		#1{B4}{7412}#1{B7}{7835}#1{BA}{8259}#1{BD}{8682}#1{C0}{9106}%
		#1{C3}{9529}#1{C6}{9953}#1{C9}{10376}#1{CC}{10800}#1{CF}{11224}%
		#1{D2}{11647}#1{D5}{12071}#1{D8}{12494}#1{DB}{12918}#1{DE}{13341}%
		#1{E1}{13765}#1{E4}{14188}#1{E7}{14612}#1{EA}{15035}#1{ED}{15459}%
		#1{F0}{15882}#1{F3}{16306}#1{F6}{16729}#1{F9}{17153}#1{FC}{17576}%
		#1{FF}{18000}}
	\def\HBrowmesh#1#2{\HBaxis{\HBvertex{#1}{#2}}}
	\def\HBvertex#1#2#3#4{#3#1\expandafter\HBshade\expandafter{\number\numexpr
			#4*(\HBX+#4*(#4/3-(\HBX+10000)/2)/10000)/10000
			+\HBY*(10000+#4)/10000*#2/10000
			+((\HBX-10000)/2-#4)*#2/10000*#2/10000\relax}}
	\def\HBfield#1#2{%
		\begingroup
		\count255=0\relax
		\HBspan01\HBspan12\HBspan23\HBspan34\HBspan45\HBspan56\HBspan67\HBspan78%
		\HBspan89\HBspan9{10}\HBspan{10}{11}\HBmix{11}{11}{100}%
		\edef\HBX{\number\numexpr\dimexpr#1pt\relax*10000/65536\relax}%
		\edef\HBY{\number\numexpr\dimexpr#2pt\relax*10000/65536\relax}%
		\edef\HBdata{\HBaxis\HBrowmesh}%
		\def\HBattr{/ShadingType 5 /VerticesPerRow 86 /ColorSpace /DeviceRGB
			/BitsPerCoordinate 8 /BitsPerComponent 8 /Decode [0 134 0 134 0 1 0 1 0 1]}%
		\ifdefined\directlua
		\edef\HBobj{\directlua{tex.sprint(pdf.immediateobj("stream",
			string.gsub("\HBdata","..",function(c) return string.char(tonumber(c,16)) end),"\HBattr"))}}%
		\def\HBsave{\immediate\saveboxresource}\def\HBuse{\useboxresource\lastsavedboxresourceindex}%
		\def\HBinvoke{\pdfextension literal}%
		\else
		\immediate\pdfobj stream attr{\HBattr}{\pdfunescapehex{\HBdata}}%
		\edef\HBobj{\the\pdflastobj}%
		\def\HBsave{\immediate\pdfxform}\def\HBuse{\pdfrefxform\pdflastxform}%
		\def\HBinvoke{\pdfliteral}%
		\fi
		\setbox0=\hbox to 134bp{\vrule width0pt height134bp\HBinvoke{ /Field sh }\hss}%
		\HBsave resources{/Shading << /Field \HBobj\space 0 R >>}0
		\node[inner sep=0pt,outer sep=0pt,anchor=center] at (0,0){\HBuse};
		\endgroup}

	\def\HBtile#1#2#3{%
		\begin{scope}
			\clip (0,0) circle (67bp);
			\ifnum\HBshading=1\relax\HBfield{#2}{#3}\fi
			\draw[HB thin] \pgfextra{\csname H#1regular\endcsname
				\csname H#1oval\endcsname};
			\draw[HB unit] (0,0) circle (37.22222bp);
			\draw[HB level] \pgfextra{\csname H#1critical\endcsname};
			\csname H#1markers\endcsname
		\end{scope}
		\draw[HBink!42,line width=.34pt] (0,0) circle (67bp);}
	
	\def\HBpanel#1#2#3#4#5#6{%
		\begin{scope}[shift={(#1,#2)}]
			\begin{scope}[scale=\HBfactor,transform shape]
				\let\HBinverse\HBback
				\HBtile{#3}{#4}{#5}
			\end{scope}
			\node at (0,\HBbelow) {$b=#6$};
	\end{scope}}
	
	\def\HBthird{%
		\begin{tikzpicture}[HB picture]
			\path[use as bounding box] (0,0) rectangle (467,177);
			\begin{scope}[overlay]
				\def\HBfactor{0.5223881}\def\HBback{1.9142857}\def\HBbelow{-43.7}
				\HBpanel{36}{141}{A}{0}{0}{0}
				\HBpanel{112}{141}{B}{1}{0}{1}
				\HBpanel{188}{141}{C}{1.5}{0}{\tfrac32}
				\HBpanel{279}{141}{D}{1.3333333333}{0.3333333333}{\tfrac{4+i}{3}}
				\HBpanel{355}{141}{E}{1.4142135624}{0.4142135624}{\sqrt2+(\sqrt2-1)i}
				\HBpanel{431}{141}{F}{1.5}{0.5}{\tfrac{3+i}{2}}
				\HBpanel{36}{51}{G}{-0.5}{0}{-\tfrac12}
				\HBpanel{112}{51}{H}{-1}{0}{-1}
				\HBpanel{188}{51}{I}{-1.25}{0}{-\tfrac54}
				\begin{scope}[shift={(260,69.5)}]\HBkeyWide\end{scope}
			\end{scope}
	\end{tikzpicture}}
	\def\HAregular{%
		\Hm -63.9 21.608 \Hc -61.627 14.644 -60.48 7.324 -60.48 0 
		\Hm -63.9 -21.608 \Hc -61.627 -14.644 -60.48 -7.324 -60.48 -0 
		\Hm 13.183 -66.203 \Hc 22.994 -55.251 36.308 -47.558 50.695 -44.528 
		\Hm 13.183 66.203 \Hc 22.994 55.251 36.308 47.558 50.695 44.528 
		\Hm -59.828 31.157 \Hc -54.71 21.522 -52.17 10.905 -52.17 0 
		\Hm -59.828 -31.157 \Hc -54.71 -21.522 -52.17 -10.905 -52.17 -0 
		\Hm 2.913 -67.419 \Hc 5.291 -63.613 8.056 -60.052 11.167 -56.817 
		\Hc 20.116 -47.509 31.973 -40.766 44.558 -37.855 \Hc 48.616 -36.917 52.763 -36.378 56.925 -36.233 
		\Hm 2.913 67.419 \Hc 5.291 63.613 8.056 60.052 11.167 56.817 
		\Hc 20.116 47.509 31.973 40.766 44.558 37.855 \Hc 48.616 36.917 52.763 36.378 56.925 36.233 
		\Hm -56.069 37.545 \Hc -53.626 34.226 -51.484 30.686 -49.742 26.949 
		\Hc -45.823 18.542 -44.011 9.254 -44.011 0 
		\Hm -56.069 -37.545 \Hc -53.626 -34.226 -51.484 -30.686 -49.742 -26.949 
		\Hc -45.823 -18.542 -44.011 -9.254 -44.011 -0 
		\Hm -4.5 -67.376 \Hc -2.611 -63.053 -0.272 -58.928 2.549 -55.145 
		\Hc 9.517 -45.802 19.455 -38.51 30.198 -34.075 \Hc 36.101 -31.638 42.356 -30.061 48.728 -29.56 
		\Hc 52.663 -29.25 56.623 -29.348 60.545 -29.785 
		\Hm -4.5 67.376 \Hc -2.611 63.053 -0.272 58.928 2.549 55.145 
		\Hc 9.517 45.802 19.455 38.51 30.198 34.075 \Hc 36.101 31.638 42.356 30.061 48.728 29.56 
		\Hc 52.663 29.25 56.623 29.348 60.545 29.785 
		\Hm -54.013 40.417 \Hc -51.059 37.016 -48.415 33.339 -46.268 29.375 
		\Hc -41.384 20.356 -39.305 10.208 -39.305 0 
		\Hm -54.013 -40.417 \Hc -51.059 -37.016 -48.415 -33.339 -46.268 -29.375 
		\Hc -41.384 -20.356 -39.305 -10.208 -39.305 -0 
		\Hm -8.035 -67.099 \Hc -6.315 -62.084 -4.044 -57.254 -1.079 -52.851 
		\Hc 3.845 -45.539 10.56 -39.577 18.052 -34.991 \Hc 21.584 -32.829 25.3 -30.963 29.156 -29.452 
		\Hc 35.551 -26.946 42.251 -25.487 49.128 -25.37 \Hc 53.451 -25.296 57.77 -25.746 62.011 -26.569 
		\Hm -8.035 67.099 \Hc -6.315 62.084 -4.044 57.254 -1.079 52.851 
		\Hc 3.845 45.539 10.56 39.577 18.052 34.991 \Hc 21.584 32.829 25.3 30.963 29.156 29.452 
		\Hc 35.551 26.946 42.251 25.487 49.128 25.37 \Hc 53.451 25.296 57.77 25.746 62.011 26.569 
		\Hm -50.713 44.472 \Hc -46.604 40.901 -42.744 36.987 -39.657 32.486 
		\Hc -37.93 29.967 -36.461 27.276 -35.288 24.456 \Hc -33.307 19.695 -32.167 14.62 -31.562 9.51 
		\Hc -31.188 6.355 -31.016 3.176 -31.016 0 
		\Hm -50.713 -44.472 \Hc -46.604 -40.901 -42.744 -36.987 -39.657 -32.486 
		\Hc -37.93 -29.967 -36.461 -27.276 -35.288 -24.456 \Hc -33.307 -19.695 -32.167 -14.62 -31.562 -9.51 
		\Hc -31.188 -6.355 -31.016 -3.176 -31.016 -0 
		\Hm -13.187 -66.309 \Hc -11.975 -60.018 -10.171 -53.776 -7.048 -48.149 
		\Hc -5.374 -45.133 -3.339 -42.331 -1.023 -39.777 \Hc 3.23 -35.087 8.399 -31.162 13.794 -27.877 
		\Hc 17.942 -25.35 22.309 -23.152 26.854 -21.431 \Hc 32.258 -19.386 37.897 -18.076 43.69 -17.972 
		\Hc 50.613 -17.847 57.367 -19.443 63.874 -21.684 
		\Hm -13.187 66.309 \Hc -11.975 60.018 -10.171 53.776 -7.048 48.149 
		\Hc -5.374 45.133 -3.339 42.331 -1.023 39.777 \Hc 3.23 35.087 8.399 31.162 13.794 27.877 
		\Hc 17.942 25.35 22.309 23.152 26.854 21.431 \Hc 32.258 19.386 37.897 18.076 43.69 17.972 
		\Hc 50.613 17.847 57.367 19.443 63.874 21.684 
		\Hm -48.689 46.692 \Hc -46.164 44.892 -43.68 43.029 -41.301 41.038 
		\Hc -38.368 38.582 -35.577 35.918 -33.254 32.869 \Hc -31.846 31.021 -30.625 29.035 -29.632 26.935 
		\Hc -27.322 22.05 -26.26 16.669 -25.685 11.328 \Hc -25.28 7.568 -25.114 3.781 -25.114 0 
		\Hm -48.689 -46.692 \Hc -46.164 -44.892 -43.68 -43.029 -41.301 -41.038 
		\Hc -38.368 -38.582 -35.577 -35.918 -33.254 -32.869 \Hc -31.846 -31.021 -30.625 -29.035 -29.632 -26.935 
		\Hc -27.322 -22.05 -26.26 -16.669 -25.685 -11.328 \Hc -25.28 -7.568 -25.114 -3.781 -25.114 -0 
		\Hm -16.109 -65.684 \Hc -15.819 -62.636 -15.457 -59.592 -14.939 -56.574 
		\Hc -14.193 -52.227 -13.118 -47.892 -11.241 -43.883 \Hc -9.848 -40.91 -8.007 -38.178 -5.825 -35.728 
		\Hc -3.499 -33.117 -0.837 -30.82 1.948 -28.713 \Hc 4.462 -26.811 7.088 -25.057 9.774 -23.407 
		\Hc 12.182 -21.928 14.644 -20.532 17.153 -19.23 \Hc 19.59 -17.965 22.074 -16.785 24.615 -15.743 
		\Hc 28.899 -13.986 33.388 -12.602 38.02 -12.205 \Hc 40.3 -12.009 42.595 -12.059 44.865 -12.336 
		\Hc 48.715 -12.805 52.463 -13.893 56.099 -15.216 \Hc 59.041 -16.287 61.924 -17.517 64.773 -18.816 
		\Hm -16.109 65.684 \Hc -15.819 62.636 -15.457 59.592 -14.939 56.574 
		\Hc -14.193 52.227 -13.118 47.892 -11.241 43.883 \Hc -9.848 40.91 -8.007 38.178 -5.825 35.728 
		\Hc -3.499 33.117 -0.837 30.82 1.948 28.713 \Hc 4.462 26.811 7.088 25.057 9.774 23.407 
		\Hc 12.182 21.928 14.644 20.532 17.153 19.23 \Hc 19.59 17.965 22.074 16.785 24.615 15.743 
		\Hc 28.899 13.986 33.388 12.602 38.02 12.205 \Hc 40.3 12.009 42.595 12.059 44.865 12.336 
		\Hc 48.715 12.805 52.463 13.893 56.099 15.216 \Hc 59.041 16.287 61.924 17.517 64.773 18.816 
		\Hm -45.767 49.602 \Hc -43.645 48.548 -41.506 47.523 -39.334 46.576 
		\Hc -37.918 45.958 -36.486 45.372 -35.029 44.859 \Hc -32.685 44.034 -29.546 43.101 -27.062 43.662 
		\Hc -25.558 44.002 -24.429 44.884 -23.587 46.161 \Hc -22.52 47.779 -21.946 49.851 -21.543 51.726 
		\Hc -21.194 53.35 -20.951 54.996 -20.751 56.644 \Hc -20.434 59.27 -20.23 61.91 -20.066 64.55 
		\Hm -45.767 -49.602 \Hc -43.645 -48.548 -41.506 -47.523 -39.334 -46.576 
		\Hc -37.918 -45.958 -36.486 -45.372 -35.029 -44.859 \Hc -32.685 -44.034 -29.546 -43.101 -27.062 -43.662 
		\Hc -25.558 -44.002 -24.429 -44.884 -23.587 -46.161 \Hc -22.52 -47.779 -21.946 -49.851 -21.543 -51.726 
		\Hc -21.194 -53.35 -20.951 -54.996 -20.751 -56.644 \Hc -20.434 -59.27 -20.23 -61.91 -20.066 -64.55 
		\Hm -13.373 0 \Hc -13.373 -2.03 -13.285 -4.063 -13.066 -6.081 
		\Hc -12.765 -8.848 -12.097 -13.001 -9.961 -15.013 \Hc -9.143 -15.784 -8.099 -16.217 -6.987 -16.34 
		\Hc -4.366 -16.629 -1.103 -15.4 1.264 -14.357 \Hc 3.429 -13.403 5.524 -12.286 7.553 -11.072 
		\Hc 9.452 -9.936 11.306 -8.708 13.039 -7.33 \Hc 14.623 -6.07 16.362 -4.497 17.352 -2.707 
		\Hc 17.811 -1.877 18.115 -0.955 18.115 -0 
		\Hm -13.373 0 \Hc -13.373 2.03 -13.285 4.063 -13.066 6.081 
		\Hc -12.765 8.848 -12.097 13.001 -9.961 15.013 \Hc -9.143 15.784 -8.099 16.217 -6.987 16.34 
		\Hc -4.366 16.629 -1.103 15.4 1.264 14.357 \Hc 3.429 13.403 5.524 12.286 7.553 11.072 
		\Hc 9.452 9.936 11.306 8.708 13.039 7.33 \Hc 14.623 6.07 16.362 4.497 17.352 2.707 
		\Hc 17.811 1.877 18.115 0.955 18.115 0 
		\Hm 51.092 0 \Hc 51.092 -2.966 53.84 -5.685 55.906 -7.509 
		\Hc 57.076 -8.542 58.304 -9.508 59.553 -10.442 \Hc 61.59 -11.966 63.689 -13.406 65.807 -14.813 
		\Hm 51.092 0 \Hc 51.092 2.966 53.84 5.685 55.906 7.509 
		\Hc 57.076 8.542 58.304 9.508 59.553 10.442 \Hc 61.59 11.966 63.689 13.406 65.807 14.813 
		\Hm -41.105 53.505 \Hc -33.355 52.356 -28.724 54.907 -25.782 62.356 
		\Hm -41.105 -53.505 \Hc -33.355 -52.356 -28.724 -54.907 -25.782 -62.356 
		\Hm 63.194 0 \Hc 63.194 -3.31 64.87 -6.296 66.871 -8.823 
		\Hm 63.194 0 \Hc 63.194 3.31 64.87 6.296 66.871 8.823 
	}
	\def\HAcritical{%
		\Hm -18.611 -67 \Hl -18.611 67 
		\Hm -46.882 -48.558 \Hl 37.222 -0 
		\Hm -46.882 48.558 \Hl 37.222 0 
		\Hm 37.222 -0 \Hl 65.454 -16.299 
		\Hm 37.222 0 \Hl 65.454 16.299 
	}
	\def\HAmarkers{%
		\HBmark{0.0000}{0.0000}{1}
		\HBmark{37.2222}{0.0000}{0}
		\HBmark{-18.6111}{32.2354}{0}
		\HBmark{-18.6111}{-32.2354}{0}
	}
	\def\HBregular{%
		\Hm -64.551 19.586 \Hc -62.93 13.191 -62.102 6.598 -62.102 0 
		\Hm -64.551 -19.586 \Hc -62.93 -13.191 -62.102 -6.598 -62.102 -0 
		\Hm -58.308 33.931 \Hc -53.054 23.342 -50.3 11.832 -50.3 0 
		\Hm -58.308 -33.931 \Hc -53.054 -23.342 -50.3 -11.832 -50.3 -0 
		\Hm -53.551 41.066 \Hc -50.932 37.163 -48.643 33.036 -46.781 28.718 
		\Hc -42.878 19.664 -40.913 9.855 -40.913 0 
		\Hm -53.551 -41.066 \Hc -50.932 -37.163 -48.643 -33.036 -46.781 -28.718 
		\Hc -42.878 -19.664 -40.913 -9.855 -40.913 -0 
		\Hm -49.668 45.648 \Hc -46.331 41.625 -43.343 37.307 -40.89 32.688 
		\Hc -35.524 22.586 -32.949 11.42 -32.949 -0 
		\Hm -49.668 -45.648 \Hc -46.331 -41.625 -43.343 -37.307 -40.89 -32.688 
		\Hc -35.524 -22.586 -32.949 -11.42 -32.949 -0 
		\Hm 33.774 -58.393 \Hc 36.88 -55.717 40.248 -53.347 43.8 -51.301 
		\Hm 33.774 58.393 \Hc 36.88 55.717 40.248 53.347 43.8 51.301 
		\Hm -46.174 49.181 \Hc -42.001 45.013 -38.171 40.478 -35.032 35.474 
		\Hc -33.065 32.338 -31.378 29.028 -30.011 25.587 \Hc -26.788 17.477 -25.348 8.709 -25.348 -0 
		\Hm -46.174 -49.181 \Hc -42.001 -45.013 -38.171 -40.478 -35.032 -35.474 
		\Hc -33.065 -32.338 -31.378 -29.028 -30.011 -25.587 \Hc -26.788 -17.477 -25.348 -8.709 -25.348 -0 
		\Hm 18.979 -64.774 \Hc 21.094 -61.452 23.556 -58.356 26.321 -55.551 
		\Hc 34.149 -47.608 44.375 -41.935 55.089 -38.945 
		\Hm 18.979 64.774 \Hc 21.094 61.452 23.556 58.356 26.321 55.551 
		\Hc 34.149 47.608 44.375 41.935 55.089 38.945 
		\Hm -44.358 50.873 \Hc -39.62 46.603 -35.199 41.933 -31.595 36.655 
		\Hc -29.486 33.566 -27.671 30.279 -26.205 26.838 \Hc -22.61 18.396 -21.116 9.143 -21.116 0 
		\Hm -44.358 -50.873 \Hc -39.62 -46.603 -35.199 -41.933 -31.595 -36.655 
		\Hc -29.486 -33.566 -27.671 -30.279 -26.205 -26.838 \Hc -22.61 -18.396 -21.116 -9.143 -21.116 -0 
		\Hm 14.3 -65.935 \Hc 16.418 -61.643 19.079 -57.631 22.266 -54.058 
		\Hc 31.323 -43.905 44.646 -37.082 57.95 -34.544 
		\Hm 14.3 65.935 \Hc 16.418 61.643 19.079 57.631 22.266 54.058 
		\Hc 31.323 43.905 44.646 37.082 57.95 34.544 
		\Hm -41.498 53.227 \Hc -35.552 48.699 -29.712 43.679 -25.137 37.735 
		\Hc -23.443 35.534 -21.925 33.199 -20.628 30.743 \Hc -18.214 26.173 -16.604 21.225 -15.595 16.164 
		\Hc -14.535 10.85 -14.092 5.414 -14.092 -0 
		\Hm -41.498 -53.227 \Hc -35.552 -48.699 -29.712 -43.679 -25.137 -37.735 
		\Hc -23.443 -35.534 -21.925 -33.199 -20.628 -30.743 \Hc -18.214 -26.173 -16.604 -21.225 -15.595 -16.164 
		\Hc -14.535 -10.85 -14.092 -5.414 -14.092 -0 
		\Hm 8.205 -67.056 \Hc 9.489 -62.794 11.19 -58.646 13.5 -54.832 
		\Hc 14.919 -52.491 16.559 -50.286 18.389 -48.251 \Hc 23.153 -42.953 29.125 -38.812 35.472 -35.632 
		\Hc 43.469 -31.625 52.235 -29.09 61.17 -28.48 
		\Hm 8.205 67.056 \Hc 9.489 62.794 11.19 58.646 13.5 54.832 
		\Hc 14.919 52.491 16.559 50.286 18.389 48.251 \Hc 23.153 42.953 29.125 38.812 35.472 35.632 
		\Hc 43.469 31.625 52.235 29.09 61.17 28.48 
		\Hm -39.8 54.474 \Hc -36.522 52.232 -33.292 49.913 -30.192 47.428 
		\Hc -26.122 44.167 -22.242 40.596 -19.093 36.419 \Hc -17.452 34.242 -16.027 31.906 -14.859 29.443 
		\Hc -12.294 24.032 -10.988 18.111 -10.284 12.191 \Hc -9.803 8.148 -9.597 4.071 -9.597 0 
		\Hm -39.8 -54.474 \Hc -36.522 -52.232 -33.292 -49.913 -30.192 -47.428 
		\Hc -26.122 -44.167 -22.242 -40.596 -19.093 -36.419 \Hc -17.452 -34.242 -16.027 -31.906 -14.859 -29.443 
		\Hc -12.294 -24.032 -10.988 -18.111 -10.284 -12.191 \Hc -9.803 -8.148 -9.597 -4.071 -9.597 -0 
		\Hm 5.11 -67.339 \Hc 6.115 -62.221 7.552 -57.133 9.967 -52.488 
		\Hc 11.274 -49.976 12.864 -47.618 14.706 -45.469 \Hc 17.848 -41.803 21.664 -38.763 25.733 -36.19 
		\Hc 28.449 -34.473 31.291 -32.955 34.213 -31.617 \Hc 43.143 -27.528 52.748 -25.137 62.594 -25.169 
		\Hm 5.11 67.339 \Hc 6.115 62.221 7.552 57.133 9.967 52.488 
		\Hc 11.274 49.976 12.864 47.618 14.706 45.469 \Hc 17.848 41.803 21.664 38.763 25.733 36.19 
		\Hc 28.449 34.473 31.291 32.955 34.213 31.617 \Hc 43.143 27.528 52.748 25.137 62.594 25.169 
		\Hm -37.56 56.071 \Hc -33.348 53.623 -29.145 51.154 -25.009 48.579 
		\Hc -22.549 47.047 -20.109 45.478 -17.746 43.801 \Hc -14.453 41.464 -11.152 38.844 -8.747 35.566 
		\Hc -7.814 34.294 -7.025 32.922 -6.388 31.48 \Hc -5.073 28.503 -4.392 25.281 -3.93 22.074 
		\Hc -3.568 19.552 -3.343 17.012 -3.179 14.471 \Hc -2.868 9.655 -2.767 4.825 -2.767 0 
		\Hm -37.56 -56.071 \Hc -33.348 -53.623 -29.145 -51.154 -25.009 -48.579 
		\Hc -22.549 -47.047 -20.109 -45.478 -17.746 -43.801 \Hc -14.453 -41.464 -11.152 -38.844 -8.747 -35.566 
		\Hc -7.814 -34.294 -7.025 -32.922 -6.388 -31.48 \Hc -5.073 -28.503 -4.392 -25.281 -3.93 -22.074 
		\Hc -3.568 -19.552 -3.343 -17.012 -3.179 -14.471 \Hc -2.868 -9.655 -2.767 -4.825 -2.767 -0 
		\Hm 1.273 -67.679 \Hc 1.454 -64.214 1.687 -60.749 2.09 -57.302 
		\Hc 2.533 -53.511 3.185 -49.517 4.626 -45.959 \Hc 5.326 -44.232 6.236 -42.594 7.362 -41.108 
		\Hc 9.332 -38.511 11.887 -36.419 14.571 -34.599 \Hc 16.282 -33.438 18.061 -32.378 19.874 -31.384 
		\Hc 23.529 -29.38 27.325 -27.628 31.2 -26.094 \Hc 38.181 -23.33 45.508 -21.268 53.013 -20.66 
		\Hc 56.728 -20.359 60.466 -20.424 64.17 -20.829 
		\Hm 1.273 67.679 \Hc 1.454 64.214 1.687 60.749 2.09 57.302 
		\Hc 2.533 53.511 3.185 49.517 4.626 45.959 \Hc 5.326 44.232 6.236 42.594 7.362 41.108 
		\Hc 9.332 38.511 11.887 36.419 14.571 34.599 \Hc 16.282 33.438 18.061 32.378 19.874 31.384 
		\Hc 23.529 29.38 27.325 27.628 31.2 26.094 \Hc 38.181 23.33 45.508 21.268 53.013 20.66 
		\Hc 56.728 20.359 60.466 20.424 64.17 20.829 
		\Hm -34.596 57.926 \Hc -31.906 56.716 -29.191 55.557 -26.428 54.523 
		\Hc -24.573 53.829 -22.694 53.189 -20.781 52.673 \Hc -18.154 51.965 -15.087 51.371 -12.375 51.855 
		\Hc -10.57 52.177 -9.017 52.997 -7.779 54.358 \Hc -5.872 56.455 -4.875 59.524 -4.218 62.221 
		\Hc -3.794 63.959 -3.479 65.723 -3.216 67.492 
		\Hm -34.596 -57.926 \Hc -31.906 -56.716 -29.191 -55.557 -26.428 -54.523 
		\Hc -24.573 -53.829 -22.694 -53.189 -20.781 -52.673 \Hc -18.154 -51.965 -15.087 -51.371 -12.375 -51.855 
		\Hc -10.57 -52.177 -9.017 -52.997 -7.779 -54.358 \Hc -5.872 -56.455 -4.875 -59.524 -4.218 -62.221 
		\Hc -3.794 -63.959 -3.479 -65.723 -3.216 -67.492 
		\Hm 9.127 -0 \Hc 9.127 -1.826 9.237 -3.655 9.491 -5.464 
		\Hc 9.711 -7.028 10.037 -8.587 10.558 -10.08 \Hc 12.368 -15.26 15.704 -17.021 21.017 -16.859 
		\Hc 23.276 -16.79 25.521 -16.423 27.738 -16.007 \Hc 30.038 -15.577 32.324 -15.075 34.616 -14.607 
		\Hc 37.428 -14.033 40.253 -13.503 43.104 -13.155 \Hc 46.326 -12.762 49.576 -12.612 52.818 -12.802 
		\Hc 57.201 -13.059 61.519 -13.933 65.726 -15.163 
		\Hm 9.127 0 \Hc 9.127 1.826 9.237 3.655 9.491 5.464 
		\Hc 9.711 7.028 10.037 8.587 10.558 10.08 \Hc 12.368 15.26 15.704 17.021 21.017 16.859 
		\Hc 23.276 16.79 25.521 16.423 27.738 16.007 \Hc 30.038 15.577 32.324 15.075 34.616 14.607 
		\Hc 37.428 14.033 40.253 13.503 43.104 13.155 \Hc 46.326 12.762 49.576 12.612 52.818 12.802 
		\Hc 57.201 13.059 61.519 13.933 65.726 15.163 
		\Hm -30.817 60.018 \Hc -26.515 58.824 -21.234 57.793 -16.845 59.032 
		\Hc -15.398 59.44 -14.035 60.111 -12.847 61.034 \Hc -10.857 62.58 -9.441 64.734 -8.386 66.996 
		\Hm -30.817 -60.018 \Hc -26.515 -58.824 -21.234 -57.793 -16.845 -59.032 
		\Hc -15.398 -59.44 -14.035 -60.111 -12.847 -61.034 \Hc -10.857 -62.58 -9.441 -64.734 -8.386 -66.996 
		\Hm 63.454 0 \Hc 63.454 -2.554 65.264 -4.748 67 -6.447 
		\Hm 63.454 0 \Hc 63.454 2.554 65.264 4.748 67 6.447 
	}
	\def\HBcritical{%
		\Hm 0 -67 \Hl 0 67 
		\Hm -36.766 -56.609 \Hc -30.417 -53.147 -24.052 -49.713 -17.658 -46.333 
		\Hc -11.911 -43.294 -6.142 -40.297 -0.329 -37.387 \Hc 6.796 -33.819 13.985 -30.36 21.329 -27.262 
		\Hc 25.081 -25.679 28.877 -24.193 32.738 -22.895 \Hc 38.953 -20.805 45.372 -19.202 51.931 -18.747 
		\Hc 56.18 -18.452 60.45 -18.654 64.66 -19.296 
		\Hm -36.766 56.609 \Hc -30.417 53.147 -24.052 49.713 -17.658 46.333 
		\Hc -11.911 43.294 -6.142 40.297 -0.329 37.387 \Hc 6.796 33.819 13.985 30.36 21.329 27.262 
		\Hc 25.081 25.679 28.877 24.193 32.738 22.895 \Hc 38.953 20.805 45.372 19.202 51.931 18.747 
		\Hc 56.18 18.452 60.45 18.654 64.66 19.296 
		\Hm -32.678 59.024 \Hc -30.244 58.139 -27.774 57.336 -25.254 56.734 
		\Hc -21.689 55.883 -17.467 55.283 -13.942 56.588 \Hc -12.738 57.034 -11.63 57.709 -10.68 58.572 
		\Hc -8.224 60.802 -6.855 64.12 -5.923 67.231 
		\Hm -32.678 -59.024 \Hc -30.244 -58.139 -27.774 -57.336 -25.254 -56.734 
		\Hc -21.689 -55.883 -17.467 -55.283 -13.942 -56.588 \Hc -12.738 -57.034 -11.63 -57.709 -10.68 -58.572 
		\Hc -8.224 -60.802 -6.855 -64.12 -5.923 -67.231 
		\Hm 37.222 -0 \Hc 37.448 -0 37.675 -0.026 37.899 -0.052 
		\Hc 38.321 -0.101 38.74 -0.169 39.156 -0.248 \Hc 40.722 -0.545 42.261 -0.982 43.779 -1.465 
		\Hc 47.294 -2.584 50.72 -3.978 54.103 -5.444 \Hc 58.289 -7.259 62.415 -9.213 66.511 -11.222 
		\Hm 37.222 0 \Hc 37.448 0 37.675 0.026 37.899 0.052 
		\Hc 38.321 0.101 38.74 0.169 39.156 0.248 \Hc 40.722 0.545 42.261 0.982 43.779 1.465 
		\Hc 47.294 2.584 50.72 3.978 54.103 5.444 \Hc 58.289 7.259 62.415 9.213 66.511 11.222 
	}
	\def\HBmarkers{%
		\HBmark{37.2222}{0.0000}{2}
		\HBmark{0.0000}{37.2222}{0}
		\HBmark{0.0000}{-37.2222}{0}
	}
	\def\HCregular{%
		\Hm -60.591 29.652 \Hc -56.866 20.21 -54.894 10.156 -54.894 0 
		\Hm -60.591 -29.652 \Hc -56.866 -20.21 -54.894 -10.156 -54.894 -0 
		\Hm -54.623 39.627 \Hc -52.192 35.512 -50.095 31.198 -48.414 26.723 
		\Hc -45.211 18.195 -43.55 9.111 -43.55 0 
		\Hm -54.623 -39.627 \Hc -52.192 -35.512 -50.095 -31.198 -48.414 -26.723 
		\Hc -45.211 -18.195 -43.55 -9.111 -43.55 -0 
		\Hm -50.117 45.155 \Hc -46.983 40.941 -44.2 36.462 -41.914 31.732 
		\Hc -37.122 21.813 -34.662 11.017 -34.662 -0 
		\Hm -50.117 -45.155 \Hc -46.983 -40.941 -44.2 -36.462 -41.914 -31.732 
		\Hc -37.122 -21.813 -34.662 -11.017 -34.662 -0 
		\Hm -46.545 48.829 \Hc -42.711 44.475 -39.235 39.793 -36.363 34.747 
		\Hc -34.424 31.338 -32.764 27.77 -31.426 24.083 \Hc -28.634 16.381 -27.261 8.188 -27.261 -0 
		\Hm -46.545 -48.829 \Hc -42.711 -44.475 -39.235 -39.793 -36.363 -34.747 
		\Hc -34.424 -31.338 -32.764 -27.77 -31.426 -24.083 \Hc -28.634 -16.381 -27.261 -8.188 -27.261 -0 
		\Hm -43.419 51.671 \Hc -38.793 47.143 -34.517 42.227 -30.988 36.789 
		\Hc -28.811 33.433 -26.928 29.888 -25.4 26.19 \Hc -21.981 17.912 -20.372 8.942 -20.372 0 
		\Hm -43.419 -51.671 \Hc -38.793 -47.143 -34.517 -42.227 -30.988 -36.789 
		\Hc -28.811 -33.433 -26.928 -29.888 -25.4 -26.19 \Hc -21.981 -17.912 -20.372 -8.942 -20.372 -0 
		\Hm -41.778 52.973 \Hc -36.645 48.321 -31.843 43.252 -27.898 37.542 
		\Hc -25.611 34.233 -23.627 30.716 -22.018 27.028 \Hc -18.314 18.537 -16.638 9.241 -16.638 -0 
		\Hm -41.778 -52.973 \Hc -36.645 -48.321 -31.843 -43.252 -27.898 -37.542 
		\Hc -25.611 -34.233 -23.627 -30.716 -22.018 -27.028 \Hc -18.314 -18.537 -16.638 -9.241 -16.638 -0 
		\Hm 31.373 -59.716 \Hc 36.923 -52.508 44.206 -46.753 52.289 -42.627 
		\Hm 31.373 59.716 \Hc 36.923 52.508 44.206 46.753 52.289 42.627 
		\Hm -39.338 54.822 \Hc -31.031 48.155 -23.158 40.604 -17.989 31.18 
		\Hc -15.302 26.28 -13.414 20.981 -12.246 15.521 \Hc -11.156 10.427 -10.661 5.207 -10.661 -0 
		\Hm -39.338 -54.822 \Hc -31.031 -48.155 -23.158 -40.604 -17.989 -31.18 
		\Hc -15.302 -26.28 -13.414 -20.981 -12.246 -15.521 \Hc -11.156 -10.427 -10.661 -5.207 -10.661 -0 
		\Hm 23 -63.426 \Hc 24.879 -59.579 27.203 -55.955 29.96 -52.677 
		\Hc 37.222 -44.043 47.554 -37.671 58.214 -34.113 
		\Hm 23 63.426 \Hc 24.879 59.579 27.203 55.955 29.96 52.677 
		\Hc 37.222 44.043 47.554 37.671 58.214 34.113 
		\Hm -37.946 55.786 \Hc -34.938 53.54 -31.989 51.212 -29.158 48.747 
		\Hc -23.144 43.51 -17.712 37.668 -13.896 30.611 \Hc -11.342 25.885 -9.601 20.765 -8.526 15.508 
		\Hc -7.483 10.413 -7.028 5.198 -7.028 0 
		\Hm -37.946 -55.786 \Hc -34.938 -53.54 -31.989 -51.212 -29.158 -48.747 
		\Hc -23.144 -43.51 -17.712 -37.668 -13.896 -30.611 \Hc -11.342 -25.885 -9.601 -20.765 -8.526 -15.508 
		\Hc -7.483 -10.413 -7.028 -5.198 -7.028 -0 
		\Hm 19.418 -64.653 \Hc 21.182 -59.888 23.544 -55.373 26.636 -51.332 
		\Hc 31.679 -44.738 38.436 -39.6 45.756 -35.768 \Hc 50.4 -33.336 55.317 -31.409 60.392 -30.089 
		\Hm 19.418 64.653 \Hc 21.182 59.888 23.544 55.373 26.636 51.332 
		\Hc 31.679 44.738 38.436 39.6 45.756 35.768 \Hc 50.4 33.336 55.317 31.409 60.392 30.089 
		\Hm -36.155 56.978 \Hc -32.411 54.446 -28.716 51.835 -25.156 49.048 
		\Hc -19.236 44.414 -13.572 39.223 -9.564 32.797 \Hc -8.244 30.683 -7.116 28.452 -6.184 26.141 
		\Hc -4.224 21.279 -3.127 16.105 -2.518 10.912 \Hc -2.093 7.292 -1.903 3.644 -1.903 0 
		\Hm -36.155 -56.978 \Hc -32.411 -54.446 -28.716 -51.835 -25.156 -49.048 
		\Hc -19.236 -44.414 -13.572 -39.223 -9.564 -32.797 \Hc -8.244 -30.683 -7.116 -28.452 -6.184 -26.141 
		\Hc -4.224 -21.279 -3.127 -16.105 -2.518 -10.912 \Hc -2.093 -7.292 -1.903 -3.644 -1.903 -0 
		\Hm 15.382 -65.785 \Hc 16.427 -61.285 17.859 -56.849 19.999 -52.742 
		\Hc 21.245 -50.35 22.729 -48.084 24.43 -45.99 \Hc 28.58 -40.877 33.927 -36.83 39.615 -33.571 
		\Hc 46.658 -29.537 54.584 -26.509 62.6 -25.133 
		\Hm 15.382 65.785 \Hc 16.427 61.285 17.859 56.849 19.999 52.742 
		\Hc 21.245 50.35 22.729 48.084 24.43 45.99 \Hc 28.58 40.877 33.927 36.83 39.615 33.571 
		\Hc 46.658 29.537 54.584 26.509 62.6 25.133 
		\Hm -33.969 58.313 \Hc -28.535 55.09 -23.114 51.837 -17.822 48.383 
		\Hc -15.284 46.726 -12.774 45.02 -10.354 43.192 \Hc -7.798 41.259 -5.322 39.183 -3.186 36.785 
		\Hc -1.129 34.476 0.498 31.931 1.674 29.067 \Hc 2.801 26.324 3.495 23.42 3.984 20.5 
		\Hc 4.377 18.15 4.639 15.78 4.833 13.406 \Hc 5.196 8.948 5.326 4.471 5.326 -0 
		\Hm -33.969 -58.313 \Hc -28.535 -55.09 -23.114 -51.837 -17.822 -48.383 
		\Hc -15.284 -46.726 -12.774 -45.02 -10.354 -43.192 \Hc -7.798 -41.259 -5.322 -39.183 -3.186 -36.785 
		\Hc -1.129 -34.476 0.498 -31.931 1.674 -29.067 \Hc 2.801 -26.324 3.495 -23.42 3.984 -20.5 
		\Hc 4.377 -18.15 4.639 -15.78 4.833 -13.406 \Hc 5.196 -8.948 5.326 -4.471 5.326 -0 
		\Hm 11.105 -66.674 \Hc 11.337 -63.501 11.633 -60.328 12.095 -57.18 
		\Hc 12.634 -53.516 13.392 -49.836 14.815 -46.402 \Hc 15.558 -44.609 16.491 -42.899 17.622 -41.322 
		\Hc 20.425 -37.411 24.318 -34.412 28.346 -31.853 \Hc 31.283 -29.987 34.354 -28.329 37.492 -26.826 
		\Hc 40.424 -25.421 43.423 -24.153 46.482 -23.05 \Hc 52.343 -20.937 58.459 -19.44 64.694 -19.084 
		\Hm 11.105 66.674 \Hc 11.337 63.501 11.633 60.328 12.095 57.18 
		\Hc 12.634 53.516 13.392 49.836 14.815 46.402 \Hc 15.558 44.609 16.491 42.899 17.622 41.322 
		\Hc 20.425 37.411 24.318 34.412 28.346 31.853 \Hc 31.283 29.987 34.354 28.329 37.492 26.826 
		\Hc 40.424 25.421 43.423 24.153 46.482 23.05 \Hc 52.343 20.937 58.459 19.44 64.694 19.084 
		\Hm -31.529 59.678 \Hc -27.705 57.76 -23.855 55.889 -19.941 54.161 
		\Hc -17.453 53.063 -14.936 52.019 -12.366 51.128 \Hc -10.819 50.592 -9.25 50.11 -7.651 49.757 
		\Hc -6.069 49.408 -4.434 49.169 -2.812 49.279 \Hc -0.929 49.406 0.753 50.041 2.092 51.403 
		\Hc 3.643 52.98 4.514 55.207 5.119 57.294 \Hc 5.485 58.558 5.768 59.845 6.007 61.139 
		\Hc 6.376 63.135 6.641 65.149 6.86 67.167 
		\Hm -31.529 -59.678 \Hc -27.705 -57.76 -23.855 -55.889 -19.941 -54.161 
		\Hc -17.453 -53.063 -14.936 -52.019 -12.366 -51.128 \Hc -10.819 -50.592 -9.25 -50.11 -7.651 -49.757 
		\Hc -6.069 -49.408 -4.434 -49.169 -2.812 -49.279 \Hc -0.929 -49.406 0.753 -50.041 2.092 -51.403 
		\Hc 3.643 -52.98 4.514 -55.207 5.119 -57.294 \Hc 5.485 -58.558 5.768 -59.845 6.007 -61.139 
		\Hc 6.376 -63.135 6.641 -65.149 6.86 -67.167 
		\Hm 16.606 0 \Hc 16.606 -2.438 16.751 -4.886 17.131 -7.296 
		\Hc 17.487 -9.556 18.068 -11.987 19.259 -13.966 \Hc 19.841 -14.933 20.596 -15.8 21.54 -16.428 
		\Hc 24.247 -18.233 28.044 -17.791 31.067 -17.211 \Hc 32.619 -16.913 34.155 -16.53 35.68 -16.119 
		\Hc 37.937 -15.512 40.176 -14.841 42.421 -14.194 \Hc 45.602 -13.276 48.799 -12.394 52.051 -11.765 
		\Hc 54.5 -11.292 56.98 -10.968 59.474 -10.882 \Hc 61.825 -10.802 64.18 -10.937 66.508 -11.272 
		\Hm 16.606 0 \Hc 16.606 2.438 16.751 4.886 17.131 7.296 
		\Hc 17.487 9.556 18.068 11.987 19.259 13.966 \Hc 19.841 14.933 20.596 15.8 21.54 16.428 
		\Hc 24.247 18.233 28.044 17.791 31.067 17.211 \Hc 32.619 16.913 34.155 16.53 35.68 16.119 
		\Hc 37.937 15.512 40.176 14.841 42.421 14.194 \Hc 45.602 13.276 48.799 12.394 52.051 11.765 
		\Hc 54.5 11.292 56.98 10.968 59.474 10.882 \Hc 61.825 10.802 64.18 10.937 66.508 11.272 
		\Hm -24.797 62.735 \Hc -19.35 61.38 -12.756 60.455 -7.599 63.246 
		\Hc -5.719 64.263 -4.133 65.733 -2.858 67.44 
		\Hm -24.797 -62.735 \Hc -19.35 -61.38 -12.756 -60.455 -7.599 -63.246 
		\Hc -5.719 -64.263 -4.133 -65.733 -2.858 -67.44 
	}
	\def\HCoval{%
		\Hm 46.528 0 \Hc 46.528 1.776 42.396 3.24 40.902 3.68 
		\Hc 39.703 4.033 38.469 4.289 37.222 4.387 \Hc 34.958 4.565 32.208 4.192 30.956 2.036 
		\Hc 30.598 1.42 30.41 0.712 30.41 0 \Hc 30.41 -0.712 30.598 -1.42 30.956 -2.036 
		\Hc 32.208 -4.192 34.958 -4.565 37.222 -4.387 \Hc 38.469 -4.289 39.703 -4.033 40.902 -3.68 
		\Hc 42.396 -3.24 46.528 -1.776 46.528 -0 
	}
	\def\HCcritical{%
		\Hm 9.306 -67 \Hl 9.306 67 
		\Hm -32.929 -58.869 \Hc -26.038 -55.043 -19.136 -51.238 -12.21 -47.477 
		\Hc -6.012 -44.111 0.204 -40.778 6.458 -37.518 \Hc 13.808 -33.686 21.208 -29.935 28.745 -26.482 
		\Hc 32.932 -24.564 37.164 -22.738 41.479 -21.128 \Hc 49.223 -18.237 57.194 -16.055 65.513 -16.119 
		\Hm -32.929 58.869 \Hc -26.038 55.043 -19.136 51.238 -12.21 47.477 
		\Hc -6.012 44.111 0.204 40.778 6.458 37.518 \Hc 13.808 33.686 21.208 29.935 28.745 26.482 
		\Hc 32.932 24.564 37.164 22.738 41.479 21.128 \Hc 49.223 18.237 57.194 16.055 65.513 16.119 
		\Hm -30.283 60.284 \Hc -26.884 58.732 -23.449 57.249 -19.941 55.963 
		\Hc -18.032 55.263 -16.099 54.622 -14.132 54.105 \Hc -11.083 53.305 -7.522 52.666 -4.403 53.399 
		\Hc -2.942 53.743 -1.582 54.417 -0.452 55.409 \Hc 1.685 57.286 2.903 60.056 3.748 62.712 
		\Hc 4.227 64.216 4.601 65.753 4.918 67.3 
		\Hm -30.283 -60.284 \Hc -26.884 -58.732 -23.449 -57.249 -19.941 -55.963 
		\Hc -18.032 -55.263 -16.099 -54.622 -14.132 -54.105 \Hc -11.083 -53.305 -7.522 -52.666 -4.403 -53.399 
		\Hc -2.942 -53.743 -1.582 -54.417 -0.452 -55.409 \Hc 1.685 -57.286 2.903 -60.056 3.748 -62.712 
		\Hc 4.227 -64.216 4.601 -65.753 4.918 -67.3 
		\Hm 27.917 0 \Hc 27.917 -1.279 28.268 -2.57 28.997 -3.629 
		\Hc 31.703 -7.56 38.018 -6.317 41.875 -5.276 \Hc 45.446 -4.312 48.948 -2.949 52.354 -1.513 
		\Hl 54.682 -0.511 \Hl 55.833 -0 
		\Hm 27.917 0 \Hc 27.917 1.279 28.268 2.57 28.997 3.629 
		\Hc 31.703 7.56 38.018 6.317 41.875 5.276 \Hc 45.446 4.312 48.948 2.949 52.354 1.513 
		\Hl 54.682 0.511 \Hl 55.833 0 
		\Hm 55.833 -0 \Hl 57.004 -0.528 
		\Hl 59.433 -1.648 \Hc 61.971 -2.834 64.491 -4.059 67 -5.306 
		\Hm 55.833 0 \Hl 57.004 0.528 
		\Hl 59.433 1.648 \Hc 61.971 2.834 64.491 4.059 67 5.306 
	}
	\def\HCmarkers{%
		\HBmark{55.8333}{0.0000}{0}
		\HBmark{37.2222}{0.0000}{1}
		\HBmark{9.3056}{36.0403}{0}
		\HBmark{9.3056}{-36.0403}{0}
	}
	\def\HDregular{%
		\Hm -61.375 28.003 \Hc -58.592 19.612 -57.106 10.793 -57.106 1.948 
		\Hm -62.255 -25.99 \Hc -58.849 -17.069 -57.106 -7.602 -57.106 1.948 
		\Hm -55.17 38.807 \Hc -49.036 27.111 -45.611 14.242 -45.611 1.004 
		\Hm -56.323 -37.146 \Hc -53.897 -33.136 -51.82 -28.914 -50.176 -24.524 
		\Hc -47.126 -16.374 -45.611 -7.693 -45.611 1.004 
		\Hm -50.581 44.661 \Hc -47.828 40.532 -45.397 36.186 -43.38 31.649 
		\Hc -38.95 21.684 -36.552 10.817 -36.552 -0.097 
		\Hm -51.751 -43.265 \Hc -48.592 -39.244 -45.785 -34.941 -43.505 -30.361 
		\Hc -38.797 -20.904 -36.552 -10.648 -36.552 -0.097 
		\Hm -46.943 48.449 \Hc -43.49 44.068 -40.396 39.401 -37.815 34.452 
		\Hc -32.053 23.403 -28.94 11.009 -28.94 -1.462 
		\Hm -48.063 -47.368 \Hc -44.141 -43.278 -40.558 -38.842 -37.631 -33.982 
		\Hc -35.705 -30.784 -34.071 -27.411 -32.778 -23.907 \Hc -30.132 -16.739 -28.94 -9.09 -28.94 -1.462 
		\Hm 25.015 -62.659 \Hc 32.245 -52.487 42.596 -45.061 54.065 -40.346 
		\Hm -43.781 51.35 \Hc -39.553 46.692 -35.714 41.672 -32.519 36.248 
		\Hc -30.539 32.886 -28.81 29.378 -27.361 25.756 \Hc -23.674 16.538 -21.746 6.492 -21.746 -3.435 
		\Hm -44.706 -50.534 \Hc -39.754 -46.234 -35.096 -41.524 -31.344 -36.125 
		\Hc -29.295 -33.177 -27.534 -30.031 -26.133 -26.724 \Hc -23.022 -19.382 -21.746 -11.38 -21.746 -3.435 
		\Hm 15.713 -65.628 \Hc 17.715 -61.012 20.327 -56.673 23.56 -52.814 
		\Hc 28.824 -46.531 35.567 -41.607 42.825 -37.865 \Hc 48.165 -35.112 53.828 -32.975 59.652 -31.499 
		\Hm -42.14 52.673 \Hc -37.704 48.122 -33.621 43.21 -30.177 37.861 
		\Hc -24.969 29.772 -21.434 20.957 -19.486 11.539 \Hc -18.359 6.092 -17.763 0.526 -17.763 -5.037 
		\Hm -42.945 -52.047 \Hc -36.773 -47.207 -30.767 -41.786 -26.301 -35.29 
		\Hc -24.478 -32.638 -22.923 -29.805 -21.691 -26.831 \Hc -18.841 -19.95 -17.763 -12.452 -17.763 -5.037 
		\Hm 11.835 -66.46 \Hc 13.59 -60.924 16.059 -55.752 19.59 -51.123 
		\Hc 24.866 -44.207 32.081 -38.981 39.779 -35.053 \Hc 46.636 -31.554 54.005 -29.013 61.569 -27.578 
		\Hm -39.739 54.56 \Hc -34.177 49.449 -29.01 43.865 -24.765 37.601 
		\Hc -22.526 34.297 -20.552 30.817 -18.876 27.195 \Hc -16.221 21.454 -14.319 15.382 -13.046 9.191 
		\Hc -11.797 3.113 -11.107 -3.152 -11.107 -9.359 
		\Hm -40.196 -54.183 \Hc -36.823 -51.955 -33.492 -49.655 -30.287 -47.189 
		\Hc -25.712 -43.67 -21.286 -39.76 -17.952 -35.011 \Hc -16.591 -33.072 -15.426 -30.998 -14.494 -28.819 
		\Hc -11.881 -22.716 -11.107 -15.947 -11.107 -9.359 
		\Hm 6.586 -67.157 \Hc 7.598 -60.307 9.293 -53.468 13.104 -47.594 
		\Hc 16.246 -42.751 20.61 -38.9 25.384 -35.717 \Hc 27.683 -34.183 30.08 -32.797 32.535 -31.529 
		\Hc 36.066 -29.704 39.721 -28.119 43.456 -26.763 \Hc 50.009 -24.386 56.836 -22.718 63.777 -22.018 
		\Hm -38.385 55.537 \Hc -31.876 49.923 -25.792 43.738 -20.944 36.611 
		\Hc -18.672 33.272 -16.685 29.743 -15.004 26.071 \Hc -12.03 19.57 -10.018 12.66 -8.669 5.649 
		\Hc -7.979 2.067 -7.46 -1.548 -7.106 -5.178 \Hc -6.795 -8.382 -6.61 -11.602 -6.61 -14.821 
		\Hm -38.582 -55.33 \Hc -34.652 -53.008 -30.739 -50.65 -26.912 -48.159 
		\Hc -24.597 -46.653 -22.312 -45.098 -20.112 -43.428 \Hc -16.981 -41.052 -13.963 -38.417 -11.671 -35.199 
		\Hc -10.725 -33.87 -9.914 -32.448 -9.261 -30.953 \Hc -7.087 -25.985 -6.61 -20.184 -6.61 -14.821 
		\Hm 3.814 -67.35 \Hc 3.956 -64.43 4.155 -61.51 4.498 -58.606 
		\Hc 4.846 -55.67 5.338 -52.733 6.204 -49.901 
		\Hm 6.204 -49.901 \Hc 7.258 -46.453 8.84 -43.416 11.217 -40.682 
		\Hc 13.38 -38.193 15.996 -36.132 18.734 -34.314 \Hc 20.918 -32.864 23.198 -31.559 25.523 -30.349 
		\Hc 29.618 -28.218 33.863 -26.368 38.193 -24.768 \Hc 46.712 -21.618 55.65 -19.434 64.743 -18.967 
		\Hm 33.87 58.348 \Hc 38.154 53.55 43.283 49.529 48.92 46.439 
		\Hm -36.597 56.688 \Hc -29.762 51.267 -23.227 45.347 -17.898 38.407 
		\Hc -15.296 35.018 -13.007 31.396 -11.07 27.587 \Hc -7.979 21.508 -5.806 15.014 -4.097 8.425 
		\Hc -2.64 2.808 -1.522 -2.886 -0.37 -8.572 \Hc 0.147 -11.121 0.667 -13.672 1.3 -16.195 
		\Hc 1.595 -17.372 1.916 -18.544 2.296 -19.697 \Hc 2.639 -20.741 3.031 -21.774 3.531 -22.755 
		\Hc 4.169 -24.005 5.012 -25.198 6.204 -25.973 
		\Hm -36.42 -56.781 \Hc -32.634 -54.893 -28.827 -53.043 -24.968 -51.308 
		\Hc -21.892 -49.925 -18.772 -48.585 -15.566 -47.53 \Hc -12.978 -46.678 -9.248 -45.622 -6.582 -46.552 
		\Hc -4.712 -47.203 -3.583 -48.751 -2.801 -50.501 \Hc -2.289 -51.645 -1.923 -52.852 -1.617 -54.066 
		\Hc -1.277 -55.418 -1.014 -56.789 -0.787 -58.164 \Hc -0.263 -61.337 0.076 -64.54 0.364 -67.742 
		\Hm 6.204 -25.973 \Hc 8.28 -27.322 10.969 -27.107 13.294 -26.703 
		\Hc 14.534 -26.487 15.759 -26.192 16.974 -25.867 \Hc 18.873 -25.359 20.752 -24.776 22.624 -24.178 
		\Hl 31.356 -21.35 \Hc 35.75 -19.949 40.174 -18.631 44.661 -17.563 
		\Hc 51.598 -15.912 58.623 -14.899 65.762 -15.013 
		\Hm 26.361 62.105 \Hc 28.157 59.138 30.239 56.346 32.585 53.792 
		\Hc 38.674 47.162 46.513 42.099 54.988 39.09 
		\Hm -34.522 58.02 \Hc -31.127 55.601 -27.784 53.104 -24.554 50.468 
		\Hc -18.579 45.592 -12.984 40.206 -8.546 33.866 \Hc -5.674 29.762 -3.343 25.318 -1.396 20.708 
		\Hc 0.187 16.958 1.526 13.112 2.842 9.262 \Hc 3.916 6.116 4.967 2.957 6.204 -0.13 
		\Hm -33.628 -58.5 \Hc -31.23 -57.59 -28.803 -56.747 -26.334 -56.05 
		\Hc -22.564 -54.986 -17.991 -54.038 -14.102 -54.883 \Hc -12.284 -55.278 -10.618 -56.092 -9.225 -57.332 
		\Hc -6.403 -59.842 -4.845 -63.81 -3.807 -67.343 
		\Hm 6.204 -0.13 \Hc 6.803 -1.626 7.448 -3.106 8.187 -4.539 
		\Hc 9.771 -7.608 11.843 -10.526 14.932 -12.222 \Hc 18.051 -13.935 21.716 -14.156 25.199 -13.958 
		\Hc 26.917 -13.86 28.628 -13.658 30.33 -13.413 \Hc 32.862 -13.05 35.378 -12.592 37.895 -12.14 
		\Hc 41.589 -11.475 45.286 -10.819 49.011 -10.356 \Hc 51.98 -9.987 54.964 -9.742 57.955 -9.685 
		\Hc 60.875 -9.63 63.797 -9.756 66.7 -10.076 
		\Hm 20.339 64.386 \Hc 22.115 59.807 24.443 55.443 27.445 51.548 
		\Hc 32.021 45.609 38.033 40.853 44.661 37.392 \Hc 49.25 34.996 54.171 33.212 59.259 32.235 
		\Hm -32.194 59.319 \Hc -27.078 56.109 -21.994 52.836 -17.058 49.354 
		\Hc -14.626 47.639 -12.231 45.869 -9.914 44.001 \Hc -6.544 41.285 -3.334 38.348 -0.542 35.031 
		\Hc 2.132 31.854 4.3 28.434 6.204 24.756 
		\Hm -30.039 -60.419 \Hc -24.552 -59.194 -18.16 -58.567 -13.25 -61.879 
		\Hc -11.33 -63.174 -9.802 -64.959 -8.594 -66.921 
		\Hm 6.204 24.756 \Hc 7.93 21.42 9.411 17.967 11 14.566 
		\Hc 12.497 11.362 14.09 8.152 16.225 5.317 \Hc 18.045 2.899 20.246 0.866 22.979 -0.473 
		\Hc 26.67 -2.28 30.859 -2.64 34.912 -2.619 \Hc 36.98 -2.609 39.047 -2.498 41.111 -2.374 
		\Hc 44.162 -2.191 47.212 -1.98 50.269 -1.933 \Hc 52.964 -1.891 55.661 -1.98 58.341 -2.264 
		\Hc 61.263 -2.574 64.156 -3.115 67 -3.85 
		\Hm 15.142 65.83 \Hc 16.194 60.335 17.628 54.833 20.129 49.803 
		\Hc 21.305 47.44 22.722 45.2 24.374 43.141 \Hc 28.61 37.863 34.44 33.667 40.422 30.569 
		\Hc 45.199 28.094 50.328 26.197 55.655 25.344 \Hc 57.992 24.97 60.36 24.803 62.726 24.841 
		\Hm -26.394 62.119 \Hc -23.568 60.938 -20.707 59.833 -17.786 58.911 
		\Hc -15.884 58.31 -13.955 57.786 -11.994 57.42 \Hc -8.017 56.678 -3.505 56.511 -0.099 59.051 
		\Hc 2.555 61.029 4.01 64.207 4.957 67.291 
		\Hm -20.578 64.235 \Hc -14.503 63.021 -7.795 62.812 -2.998 67.388 
	}
	\def\HDoval{%
		\Hm 39.696 16.041 \Hc 38.882 16.602 38.027 17.103 37.16 17.576 
		\Hc 36.09 18.159 34.995 18.698 33.876 19.179 \Hc 33.087 19.519 32.284 19.831 31.462 20.082 
		\Hc 30.85 20.269 30.223 20.426 29.585 20.487 \Hc 26.643 20.771 26.98 18.393 28.146 16.613 
		\Hc 28.679 15.801 29.369 15.094 30.141 14.507 \Hc 31.443 13.515 32.983 12.868 34.579 12.528 
		\Hc 35.471 12.339 36.384 12.242 37.296 12.235 \Hc 38.442 12.227 40.39 12.38 41.307 13.078 
		\Hc 41.601 13.302 41.783 13.605 41.696 13.982 \Hc 41.514 14.763 40.333 15.602 39.696 16.041 
	}
	\def\HDcritical{%
		\Hm -37.22 56.273 \Hc -29.802 50.206 -22.811 43.483 -17.419 35.515 
		\Hc -15.026 31.977 -12.967 28.221 -11.248 24.312 \Hc -8.531 18.139 -6.652 11.629 -5.227 5.046 
		\Hc -4.146 0.054 -3.32 -4.991 -2.635 -10.052 \Hc -1.414 -19.071 -0.627 -28.145 -0 -37.222 
		\Hm -37.22 -56.273 \Hc -24.916 -49.727 -12.548 -43.289 -0 -37.222 
		\Hm -0 -37.222 \Hc 2.063 -36.228 4.13 -35.24 6.204 -34.268 
		\Hm -0 -37.222 \Hc 0.695 -47.299 1.179 -57.389 1.573 -67.481 
		\Hm 6.204 -34.268 \Hc 13.467 -30.865 20.809 -27.612 28.303 -24.746 
		\Hc 40.169 -20.208 52.62 -16.548 65.419 -16.434 
		\Hm 28.59 61.112 \Hc 34.677 52.25 43.364 45.464 53.283 41.385 
		\Hm -30.698 60.112 \Hc -18.415 53.075 -6.129 46.045 6.204 39.096 
		\Hm -27.049 -61.818 \Hc -21.501 -61.345 -16.313 -62.245 -12.253 -66.352 
		\Hm 6.204 39.096 \Hc 9.478 37.251 12.757 35.415 16.041 33.588 
		\Hm 12.208 66.416 \Hc 12.614 60.571 13.099 54.729 13.754 48.906 
		\Hc 14.331 43.776 15.032 38.653 16.041 33.588 
		\Hm 16.041 33.588 \Hc 16.641 30.586 17.35 27.6 18.278 24.681 
		\Hc 20.118 18.899 22.96 12.847 28.493 9.78 \Hc 31.201 8.28 34.269 7.652 37.329 7.416 
		\Hc 40.433 7.177 43.547 7.317 46.655 7.253 \Hc 48.417 7.217 50.178 7.108 51.922 6.847 
		\Hc 55.388 6.329 58.715 5.198 61.936 3.844 \Hc 63.646 3.125 65.33 2.347 67 1.54 
		\Hm 16.041 33.588 \Hc 21.264 30.687 26.501 27.806 31.809 25.062 
		\Hc 34.461 23.691 37.132 22.353 39.854 21.125 \Hc 43.836 19.33 48.064 17.669 52.452 17.294 
		\Hc 56.619 16.939 60.758 17.802 64.729 19.002 
		\Hm -30.398 60.212 \Hc -26.465 57.994 -22.527 55.786 -18.576 53.6 
		\Hc -15.231 51.748 -11.877 49.911 -8.498 48.12 \Hc -5.792 46.685 -3.072 45.272 -0.302 43.964 
		\Hc 0.84 43.426 1.991 42.905 3.16 42.429 \Hc 4.156 42.024 5.167 41.646 6.204 41.358 
		\Hm -26.394 -62.081 \Hc -21.422 -61.812 -16.753 -62.737 -12.986 -66.202 
		\Hm 6.204 41.358 \Hc 7.193 41.083 8.28 40.85 9.306 40.997 
		\Hc 10.891 41.225 11.571 42.394 11.937 43.85 \Hc 12.113 44.55 12.208 45.269 12.274 45.987 
		\Hc 12.384 47.197 12.407 48.415 12.407 49.63 
		\Hm 11.745 66.442 \Hl 12.19 57.181 
		\Hc 12.301 54.666 12.407 52.148 12.407 49.63 
		\Hm 24.815 20.679 \Hc 24.815 18.939 25.93 16.927 26.997 15.614 
		\Hc 31.516 10.056 39.249 10.278 45.644 11.499 \Hc 46.548 11.672 47.447 11.868 48.341 12.084 
		\Hl 49.63 12.407 
		\Hm 24.815 20.679 \Hc 24.815 23.501 27.946 22.721 29.685 22.175 
		\Hc 30.658 21.87 31.61 21.497 32.549 21.101 \Hc 34.131 20.435 35.683 19.699 37.222 18.941 
		\Hc 40.223 17.464 43.18 15.897 46.124 14.311 \Hl 49.63 12.407 
		\Hm 49.63 12.407 \Hl 55.51 9.163 
		\Hc 59.348 7.03 63.176 4.878 67 2.719 
		\Hm 49.63 12.407 \Hl 51.313 12.868 
		\Hc 52.472 13.198 53.624 13.553 54.769 13.927 \Hc 58.253 15.065 61.681 16.369 65.073 17.754 
	}
	\def\HDmarkers{%
		\HBmark{49.6296}{12.4074}{0}
		\HBmark{0.0000}{-37.2222}{0}
		\HBmark{33.5882}{16.0415}{1}
		\HBmark{16.0415}{33.5882}{0}
	}
	\def\HEregular{%
		\Hm -60.644 29.543 \Hc -57.625 20.783 -55.993 11.543 -55.993 2.272 
		\Hm -61.758 -27.147 \Hc -57.94 -17.793 -55.993 -7.833 -55.993 2.272 
		\Hm -54.494 39.784 \Hc -48.174 27.832 -44.586 14.642 -44.586 1.085 
		\Hm -55.885 -37.795 \Hc -53.346 -33.762 -51.161 -29.504 -49.43 -25.062 
		\Hc -46.184 -16.734 -44.586 -7.847 -44.586 1.085 
		\Hm -49.947 45.348 \Hc -47.174 41.168 -44.719 36.775 -42.673 32.194 
		\Hc -38.122 22.005 -35.612 10.885 -35.612 -0.286 
		\Hm -51.358 -43.728 \Hc -48.08 -39.693 -45.155 -35.364 -42.78 -30.736 
		\Hc -37.905 -21.236 -35.612 -10.948 -35.612 -0.286 
		\Hm -46.396 48.992 \Hc -42.928 44.532 -39.818 39.79 -37.213 34.774 
		\Hc -31.343 23.473 -28.084 10.783 -28.084 -1.968 
		\Hm -47.701 -47.721 \Hc -43.635 -43.612 -39.905 -39.145 -36.864 -34.219 
		\Hc -34.906 -31.047 -33.243 -27.694 -31.932 -24.204 \Hc -29.267 -17.112 -28.084 -9.529 -28.084 -1.968 
		\Hm 23.853 -63.095 \Hc 25.883 -59.981 28.218 -57.069 30.812 -54.405 
		\Hc 37.698 -47.333 46.326 -42.016 55.478 -38.399 
		\Hm -43.307 51.743 \Hc -39.087 46.984 -35.258 41.87 -32.056 36.369 
		\Hc -26.895 27.503 -23.468 17.767 -21.906 7.628 \Hc -21.295 3.661 -20.969 -0.354 -20.969 -4.369 
		\Hm -44.399 -50.834 \Hc -39.111 -46.383 -34.109 -41.489 -30.154 -35.795 
		\Hc -28.172 -32.941 -26.471 -29.895 -25.124 -26.691 \Hc -22.162 -19.648 -20.969 -11.981 -20.969 -4.369 
		\Hm 15.066 -65.815 \Hc 16.991 -60.917 19.558 -56.333 22.869 -52.236 
		\Hc 28.284 -45.534 35.407 -40.373 43.043 -36.473 \Hc 48.574 -33.648 54.433 -31.455 60.454 -29.937 
		\Hm -41.724 53.003 \Hc -36.962 47.977 -32.623 42.537 -29.023 36.615 
		\Hc -23.407 27.374 -19.76 17.19 -18.062 6.516 \Hc -17.388 2.281 -17.021 -2.008 -17.021 -6.297 
		\Hm -42.624 -52.288 \Hc -40.004 -50.296 -37.441 -48.224 -34.992 -46.024 
		\Hc -30.641 -42.115 -26.628 -37.763 -23.605 -32.732 \Hc -22.164 -30.335 -20.959 -27.798 -20.01 -25.167 
		\Hc -17.838 -19.135 -17.021 -12.685 -17.021 -6.297 
		\Hm 11.348 -66.53 \Hc 12.978 -60.736 15.34 -55.319 18.925 -50.46 
		\Hc 24.3 -43.176 31.904 -37.78 39.922 -33.744 \Hc 46.945 -30.208 54.47 -27.623 62.191 -26.129 
		\Hm -39.418 54.79 \Hc -34.111 49.723 -29.195 44.219 -25.081 38.132 
		\Hc -22.721 34.642 -20.632 30.97 -18.847 27.153 \Hc -15.872 20.791 -13.743 14.051 -12.336 7.175 
		\Hc -11.089 1.085 -10.354 -5.247 -10.354 -11.467 
		\Hm -39.928 -54.398 \Hc -36.396 -52.138 -32.902 -49.812 -29.529 -47.32 
		\Hc -24.768 -43.803 -19.996 -39.798 -16.578 -34.921 \Hc -15.282 -33.072 -14.183 -31.089 -13.316 -29.004 
		\Hc -11.017 -23.48 -10.354 -17.405 -10.354 -11.467 
		\Hm 6.245 -67.176 \Hc 6.586 -64.22 7.035 -61.27 7.709 -58.37 
		\Hm 7.709 -58.37 \Hc 8.886 -53.306 10.723 -48.651 13.894 -44.48 
		\Hc 16.622 -40.893 20.096 -37.942 23.809 -35.42 \Hc 26.03 -33.912 28.346 -32.547 30.717 -31.29 
		\Hc 34.586 -29.239 38.603 -27.467 42.709 -25.948 \Hc 49.635 -23.386 56.85 -21.543 64.195 -20.721 
		\Hm -38.086 55.672 \Hc -32.037 50.211 -26.411 44.239 -21.784 37.513 
		\Hc -19.267 33.854 -17.058 29.988 -15.182 25.962 \Hc -11.694 18.477 -9.359 10.492 -7.807 2.393 
		\Hc -7.104 -1.271 -6.559 -4.968 -6.183 -8.68 \Hc -5.863 -11.842 -5.66 -15.021 -5.66 -18.199 
		\Hm -38.336 -55.525 \Hc -34.274 -53.201 -30.222 -50.855 -26.234 -48.404 
		\Hc -23.826 -46.923 -21.439 -45.405 -19.124 -43.781 \Hc -15.905 -41.524 -12.615 -38.952 -10.232 -35.794 
		\Hc -9.428 -34.729 -8.727 -33.588 -8.151 -32.385 \Hc -6.077 -28.05 -5.66 -22.939 -5.66 -18.199 
		\Hm 3.537 -67.393 \Hc 3.593 -64.068 3.694 -60.739 3.958 -57.423 
		\Hc 4.239 -53.891 4.696 -50.233 5.832 -46.859 \Hc 6.314 -45.425 6.932 -44.036 7.709 -42.737 
		\Hm 7.709 -42.737 \Hc 8.874 -40.787 10.385 -39.072 12.078 -37.564 
		\Hc 13.88 -35.957 15.869 -34.566 17.917 -33.293 \Hc 20.078 -31.949 22.317 -30.732 24.592 -29.593 
		\Hc 28.273 -27.749 32.056 -26.106 35.9 -24.632 \Hc 40.599 -22.832 45.401 -21.287 50.292 -20.097 
		\Hc 55.148 -18.917 60.095 -18.096 65.083 -17.761 
		\Hm -36.453 56.8 \Hc -30.167 51.533 -24.216 45.806 -19.212 39.289 
		\Hc -16.327 35.531 -13.778 31.521 -11.607 27.309 \Hc -8.555 21.389 -6.263 15.114 -4.379 8.733 
		\Hc -2.905 3.739 -1.684 -1.323 -0.424 -6.375 \Hc 0.21 -8.918 0.852 -11.462 1.616 -13.969 
		\Hc 1.995 -15.213 2.405 -16.448 2.886 -17.655 \Hc 3.35 -18.82 3.88 -19.966 4.554 -21.026 
		\Hc 5.354 -22.285 6.384 -23.414 7.709 -24.126 
		\Hm -36.212 -56.953 \Hc -33.272 -55.536 -30.315 -54.152 -27.324 -52.842 
		\Hc -24.772 -51.725 -22.194 -50.654 -19.565 -49.727 \Hc -18.215 -49.251 -16.85 -48.812 -15.464 -48.454 
		\Hc -13.096 -47.843 -10.225 -47.326 -7.838 -48.076 \Hc -6.711 -48.43 -5.718 -49.086 -4.924 -49.958 
		\Hc -3.431 -51.598 -2.576 -53.904 -1.968 -55.999 \Hc -1.542 -57.464 -1.211 -58.957 -0.926 -60.455 
		\Hc -0.483 -62.782 -0.149 -65.129 0.138 -67.479 
		\Hm 7.709 -24.126 \Hc 9.846 -25.273 12.412 -25.212 14.749 -24.903 
		\Hc 15.989 -24.739 17.217 -24.493 18.435 -24.213 \Hc 20.315 -23.78 22.174 -23.264 24.026 -22.726 
		\Hc 26.867 -21.902 29.692 -21.024 32.525 -20.173 \Hc 36.803 -18.889 41.099 -17.659 45.448 -16.641 
		\Hc 52.189 -15.062 59.069 -14.008 66.002 -13.954 
		\Hm -34.461 57.998 \Hc -27.908 52.986 -21.576 47.605 -16.088 41.426 
		\Hc -13.751 38.796 -11.578 36.021 -9.609 33.104 \Hc -6.419 28.376 -3.815 23.309 -1.561 18.076 
		\Hc 0.121 14.173 1.61 10.192 3.153 6.233 \Hc 3.854 4.434 4.567 2.639 5.336 0.868 
		\Hc 6.058 -0.795 6.829 -2.44 7.709 -4.026 
		\Hm -33.429 -58.626 \Hc -31.081 -57.768 -28.705 -56.979 -26.288 -56.339 
		\Hc -22.551 -55.349 -18.111 -54.532 -14.285 -55.409 \Hc -12.482 -55.822 -10.802 -56.646 -9.403 -57.861 
		\Hc -6.608 -60.289 -4.996 -64.023 -3.888 -67.469 
		\Hm 7.709 -4.026 \Hc 9.822 -7.833 12.469 -11.111 16.703 -12.641 
		\Hc 20.769 -14.111 25.608 -13.756 29.822 -13.211 \Hc 32.263 -12.895 34.689 -12.476 37.112 -12.046 
		\Hc 40.729 -11.404 44.342 -10.734 47.978 -10.203 \Hc 51.153 -9.74 54.345 -9.382 57.549 -9.211 
		\Hc 60.634 -9.046 63.729 -9.057 66.811 -9.274 
		\Hm 29.307 60.768 \Hc 30.982 58.075 32.895 55.531 35.029 53.185 
		\Hc 40.417 47.262 47.193 42.584 54.622 39.601 
		\Hm -32.333 59.2 \Hc -28.665 56.674 -25.043 54.077 -21.521 51.351 
		\Hc -16.716 47.631 -12.082 43.66 -7.937 39.208 \Hc -5.625 36.725 -3.476 34.092 -1.521 31.318 
		\Hc 0.281 28.764 1.915 26.097 3.441 23.37 \Hc 4.924 20.722 6.305 18.02 7.709 15.33 
		\Hm -29.89 -60.508 \Hc -24.433 -59.346 -18.174 -58.829 -13.289 -62.056 
		\Hc -11.398 -63.305 -9.865 -65.016 -8.639 -66.91 
		\Hm 7.709 15.33 \Hc 8.828 13.186 9.961 11.047 11.209 8.975 
		\Hc 12.944 6.095 14.922 3.295 17.482 1.086 \Hc 19.013 -0.236 20.743 -1.312 22.616 -2.077 
		\Hc 26.095 -3.499 29.904 -3.833 33.629 -3.818 \Hc 35.713 -3.81 37.796 -3.692 39.874 -3.544 
		\Hc 43.549 -3.281 47.218 -2.928 50.9 -2.757 \Hc 53.584 -2.633 56.274 -2.605 58.958 -2.738 
		\Hc 61.655 -2.872 64.341 -3.17 67 -3.638 
		\Hm 22.784 63.515 \Hc 24.512 58.937 26.763 54.553 29.682 50.617 
		\Hc 33.984 44.815 39.641 40.07 45.96 36.599 \Hc 50.237 34.249 54.849 32.477 59.643 31.533 
		\Hm -27.324 61.721 \Hc -23.34 59.671 -19.325 57.672 -15.238 55.834 
		\Hc -12.679 54.684 -10.09 53.594 -7.443 52.663 \Hc -5.757 52.071 -4.045 51.541 -2.298 51.158 
		\Hc 1.02 50.43 4.995 50.102 7.709 52.552 
		\Hm 7.709 52.552 \Hc 8.383 53.16 8.933 53.894 9.381 54.681 
		\Hc 10.435 56.537 10.983 58.707 11.359 60.79 \Hc 11.692 62.635 11.893 64.502 12.039 66.369 
		\Hm -23.019 63.411 \Hc -20.576 62.512 -18.099 61.693 -15.577 61.045 
		\Hc -10.685 59.788 -4.573 58.861 0.027 61.524 \Hc 2.324 62.853 3.976 64.944 5.162 67.285 
		\Hm -16.145 65.508 \Hc -11.999 65.04 -7.597 65.254 -3.888 67.351 
	}
	\def\HEcritical{%
		\Hm -37.329 56.249 \Hc -30.093 49.949 -23.429 43.005 -18.194 34.928 
		\Hc -15.718 31.109 -13.584 27.075 -11.785 22.895 \Hc -9.191 16.866 -7.288 10.56 -5.799 4.174 
		\Hc -4.665 -0.689 -3.766 -5.606 -3.009 -10.541 \Hc -1.651 -19.39 -0.735 -28.302 -0 -37.222 
		\Hm -37.329 -56.213 \Hc -24.99 -49.683 -12.585 -43.268 -0 -37.222 
		\Hm -0 -37.222 \Hc 2.56 -35.992 5.13 -34.779 7.709 -33.588 
		\Hm -0 -37.222 \Hc 0.831 -47.309 1.419 -57.414 1.9 -67.523 
		\Hm 7.709 -33.588 \Hc 15.19 -30.133 22.756 -26.842 30.481 -23.967 
		\Hc 41.735 -19.78 53.484 -16.409 65.549 -15.937 
		\Hm -29.646 60.588 \Hc -22.621 56.404 -15.609 52.197 -8.69 47.841 
		\Hc -5.783 46.011 -2.892 44.153 -0.047 42.228 \Hc 2.598 40.437 5.208 38.588 7.709 36.599 
		\Hm -20.806 -64.165 \Hc -20.167 -64.323 -19.537 -64.516 -18.919 -64.745 
		\Hm 7.709 36.599 \Hc 9.314 35.322 10.872 33.985 12.351 32.564 
		\Hc 13.577 31.386 14.746 30.152 15.866 28.873 \Hc 18.099 26.322 20.114 23.585 22.399 21.079 
		\Hc 23.86 19.477 25.446 17.977 27.242 16.754 \Hc 32.04 13.487 37.383 12.901 43.02 13.492 
		\Hc 46.277 13.833 49.487 14.546 52.64 15.418 
		\Hm 16.586 65.418 \Hc 17.119 61.36 17.752 57.309 18.625 53.309 
		\Hc 19.754 48.137 21.283 42.933 24.077 38.392 \Hc 25.224 36.527 26.579 34.8 28.082 33.209 
		\Hc 29.905 31.281 31.926 29.548 34.015 27.917 \Hc 36.015 26.356 38.083 24.884 40.177 23.453 
		\Hc 44.258 20.664 48.438 18.02 52.64 15.418 
		\Hm 52.64 15.418 \Hc 57.406 12.477 62.194 9.574 67 6.699 
		\Hm 52.64 15.418 \Hc 54.126 15.823 55.598 16.278 57.062 16.756 
		\Hc 59.596 17.582 62.103 18.492 64.589 19.453 
		\Hm -29.401 60.761 \Hc -22.624 56.794 -15.852 52.816 -9.096 48.812 
		\Hc -3.476 45.481 2.135 42.134 7.709 38.727 
		\Hm 7.709 38.727 \Hc 11.967 36.125 16.218 33.502 20.364 30.722 
		\Hc 21.712 29.818 23.051 28.897 24.351 27.922 \Hc 24.787 27.595 25.219 27.261 25.641 26.914 
		\Hc 25.872 26.724 26.109 26.533 26.32 26.32 
		\Hm 15.981 65.581 \Hc 16.68 58.952 17.541 52.286 18.875 45.751 
		\Hc 19.482 42.775 20.192 39.814 21.103 36.916 \Hc 21.857 34.515 22.747 32.14 23.92 29.91 
		\Hc 24.406 28.984 24.943 28.081 25.564 27.239 \Hc 25.798 26.922 26.04 26.598 26.32 26.32 
		\Hm 63.542 13.913 \Hc 63.542 12.045 65.533 10.148 66.849 8.985 
		\Hm 63.542 13.913 \Hc 63.542 15.155 64.408 16.167 65.288 16.947 
	}
	\def\HEmarkers{%
		\HBmark{52.6402}{15.4179}{0}
		\HBmark{0.0000}{-37.2222}{0}
		\HBmark{26.3201}{26.3201}{2}
	}
	\def\HFregular{%
		\Hm -59.898 31.051 \Hc -56.638 21.922 -54.853 12.259 -54.853 2.557 
		\Hm -61.254 -28.276 \Hc -57.006 -18.507 -54.853 -8.099 -54.853 2.557 
		\Hm -53.797 40.721 \Hc -47.302 28.515 -43.542 14.982 -43.542 1.113 
		\Hm -55.444 -38.453 \Hc -52.783 -34.392 -50.484 -30.092 -48.659 -25.591 
		\Hc -45.215 -17.097 -43.542 -8.046 -43.542 1.113 
		\Hm -49.324 46.036 \Hc -46.542 41.82 -44.073 37.397 -42.001 32.79 
		\Hc -37.304 22.343 -34.66 10.929 -34.66 -0.542 
		\Hm -50.962 -44.201 \Hc -47.554 -40.147 -44.501 -35.785 -42.023 -31.098 
		\Hc -36.995 -21.585 -34.66 -11.283 -34.66 -0.542 
		\Hm -45.84 49.495 \Hc -42.371 44.967 -39.255 40.163 -36.632 35.095 
		\Hc -30.643 23.525 -27.217 10.505 -27.217 -2.549 
		\Hm -47.336 -48.082 \Hc -43.114 -43.948 -39.221 -39.445 -36.057 -34.443 
		\Hc -34.079 -31.315 -32.397 -28.002 -31.073 -24.545 \Hc -28.39 -17.541 -27.217 -10.034 -27.217 -2.549 
		\Hm 22.72 -63.559 \Hc 24.757 -60.134 27.156 -56.93 29.869 -54.012 
		\Hc 37.194 -46.136 46.739 -40.321 56.744 -36.494 
		\Hm -42.861 52.137 \Hc -39.007 47.69 -35.481 42.953 -32.451 37.906 
		\Hc -27.435 29.554 -23.854 20.428 -21.886 10.884 \Hc -20.784 5.539 -20.176 0.08 -20.176 -5.38 
		\Hm -44.048 -51.106 \Hc -38.196 -46.33 -32.627 -41.037 -28.413 -34.726 
		\Hc -26.602 -32.015 -25.062 -29.126 -23.85 -26.1 \Hc -21.219 -19.531 -20.176 -12.43 -20.176 -5.38 
		\Hm 14.46 -65.915 \Hc 16.288 -60.756 18.793 -55.933 22.165 -51.611 
		\Hc 27.704 -44.514 35.196 -39.15 43.178 -35.109 \Hc 48.911 -32.207 54.979 -29.951 61.21 -28.38 
		\Hm -41.336 53.332 \Hc -37.05 48.679 -33.113 43.695 -29.739 38.339 
		\Hc -24.154 29.473 -20.261 19.772 -18.107 9.519 \Hc -16.923 3.886 -16.254 -1.875 -16.254 -7.634 
		\Hm -42.333 -52.56 \Hc -39.594 -50.543 -36.91 -48.447 -34.341 -46.216 
		\Hc -28.946 -41.531 -24.079 -36.241 -20.882 -29.79 \Hc -17.467 -22.898 -16.254 -15.271 -16.254 -7.634 
		\Hm 10.867 -66.58 \Hc 12.343 -60.574 14.562 -54.917 18.159 -49.851 
		\Hc 23.591 -42.202 31.631 -36.626 39.945 -32.493 \Hc 47.148 -28.912 54.881 -26.258 62.774 -24.694 
		\Hm -39.112 55.005 \Hc -33.927 49.865 -29.141 44.304 -25.095 38.219 
		\Hc -22.683 34.591 -20.539 30.788 -18.692 26.843 \Hc -15.459 19.939 -13.132 12.626 -11.594 5.165 
		\Hc -10.914 1.867 -10.387 -1.464 -10.03 -4.813 \Hc -9.716 -7.757 -9.531 -10.718 -9.531 -13.68 
		\Hm -39.629 -54.599 \Hc -35.979 -52.338 -32.36 -50.02 -28.851 -47.545 
		\Hc -26.729 -46.047 -24.646 -44.49 -22.655 -42.819 \Hc -19.947 -40.547 -17.392 -38.049 -15.327 -35.168 
		\Hc -14.114 -33.476 -13.082 -31.657 -12.27 -29.74 \Hc -10.13 -24.69 -9.531 -19.12 -9.531 -13.68 
		\Hm 5.9 -67.219 \Hc 6.113 -64.62 6.397 -62.024 6.826 -59.451 
		\Hc 7.353 -56.284 8.104 -53.134 9.306 -50.151 
		\Hm 9.306 -50.151 \Hc 10.662 -46.784 12.563 -43.799 15.039 -41.137 
		\Hc 17.27 -38.738 19.85 -36.684 22.56 -34.854 \Hc 24.893 -33.278 27.331 -31.862 29.824 -30.557 
		\Hc 33.955 -28.394 38.243 -26.527 42.619 -24.919 \Hc 49.716 -22.311 57.09 -20.384 64.601 -19.455 
		\Hm -37.889 55.876 \Hc -31.07 49.45 -24.908 42.416 -19.982 34.422 
		\Hc -17.825 30.921 -15.919 27.267 -14.264 23.502 \Hc -11.781 17.85 -9.864 11.961 -8.372 5.973 
		\Hc -7.399 2.066 -6.603 -1.886 -5.969 -5.862 \Hc -5.507 -8.763 -5.129 -11.678 -4.863 -14.603 
		\Hc -4.637 -17.091 -4.486 -19.589 -4.486 -22.087 
		\Hm -38.094 -55.725 \Hc -33.816 -53.359 -29.542 -50.985 -25.309 -48.538 
		\Hc -22.789 -47.081 -20.282 -45.599 -17.829 -44.03 \Hc -16.343 -43.08 -14.876 -42.098 -13.461 -41.043 
		\Hc -10.846 -39.093 -8.339 -36.851 -6.769 -33.947 \Hc -4.831 -30.364 -4.486 -26.087 -4.486 -22.087 
		\Hm 3.209 -61.716 \Hc 3.209 -59.123 3.241 -56.527 3.382 -53.937 
		\Hc 3.465 -52.429 3.585 -50.923 3.786 -49.426 \Hc 4.159 -46.643 4.826 -43.854 6.257 -41.411 
		\Hc 7.078 -40.009 8.127 -38.758 9.306 -37.644 
		\Hm 3.209 -61.716 \Hc 3.209 -63.614 3.229 -65.511 3.259 -67.408 
		\Hm 9.306 -37.644 \Hc 11.216 -35.838 13.424 -34.36 15.675 -33.016 
		\Hc 18.062 -31.59 20.535 -30.311 23.04 -29.106 \Hc 27.895 -26.771 32.888 -24.714 37.964 -22.909 
		\Hc 46.811 -19.763 55.999 -17.39 65.377 -16.604 
		\Hm -36.29 56.88 \Hc -30.63 51.881 -25.293 46.488 -20.671 40.505 
		\Hc -17.543 36.456 -14.761 32.146 -12.366 27.625 \Hc -9.232 21.711 -6.776 15.47 -4.692 9.117 
		\Hc -3.269 4.781 -2.021 0.391 -0.746 -3.99 \Hc -0.015 -6.506 0.723 -9.021 1.573 -11.5 
		\Hc 2.065 -12.937 2.595 -14.363 3.218 -15.748 \Hc 3.876 -17.212 4.639 -18.65 5.642 -19.909 
		\Hc 6.621 -21.137 7.848 -22.153 9.306 -22.755 
		\Hm -35.923 -57.089 \Hc -33.11 -55.781 -30.278 -54.51 -27.412 -53.324 
		\Hc -24.957 -52.309 -22.474 -51.348 -19.941 -50.544 \Hc -18.302 -50.024 -16.637 -49.566 -14.942 -49.268 
		\Hc -11.541 -48.669 -8.079 -48.71 -5.522 -51.374 \Hc -4.021 -52.939 -3.098 -55.027 -2.404 -57.052 
		\Hc -1.946 -58.39 -1.578 -59.759 -1.258 -61.136 \Hc -0.758 -63.291 -0.373 -65.471 -0.039 -67.657 
		\Hm 9.306 -22.755 \Hc 12.385 -24.027 16.297 -23.476 19.454 -22.85 
		\Hc 21.309 -22.482 23.145 -22.024 24.972 -21.539 \Hc 27.748 -20.802 30.506 -19.998 33.268 -19.209 
		\Hc 37.44 -18.018 41.621 -16.856 45.847 -15.867 \Hc 52.53 -14.303 59.334 -13.181 66.203 -12.961 
		\Hm -34.445 58.007 \Hc -28.847 53.438 -23.476 48.558 -18.671 43.151 
		\Hc -15.868 39.997 -13.267 36.664 -10.917 33.158 \Hc -7.432 27.959 -4.566 22.448 -2.002 16.746 
		\Hc -0.228 12.801 1.392 8.789 3.116 4.822 \Hc 3.992 2.807 4.897 0.802 5.905 -1.151 
		\Hc 6.896 -3.073 7.988 -4.956 9.306 -6.675 
		\Hm -33.208 -58.746 \Hc -30.912 -57.94 -28.589 -57.205 -26.227 -56.619 
		\Hc -22.527 -55.702 -18.242 -55.006 -14.478 -55.898 \Hc -12.689 -56.322 -11.018 -57.135 -9.609 -58.319 
		\Hc -6.857 -60.632 -5.198 -64.106 -4.022 -67.43 
		\Hm 9.306 -6.675 \Hc 10.67 -8.456 12.298 -10.048 14.246 -11.182 
		\Hc 17.998 -13.368 22.448 -13.579 26.679 -13.281 \Hc 28.73 -13.137 30.771 -12.87 32.803 -12.559 
		\Hc 37.347 -11.864 41.856 -10.959 46.391 -10.212 \Hc 49.837 -9.645 53.299 -9.159 56.78 -8.857 
		\Hc 60.146 -8.565 63.529 -8.447 66.907 -8.558 
		\Hm -32.525 59.143 \Hc -24.788 53.358 -17.302 47.135 -10.862 39.908 
		\Hc -7.612 36.26 -4.66 32.36 -2.002 28.262 \Hc 0.131 24.973 2.074 21.568 3.973 18.141 
		\Hc 5.709 15.008 7.406 11.848 9.306 8.809 
		\Hm -29.659 -60.58 \Hc -24.261 -59.495 -18.16 -59.1 -13.329 -62.222 
		\Hc -11.445 -63.44 -9.898 -65.103 -8.647 -66.954 
		\Hm 9.306 8.809 \Hc 11.94 4.595 15.06 0.5 19.49 -1.945 
		\Hc 23.835 -4.344 28.809 -4.801 33.687 -4.703 \Hc 35.997 -4.656 38.303 -4.486 40.604 -4.286 
		\Hc 44.069 -3.984 47.527 -3.611 50.996 -3.357 \Hc 56.353 -2.966 61.657 -2.886 67 -3.47 
		\Hm 34.107 58.219 \Hc 38.969 51.244 45.522 45.462 53.104 41.6 
		\Hm -28.036 61.379 \Hc -20.741 57.01 -13.466 52.61 -6.22 48.161 
		\Hc -1.039 44.98 4.115 41.753 9.306 38.587 
		\Hm 9.306 38.587 \Hc 11.29 37.377 13.281 36.176 15.308 35.039 
		\Hc 16.276 34.496 17.253 33.968 18.246 33.474 \Hc 19.908 32.647 24.181 30.567 25.939 31.907 
		\Hc 26.611 32.42 26.759 33.319 26.759 34.113 
		\Hm 20.373 64.355 \Hc 21.25 58.522 22.343 52.723 23.764 46.998 
		\Hc 24.323 44.749 24.937 42.515 25.539 40.278 \Hc 25.828 39.206 26.114 38.132 26.353 37.047 
		\Hc 26.565 36.087 26.759 35.101 26.759 34.113 
		\Hm -24.549 62.828 \Hc -20.787 60.995 -16.986 59.233 -13.101 57.676 
		\Hc -10.62 56.681 -8.1 55.766 -5.522 55.051 \Hc -3.873 54.593 -2.195 54.216 -0.494 54.008 
		\Hc 3.014 53.58 6.654 53.89 9.306 56.454 
		\Hm 9.306 56.454 \Hc 11.83 58.895 12.895 62.769 13.502 66.1 
		\Hm -20.244 64.378 \Hc -17.917 63.573 -15.558 62.85 -13.158 62.292 
		\Hc -8.557 61.222 -3.078 60.566 1.345 62.637 \Hc 3.476 63.635 5.202 65.224 6.52 67.16 
	}
	\def\HFcritical{%
		\Hm -37.383 56.189 \Hc -30.273 49.622 -23.854 42.438 -18.733 34.197 
		\Hc -16.205 30.129 -14.02 25.854 -12.163 21.441 \Hc -7.819 11.112 -5.231 0.088 -3.358 -10.93 
		\Hc -1.878 -19.643 -0.839 -28.427 -0 -37.222 
		\Hm -37.438 -56.153 \Hc -25.064 -49.64 -12.621 -43.246 -0 -37.222 
		\Hm -0 -37.222 \Hc 3.09 -35.749 6.19 -34.298 9.306 -32.88 
		\Hm -0 -37.222 \Hc 0.961 -47.284 1.653 -57.371 2.222 -67.462 
		\Hm 9.306 -32.88 \Hc 16.992 -29.382 24.769 -26.062 32.71 -23.185 
		\Hc 43.326 -19.339 54.35 -16.239 65.66 -15.472 
		\Hm -28.785 61.028 \Hc -22.96 57.396 -17.166 53.71 -11.471 49.877 
		\Hc -4.244 45.012 2.79 39.912 9.306 34.12 
		\Hm 9.306 34.12 \Hc 11.417 32.244 13.466 30.301 15.512 28.354 
		\Hc 17.582 26.385 19.651 24.405 21.872 22.605 \Hc 23.752 21.081 25.751 19.694 27.919 18.61 
		\Hc 33.248 15.946 38.828 15.539 44.66 16.227 \Hc 47.384 16.548 50.078 17.097 52.736 17.769 
		\Hl 54.809 18.32 \Hl 55.833 18.611 
		\Hm 22.11 63.827 \Hc 23.436 57.885 25.188 51.984 27.919 46.523 
		\Hc 29.174 44.013 30.638 41.61 32.303 39.351 \Hc 35.824 34.572 40.188 30.492 44.79 26.772 
		\Hc 47.154 24.861 49.589 23.037 52.059 21.264 \Hl 54.574 19.485 
		\Hl 55.833 18.611 
		\Hm 55.833 18.611 \Hl 59.322 16.239 
		\Hc 61.685 14.654 64.065 13.097 66.456 11.556 
		\Hm 55.833 18.611 \Hl 56.647 18.85 
		\Hl 58.36 19.377 \Hc 60.254 19.975 62.133 20.619 64 21.296 
	}
	\def\HFmarkers{%
		\HBmark{55.8333}{18.6111}{0}
		\HBmark{0.0000}{-37.2222}{0}
	}
	\def\HGregular{%
		\Hm 17.601 -65.121 \Hc 25.455 -58.561 34.631 -53.58 44.471 -50.743 
		\Hm 17.601 65.121 \Hc 25.455 58.561 34.631 53.58 44.471 50.743 
		\Hm 2.824 -67.436 \Hc 12.349 -55.294 25.722 -45.986 40.671 -41.946 
		\Hc 45.185 -40.726 49.827 -40.002 54.497 -39.775 
		\Hm 2.824 67.436 \Hc 12.349 55.294 25.722 45.986 40.671 41.946 
		\Hc 45.185 40.726 49.827 40.002 54.497 39.775 
		\Hm -5.52 -67.309 \Hc -3.036 -63.116 -0.146 -59.167 3.116 -55.546 
		\Hc 13.027 -44.545 26.838 -36.015 41.501 -33.312 \Hc 47.279 -32.248 53.168 -32.109 59.002 -32.743 
		\Hm -5.52 67.309 \Hc -3.036 63.116 -0.146 59.167 3.116 55.546 
		\Hc 13.027 44.545 26.838 36.015 41.501 33.312 \Hc 47.279 32.248 53.168 32.109 59.002 32.743 
		\Hm -63.964 21.414 \Hc -61.409 14.581 -60.131 7.293 -60.131 0 
		\Hm -63.964 -21.414 \Hc -61.409 -14.581 -60.131 -7.293 -60.131 -0 
		\Hm -11.866 -66.424 \Hc -9.466 -61.084 -6.454 -56.027 -2.83 -51.425 
		\Hc 2.554 -44.588 9.211 -38.753 16.593 -34.157 \Hc 24.085 -29.493 32.474 -26.035 41.295 -25.059 
		\Hc 48.281 -24.286 55.097 -25.124 61.863 -26.889 
		\Hm -11.866 66.424 \Hc -9.466 61.084 -6.454 56.027 -2.83 51.425 
		\Hc 2.554 44.588 9.211 38.753 16.593 34.157 \Hc 24.085 29.493 32.474 26.035 41.295 25.059 
		\Hc 48.281 24.286 55.097 25.124 61.863 26.889 
		\Hm -62.101 26.334 \Hc -58.029 18.134 -56.019 9.15 -56.019 0 
		\Hm -62.101 -26.334 \Hc -58.029 -18.134 -56.019 -9.15 -56.019 -0 
		\Hm -14.99 -65.915 \Hc -12.676 -59.759 -9.63 -53.962 -5.717 -48.67 
		\Hc 0.06 -40.857 7.651 -34.165 15.896 -29.048 \Hc 23.423 -24.377 31.888 -20.761 40.81 -20.141 
		\Hc 48.49 -19.607 55.898 -21.343 63.084 -23.891 
		\Hm -14.99 65.915 \Hc -12.676 59.759 -9.63 53.962 -5.717 48.67 
		\Hc 0.06 40.857 7.651 34.165 15.896 29.048 \Hc 23.423 24.377 31.888 20.761 40.81 20.141 
		\Hc 48.49 19.607 55.898 21.343 63.084 23.891 
		\Hm -59.17 32.393 \Hc -57.104 29.474 -55.299 26.371 -53.836 23.106 
		\Hc -50.592 15.865 -49.089 7.919 -49.089 0 
		\Hm -59.17 -32.393 \Hc -57.104 -29.474 -55.299 -26.371 -53.836 -23.106 
		\Hc -50.592 -15.865 -49.089 -7.919 -49.089 -0 
		\Hm -19.482 -64.736 \Hc -18.402 -60.639 -17.048 -56.61 -15.308 -52.744 
		\Hc -13.867 -49.543 -12.162 -46.464 -10.204 -43.55 \Hc -7.742 -39.887 -4.892 -36.497 -1.796 -33.355 
		\Hc 1.449 -30.062 4.955 -27.029 8.614 -24.206 \Hc 11.728 -21.802 14.958 -19.543 18.299 -17.466 
		\Hc 20.441 -16.134 22.632 -14.876 24.888 -13.749 \Hc 27.1 -12.644 29.381 -11.658 31.75 -10.941 
		\Hc 34.12 -10.223 36.577 -9.801 39.057 -9.819 \Hc 42.788 -9.845 46.424 -10.849 49.888 -12.166 
		\Hc 51.784 -12.887 53.642 -13.704 55.478 -14.565 \Hc 58.584 -16.024 61.631 -17.61 64.653 -19.234 
		\Hm -19.482 64.736 \Hc -18.402 60.639 -17.048 56.61 -15.308 52.744 
		\Hc -13.867 49.543 -12.162 46.464 -10.204 43.55 \Hc -7.742 39.887 -4.892 36.497 -1.796 33.355 
		\Hc 1.449 30.062 4.955 27.029 8.614 24.206 \Hc 11.728 21.802 14.958 19.543 18.299 17.466 
		\Hc 20.441 16.134 22.632 14.876 24.888 13.749 \Hc 27.1 12.644 29.381 11.658 31.75 10.941 
		\Hc 34.12 10.223 36.577 9.801 39.057 9.819 \Hc 42.788 9.845 46.424 10.849 49.888 12.166 
		\Hc 51.784 12.887 53.642 13.704 55.478 14.565 \Hc 58.584 16.024 61.631 17.61 64.653 19.234 
		\Hm -57.428 35.418 \Hc -54.802 32.379 -52.449 29.098 -50.544 25.558 
		\Hc -46.314 17.699 -44.521 8.884 -44.521 0 
		\Hm -57.428 -35.418 \Hc -54.802 -32.379 -52.449 -29.098 -50.544 -25.558 
		\Hc -46.314 -17.699 -44.521 -8.884 -44.521 -0 
		\Hm -21.989 -63.904 \Hc -20.825 -57.939 -19.181 -52.04 -16.624 -46.513 
		\Hc -14.997 -42.997 -13.006 -39.659 -10.714 -36.535 \Hc -7.379 -31.99 -3.456 -27.912 0.659 -24.072 
		\Hc 3.47 -21.448 6.378 -18.932 9.295 -16.428 \Hc 11.23 -14.768 13.172 -13.115 15.073 -11.417 
		\Hc 16.292 -10.329 17.495 -9.223 18.646 -8.063 \Hc 19.39 -7.313 20.113 -6.539 20.783 -5.721 
		\Hc 22.106 -4.106 23.372 -2.165 23.372 0 
		\Hm -21.989 63.904 \Hc -20.825 57.939 -19.181 52.04 -16.624 46.513 
		\Hc -14.997 42.997 -13.006 39.659 -10.714 36.535 \Hc -7.379 31.99 -3.456 27.912 0.659 24.072 
		\Hc 3.47 21.448 6.378 18.932 9.295 16.428 \Hc 11.23 14.768 13.172 13.115 15.073 11.417 
		\Hc 16.292 10.329 17.495 9.223 18.646 8.063 \Hc 19.39 7.313 20.113 6.539 20.783 5.721 
		\Hc 22.106 4.106 23.372 2.165 23.372 0 
		\Hm 49.066 0 \Hc 49.066 -1.269 49.551 -2.471 50.216 -3.533 
		\Hc 50.992 -4.773 51.995 -5.864 53.039 -6.881 \Hc 54.213 -8.025 55.466 -9.086 56.746 -10.109 
		\Hc 59.541 -12.345 62.47 -14.413 65.423 -16.434 
		\Hm 49.066 0 \Hc 49.066 1.269 49.551 2.471 50.216 3.533 
		\Hc 50.992 4.773 51.995 5.864 53.039 6.881 \Hc 54.213 8.025 55.466 9.086 56.746 10.109 
		\Hc 59.541 12.345 62.47 14.413 65.423 16.434 
		\Hm -54.99 39.08 \Hc -49.64 34.46 -44.74 29.321 -41.616 22.903 
		\Hc -39.89 19.358 -38.765 15.553 -38.073 11.677 \Hc -37.386 7.828 -37.098 3.908 -37.098 0 
		\Hm -54.99 -39.08 \Hc -49.64 -34.46 -44.74 -29.321 -41.616 -22.903 
		\Hc -39.89 -19.358 -38.765 -15.553 -38.073 -11.677 \Hc -37.386 -7.828 -37.098 -3.908 -37.098 -0 
		\Hm -25.286 -62.583 \Hc -24.999 -59.533 -24.645 -56.487 -24.163 -53.462 
		\Hc -23.496 -49.277 -22.58 -45.113 -21.138 -41.122 \Hc -20.333 -38.893 -19.361 -36.726 -18.219 -34.649 
		\Hc -16.036 -30.677 -13.247 -27.091 -10.272 -23.686 \Hc -8.211 -21.325 -6.062 -19.043 -3.956 -16.722 
		\Hc -2.513 -15.132 -1.087 -13.523 0.252 -11.843 \Hc 2.925 -8.487 5.617 -4.456 5.617 -0 
		\Hm -25.286 62.583 \Hc -24.999 59.533 -24.645 56.487 -24.163 53.462 
		\Hc -23.496 49.277 -22.58 45.113 -21.138 41.122 \Hc -20.333 38.893 -19.361 36.726 -18.219 34.649 
		\Hc -16.036 30.677 -13.247 27.091 -10.272 23.686 \Hc -8.211 21.325 -6.062 19.043 -3.956 16.722 
		\Hc -2.513 15.132 -1.087 13.523 0.252 11.843 \Hc 2.925 8.487 5.617 4.456 5.617 0 
		\Hm 59.397 -0 \Hc 59.397 -4.817 63.056 -9.159 66.307 -12.385 
		\Hm 59.397 0 \Hc 59.397 4.817 63.056 9.159 66.307 12.385 
		\Hm -51.646 43.432 \Hc -49.738 42.46 -47.808 41.525 -45.83 40.706 
		\Hc -44.648 40.217 -43.446 39.768 -42.216 39.417 \Hc -41.037 39.081 -39.817 38.825 -38.587 38.813 
		\Hc -36.209 38.791 -34.498 39.764 -33.239 41.788 \Hc -32.299 43.301 -31.753 45.07 -31.335 46.789 
		\Hc -30.918 48.508 -30.629 50.258 -30.393 52.01 \Hc -30.007 54.87 -29.763 57.748 -29.567 60.627 
		\Hm -51.646 -43.432 \Hc -49.738 -42.46 -47.808 -41.525 -45.83 -40.706 
		\Hc -44.648 -40.217 -43.446 -39.768 -42.216 -39.417 \Hc -41.037 -39.081 -39.817 -38.825 -38.587 -38.813 
		\Hc -36.209 -38.791 -34.498 -39.764 -33.239 -41.788 \Hc -32.299 -43.301 -31.753 -45.07 -31.335 -46.789 
		\Hc -30.918 -48.508 -30.629 -50.258 -30.393 -52.01 \Hc -30.007 -54.87 -29.763 -57.748 -29.567 -60.627 
		\Hm 66.091 0 \Hc 66.091 -1.671 66.425 -3.324 67 -4.889 
		\Hm 66.091 0 \Hc 66.091 1.671 66.425 3.324 67 4.889 
		\Hm -46.34 49.013 \Hc -40.907 49.269 -37.799 52.444 -35.689 57.265 
		\Hm -46.34 -49.013 \Hc -40.907 -49.269 -37.799 -52.444 -35.689 -57.265 
	}
	\def\HGoval{%
		\Hm -11.354 0 \Hc -11.354 1.895 -11.88 3.748 -12.738 5.429 
		\Hc -13.306 6.542 -14.011 7.583 -14.807 8.545 \Hc -16.143 10.161 -18.164 12.049 -20.127 12.807 
		\Hc -21.204 13.223 -22.327 13.293 -23.184 12.397 \Hc -24.673 10.841 -25.011 6.666 -25.151 4.495 
		\Hc -25.247 2.999 -25.286 1.499 -25.286 0 \Hc -25.286 -1.539 -25.245 -3.08 -25.143 -4.616 
		\Hc -25 -6.762 -24.658 -10.857 -23.184 -12.397 \Hc -22.327 -13.293 -21.204 -13.223 -20.127 -12.807 
		\Hc -18.164 -12.049 -16.143 -10.161 -14.807 -8.545 \Hc -14.011 -7.583 -13.306 -6.542 -12.738 -5.429 
		\Hc -11.88 -3.748 -11.354 -1.895 -11.354 -0 
	}
	\def\HGcritical{%
		\Hm -58.166 34.161 \Hc -55.804 31.181 -53.71 27.986 -52.013 24.58 
		\Hc -48.216 16.963 -46.528 8.483 -46.528 0 
		\Hm -58.166 -34.161 \Hc -55.804 -31.181 -53.71 -27.986 -52.013 -24.58 
		\Hc -48.216 -16.963 -46.528 -8.483 -46.528 -0 
		\Hm -20.925 -64.24 \Hc -19.534 -58.06 -17.563 -51.991 -14.62 -46.366 
		\Hc -13.077 -43.416 -11.279 -40.603 -9.272 -37.946 \Hc -5.341 -32.738 -0.655 -28.142 4.28 -23.892 
		\Hc 7.843 -20.824 11.55 -17.925 15.324 -15.121 \Hc 22.444 -9.83 29.801 -4.858 37.222 0 
		\Hm -20.925 64.24 \Hc -19.534 58.06 -17.563 51.991 -14.62 46.366 
		\Hc -13.077 43.416 -11.279 40.603 -9.272 37.946 \Hc -5.341 32.738 -0.655 28.142 4.28 23.892 
		\Hc 7.843 20.824 11.55 17.925 15.324 15.121 \Hc 22.444 9.83 29.801 4.858 37.222 0 
		\Hm 37.222 0 \Hc 46.426 -6.026 55.75 -11.866 65.113 -17.64 
		\Hm 37.222 0 \Hc 46.426 6.026 55.75 11.866 65.113 17.64 
		\Hm -27.917 -67 \Hl -27.917 67 
		\Hm -52.984 -41.817 \Hc -48.759 -39.093 -44.557 -36.333 -40.399 -33.507 
		\Hc -36.697 -30.991 -33.027 -28.423 -29.432 -25.755 \Hc -25.885 -23.123 -22.397 -20.396 -19.111 -17.442 
		\Hc -17.598 -16.082 -16.128 -14.672 -14.745 -13.179 \Hc -13.491 -11.827 -12.305 -10.404 -11.267 -8.878 
		\Hc -9.475 -6.242 -8.124 -3.239 -8.124 -0 
		\Hm -52.984 41.817 \Hc -48.759 39.093 -44.557 36.333 -40.399 33.507 
		\Hc -36.697 30.991 -33.027 28.423 -29.432 25.755 \Hc -25.885 23.123 -22.397 20.396 -19.111 17.442 
		\Hc -17.598 16.082 -16.128 14.672 -14.745 13.179 \Hc -13.491 11.827 -12.305 10.404 -11.267 8.878 
		\Hc -9.475 6.242 -8.124 3.239 -8.124 0 
		\Hm 63.957 -0 \Hc 63.957 -3.118 65.21 -6.021 66.902 -8.583 
		\Hm 63.957 0 \Hc 63.957 3.118 65.21 6.021 66.902 8.583 
	}
	\def\HGmarkers{%
		\HBmark{-18.6111}{0.0000}{1}
		\HBmark{37.2222}{0.0000}{0}
		\HBmark{-27.9167}{24.6202}{0}
		\HBmark{-27.9167}{-24.6202}{0}
	}
	\def\HHregular{%
		\Hm 6.484 -67.203 \Hc 15.16 -58.55 25.768 -51.701 37.477 -47.972 
		\Hc 41.577 -46.666 45.8 -45.753 50.074 -45.252 
		\Hm 6.484 67.203 \Hc 15.16 58.55 25.768 51.701 37.477 47.972 
		\Hc 41.577 46.666 45.8 45.753 50.074 45.252 
		\Hm -4.58 -67.365 \Hc -2.146 -64.098 0.517 -61.002 3.388 -58.112 
		\Hc 13.256 -48.179 25.942 -40.29 39.754 -37.402 \Hc 45.369 -36.228 51.131 -35.911 56.846 -36.35 
		\Hm -4.58 67.365 \Hc -2.146 64.098 0.517 61.002 3.388 58.112 
		\Hc 13.256 48.179 25.942 40.29 39.754 37.402 \Hc 45.369 36.228 51.131 35.911 56.846 36.35 
		\Hm -11.535 -66.459 \Hc -8.851 -62.003 -5.776 -57.785 -2.345 -53.875 
		\Hc 2.543 -48.304 8.142 -43.338 14.292 -39.199 \Hc 22.046 -33.981 30.809 -30.009 40.128 -28.748 
		\Hc 46.981 -27.821 53.734 -28.425 60.439 -29.99 
		\Hm -11.535 66.459 \Hc -8.851 62.003 -5.776 57.785 -2.345 53.875 
		\Hc 2.543 48.304 8.142 43.338 14.292 39.199 \Hc 22.046 33.981 30.809 30.009 40.128 28.748 
		\Hc 46.981 27.821 53.734 28.425 60.439 29.99 
		\Hm -16.969 -65.295 \Hc -14.191 -59.664 -10.827 -54.33 -6.928 -49.408 
		\Hc -3.059 -44.524 1.314 -40.042 6.064 -36.012 \Hc 9.183 -33.365 12.468 -30.907 15.912 -28.698 
		\Hc 20.513 -25.747 25.435 -23.197 30.667 -21.571 \Hc 33.643 -20.646 36.717 -20.04 39.829 -19.844 
		\Hc 47.812 -19.341 55.535 -21.586 62.869 -24.522 
		\Hm -16.969 65.295 \Hc -14.191 59.664 -10.827 54.33 -6.928 49.408 
		\Hc -3.059 44.524 1.314 40.042 6.064 36.012 \Hc 9.183 33.365 12.468 30.907 15.912 28.698 
		\Hc 20.513 25.747 25.435 23.197 30.667 21.571 \Hc 33.643 20.646 36.717 20.04 39.829 19.844 
		\Hc 47.812 19.341 55.535 21.586 62.869 24.522 
		\Hm -19.598 -64.639 \Hc -16.744 -58.151 -13.139 -52.011 -8.845 -46.37 
		\Hc -4.732 -40.967 -0.03 -36.021 5.057 -31.529 \Hc 8.316 -28.652 11.737 -25.952 15.315 -23.483 
		\Hc 17.752 -21.802 20.265 -20.225 22.872 -18.823 \Hc 27.966 -16.084 33.455 -13.989 39.303 -13.896 
		\Hc 44.961 -13.806 50.443 -15.576 55.601 -17.753 \Hc 58.417 -18.941 61.172 -20.27 63.896 -21.656 
		\Hm -19.598 64.639 \Hc -16.744 58.151 -13.139 52.011 -8.845 46.37 
		\Hc -4.732 40.967 -0.03 36.021 5.057 31.529 \Hc 8.316 28.652 11.737 25.952 15.315 23.483 
		\Hc 17.752 21.802 20.265 20.225 22.872 18.823 \Hc 27.966 16.084 33.455 13.989 39.303 13.896 
		\Hc 44.961 13.806 50.443 15.576 55.601 17.753 \Hc 58.417 18.941 61.172 20.27 63.896 21.656 
		\Hm -23.293 -63.355 \Hc -21.593 -58.677 -19.537 -54.129 -17.101 -49.787 
		\Hc -14.622 -45.366 -11.757 -41.171 -8.617 -37.195 \Hc -5.102 -32.743 -1.252 -28.568 2.737 -24.54 
		\Hc 5.365 -21.886 8.057 -19.297 10.742 -16.701 \Hc 12.486 -15.015 14.229 -13.327 15.92 -11.588 
		\Hc 17.008 -10.47 18.075 -9.33 19.081 -8.137 \Hc 20.966 -5.899 23.044 -3.06 23.044 0 
		\Hm -23.293 63.355 \Hc -21.593 58.677 -19.537 54.129 -17.101 49.787 
		\Hc -14.622 45.366 -11.757 41.171 -8.617 37.195 \Hc -5.102 32.743 -1.252 28.568 2.737 24.54 
		\Hc 5.365 21.886 8.057 19.297 10.742 16.701 \Hc 12.486 15.015 14.229 13.327 15.92 11.588 
		\Hc 17.008 10.47 18.075 9.33 19.081 8.137 \Hc 20.966 5.899 23.044 3.06 23.044 0 
		\Hm 49.782 0 \Hc 49.782 -1.368 50.251 -2.678 50.922 -3.855 
		\Hc 51.653 -5.138 52.604 -6.289 53.608 -7.366 \Hc 54.715 -8.552 55.906 -9.657 57.128 -10.721 
		\Hc 59.726 -12.986 62.47 -15.081 65.247 -17.121 
		\Hm 49.782 0 \Hc 49.782 1.368 50.251 2.678 50.922 3.855 
		\Hc 51.653 5.138 52.604 6.289 53.608 7.366 \Hc 54.715 8.552 55.906 9.657 57.128 10.721 
		\Hc 59.726 12.986 62.47 15.081 65.247 17.121 
		\Hm -25.318 -62.623 \Hc -23.859 -58.059 -22.082 -53.598 -19.945 -49.308 
		\Hc -17.91 -45.226 -15.553 -41.311 -12.954 -37.563 \Hc -9.996 -33.298 -6.733 -29.258 -3.372 -25.306 
		\Hc -1.151 -22.695 1.114 -20.122 3.326 -17.503 \Hc 4.776 -15.786 6.205 -14.048 7.544 -12.242 
		\Hc 10.156 -8.72 12.786 -4.537 12.786 -0 
		\Hm -25.318 62.623 \Hc -23.859 58.059 -22.082 53.598 -19.945 49.308 
		\Hc -17.91 45.226 -15.553 41.311 -12.954 37.563 \Hc -9.996 33.298 -6.733 29.258 -3.372 25.306 
		\Hc -1.151 22.695 1.114 20.122 3.326 17.503 \Hc 4.776 15.786 6.205 14.048 7.544 12.242 
		\Hc 10.156 8.72 12.786 4.537 12.786 0 
		\Hm 57.12 0 \Hc 57.12 -3.922 59.48 -7.411 61.955 -10.265 
		\Hc 63.193 -11.693 64.532 -13.033 65.914 -14.321 
		\Hm 57.12 0 \Hc 57.12 3.922 59.48 7.411 61.955 10.265 
		\Hc 63.193 11.693 64.532 13.033 65.914 14.321 
		\Hm -66.786 9.447 \Hc -66.203 6.334 -65.911 3.167 -65.911 0 
		\Hm -66.786 -9.447 \Hc -66.203 -6.334 -65.911 -3.167 -65.911 -0 
		\Hm -27.846 -61.541 \Hc -26.637 -56.932 -25.135 -52.398 -23.269 -48.012 
		\Hc -21.623 -44.145 -19.696 -40.403 -17.547 -36.793 \Hc -15.108 -32.699 -12.389 -28.783 -9.609 -24.916 
		\Hc -7.775 -22.365 -5.913 -19.834 -4.138 -17.242 \Hc -2.986 -15.561 -1.87 -13.852 -0.855 -12.084 
		\Hc 1.27 -8.383 2.984 -4.336 2.984 -0 
		\Hm -27.846 61.541 \Hc -26.637 56.932 -25.135 52.398 -23.269 48.012 
		\Hc -21.623 44.145 -19.696 40.403 -17.547 36.793 \Hc -15.108 32.699 -12.389 28.783 -9.609 24.916 
		\Hc -7.775 22.365 -5.913 19.834 -4.138 17.242 \Hc -2.986 15.561 -1.87 13.852 -0.855 12.084 
		\Hc 1.27 8.383 2.984 4.336 2.984 0 
		\Hm 62.927 0 \Hc 62.927 -3.714 64.585 -7.129 66.691 -10.1 
		\Hm 62.927 0 \Hc 62.927 3.714 64.585 7.129 66.691 10.1 
		\Hm -64.625 19.319 \Hc -61.96 13.234 -60.592 6.644 -60.592 0 
		\Hm -64.625 -19.319 \Hc -61.96 -13.234 -60.592 -6.644 -60.592 -0 
		\Hm -30.806 -60.051 \Hc -29.882 -55.202 -28.694 -50.399 -27.116 -45.719 
		\Hc -25.86 -41.995 -24.355 -38.361 -22.634 -34.828 \Hc -20.731 -30.921 -18.568 -27.152 -16.371 -23.404 
		\Hc -14.959 -20.994 -13.533 -18.589 -12.207 -16.13 \Hc -9.512 -11.131 -7.161 -5.782 -7.161 -0 
		\Hm -30.806 60.051 \Hc -29.882 55.202 -28.694 50.399 -27.116 45.719 
		\Hc -25.86 41.995 -24.355 38.361 -22.634 34.828 \Hc -20.731 30.921 -18.568 27.152 -16.371 23.404 
		\Hc -14.959 20.994 -13.533 18.589 -12.207 16.13 \Hc -9.512 11.131 -7.161 5.782 -7.161 0 
		\Hm -62.158 26.216 \Hc -60.332 23.716 -58.715 21.062 -57.404 18.256 
		\Hc -54.734 12.545 -53.414 6.298 -53.414 0 
		\Hm -62.158 -26.216 \Hc -60.332 -23.716 -58.715 -21.062 -57.404 -18.256 
		\Hc -54.734 -12.545 -53.414 -6.298 -53.414 -0 
		\Hm -34.041 -58.283 \Hc -33.44 -52.416 -32.612 -46.558 -31.265 -40.812 
		\Hc -30.478 -37.458 -29.507 -34.151 -28.349 -30.907 \Hc -27.093 -27.388 -25.617 -23.958 -24.115 -20.539 
		\Hc -21.229 -13.969 -18.201 -7.322 -18.201 -0 
		\Hm -34.041 58.283 \Hc -33.44 52.416 -32.612 46.558 -31.265 40.812 
		\Hc -30.478 37.458 -29.507 34.151 -28.349 30.907 \Hc -27.093 27.388 -25.617 23.958 -24.115 20.539 
		\Hc -21.229 13.969 -18.201 7.322 -18.201 0 
		\Hm -54.44 39.854 \Hc -52.937 39.865 -51.436 40.164 -50.095 40.859 
		\Hc -46.185 42.887 -44.296 47.842 -43.183 51.817 
		\Hm -54.44 -39.854 \Hc -52.937 -39.865 -51.436 -40.164 -50.095 -40.859 
		\Hc -46.185 -42.887 -44.296 -47.842 -43.183 -51.817 
	}
	\def\HHcritical{%
		\Hm -22.124 -63.784 \Hc -19.814 -57.829 -16.903 -52.119 -13.396 -46.78 
		\Hc -8.298 -39.017 -2.025 -32.103 4.738 -25.764 \Hc 8.615 -22.129 12.657 -18.672 16.79 -15.332 
		\Hc 20.991 -11.936 25.289 -8.66 29.641 -5.461 \Hc 32.151 -3.617 34.675 -1.791 37.222 -0 
		\Hm -22.124 63.784 \Hc -19.814 57.829 -16.903 52.119 -13.396 46.78 
		\Hc -8.298 39.017 -2.025 32.103 4.738 25.764 \Hc 8.615 22.129 12.657 18.672 16.79 15.332 
		\Hc 20.991 11.936 25.289 8.66 29.641 5.461 \Hc 32.151 3.617 34.675 1.791 37.222 0 
		\Hm 37.222 -0 \Hl 40.109 -2.028 
		\Hc 42.04 -3.377 43.978 -4.715 45.922 -6.043 \Hc 52.172 -10.315 58.484 -14.495 64.831 -18.622 
		\Hm 37.222 0 \Hl 40.109 2.028 
		\Hc 42.04 3.377 43.978 4.715 45.922 6.043 \Hc 52.172 10.315 58.484 14.495 64.831 18.622 
		\Hm -37.222 -67 \Hl -37.222 67 
		\Hm -59.598 -31.619 \Hc -56.187 -28.807 -52.859 -25.886 -49.734 -22.757 
		\Hc -47.687 -20.708 -45.724 -18.567 -43.941 -16.283 \Hc -40.279 -11.594 -37.227 -6.103 -37.222 -0 
		\Hm -59.598 31.619 \Hc -56.187 28.807 -52.859 25.886 -49.734 22.757 
		\Hc -47.687 20.708 -45.724 18.567 -43.941 16.283 \Hc -40.279 11.594 -37.227 6.103 -37.222 0 
	}
	\def\HHmarkers{%
		\HBmark{-37.2222}{0.0000}{2}
		\HBmark{37.2222}{0.0000}{0}
	}
	\def\HIregular{%
		\Hm 2.554 -67.411 \Hc 12.183 -57.371 24.285 -49.358 37.752 -45.586 
		\Hc 42.314 -44.308 47.012 -43.534 51.742 -43.273 
		\Hm 2.554 67.411 \Hc 12.183 57.371 24.285 49.358 37.752 45.586 
		\Hc 42.314 44.308 47.012 43.534 51.742 43.273 
		\Hm -7.444 -67.059 \Hc -0.776 -58.045 7.559 -50.122 17.1 -44.203 
		\Hc 23.958 -39.949 31.511 -36.73 39.472 -35.273 \Hc 45.521 -34.165 51.639 -34.119 57.726 -34.923 
		\Hm -7.444 67.059 \Hc -0.776 58.045 7.559 50.122 17.1 44.203 
		\Hc 23.958 39.949 31.511 36.73 39.472 35.273 \Hc 45.521 34.165 51.639 34.119 57.726 34.923 
		\Hm -13.881 -66.024 \Hc -11.025 -61.367 -7.776 -56.952 -4.175 -52.843 
		\Hc 0.855 -47.104 6.563 -41.934 12.83 -37.575 \Hc 20.846 -31.998 29.984 -27.613 39.781 -26.522 
		\Hc 47.031 -25.714 54.071 -26.775 61.026 -28.805 
		\Hm -13.881 66.024 \Hc -11.025 61.367 -7.776 56.952 -4.175 52.843 
		\Hc 0.855 47.104 6.563 41.934 12.83 37.575 \Hc 20.846 31.998 29.984 27.613 39.781 26.522 
		\Hc 47.031 25.714 54.071 26.775 61.026 28.805 
		\Hm -18.929 -64.9 \Hc -16.876 -60.93 -14.559 -57.097 -11.993 -53.437 
		\Hc -7.183 -46.577 -1.516 -40.327 4.751 -34.772 \Hc 8.497 -31.452 12.462 -28.365 16.656 -25.63 
		\Hc 18.849 -24.2 21.108 -22.867 23.445 -21.684 \Hc 28.464 -19.143 33.81 -17.326 39.472 -17.124 
		\Hc 45.074 -16.923 50.543 -18.323 55.751 -20.275 \Hc 58.297 -21.23 60.793 -22.316 63.256 -23.468 
		\Hm -18.929 64.9 \Hc -16.876 60.93 -14.559 57.097 -11.993 53.437 
		\Hc -7.183 46.577 -1.516 40.327 4.751 34.772 \Hc 8.497 31.452 12.462 28.365 16.656 25.63 
		\Hc 18.849 24.2 21.108 22.867 23.445 21.684 \Hc 28.464 19.143 33.81 17.326 39.472 17.124 
		\Hc 45.074 16.923 50.543 18.323 55.751 20.275 \Hc 58.297 21.23 60.793 22.316 63.256 23.468 
		\Hm -21.279 -64.144 \Hc -18.108 -57.432 -14.197 -51.089 -9.661 -45.214 
		\Hc -6.944 -41.696 -4.014 -38.344 -0.924 -35.15 \Hc 2.364 -31.753 5.832 -28.53 9.447 -25.483 
		\Hc 12.395 -22.999 15.442 -20.626 18.607 -18.422 \Hc 20.681 -16.978 22.807 -15.604 25.011 -14.365 
		\Hc 27.111 -13.185 29.289 -12.119 31.571 -11.339 \Hc 33.89 -10.545 36.316 -10.08 38.772 -10.125 
		\Hc 42.508 -10.193 46.115 -11.391 49.515 -12.859 \Hc 51.448 -13.694 53.337 -14.629 55.203 -15.605 
		\Hc 58.256 -17.203 61.25 -18.914 64.224 -20.654 
		\Hm -21.279 64.144 \Hc -18.108 57.432 -14.197 51.089 -9.661 45.214 
		\Hc -6.944 41.696 -4.014 38.344 -0.924 35.15 \Hc 2.364 31.753 5.832 28.53 9.447 25.483 
		\Hc 12.395 22.999 15.442 20.626 18.607 18.422 \Hc 20.681 16.978 22.807 15.604 25.011 14.365 
		\Hc 27.111 13.185 29.289 12.119 31.571 11.339 \Hc 33.89 10.545 36.316 10.08 38.772 10.125 
		\Hc 42.508 10.193 46.115 11.391 49.515 12.859 \Hc 51.448 13.694 53.337 14.629 55.203 15.605 
		\Hc 58.256 17.203 61.25 18.914 64.224 20.654 
		\Hm -24.575 -62.82 \Hc -22.79 -58.465 -20.716 -54.231 -18.361 -50.156 
		\Hc -15.971 -46.02 -13.295 -42.054 -10.415 -38.244 \Hc -7.083 -33.837 -3.48 -29.643 0.221 -25.543 
		\Hc 2.648 -22.855 5.12 -20.207 7.552 -17.524 \Hc 9.128 -15.785 10.689 -14.031 12.171 -12.212 
		\Hc 13.136 -11.028 14.069 -9.815 14.922 -8.547 \Hc 16.628 -6.011 18.102 -3.127 18.102 0 
		\Hm -24.575 62.82 \Hc -22.79 58.465 -20.716 54.231 -18.361 50.156 
		\Hc -15.971 46.02 -13.295 42.054 -10.415 38.244 \Hc -7.083 33.837 -3.48 29.643 0.221 25.543 
		\Hc 2.648 22.855 5.12 20.207 7.552 17.524 \Hc 9.128 15.785 10.689 14.031 12.171 12.212 
		\Hc 13.136 11.028 14.069 9.815 14.922 8.547 \Hc 16.628 6.011 18.102 3.127 18.102 0 
		\Hm 53.771 0 \Hc 53.771 -1.411 54.131 -2.793 54.707 -4.075 
		\Hc 55.827 -6.571 57.751 -8.839 59.64 -10.791 \Hc 61.481 -12.693 63.464 -14.455 65.492 -16.154 
		\Hm 53.771 0 \Hc 53.771 1.411 54.131 2.793 54.707 4.075 
		\Hc 55.827 6.571 57.751 8.839 59.64 10.791 \Hc 61.481 12.693 63.464 14.455 65.492 16.154 
		\Hm -26.391 -62.165 \Hc -24.8 -57.913 -22.945 -53.761 -20.825 -49.746 
		\Hc -18.756 -45.828 -16.438 -42.045 -13.94 -38.386 \Hc -11.016 -34.104 -7.846 -29.998 -4.616 -25.944 
		\Hc -2.487 -23.272 -0.33 -20.622 1.753 -17.913 \Hc 3.11 -16.148 4.436 -14.356 5.662 -12.496 
		\Hc 8.115 -8.772 10.325 -4.57 10.325 0 
		\Hm -26.391 62.165 \Hc -24.8 57.913 -22.945 53.761 -20.825 49.746 
		\Hc -18.756 45.828 -16.438 42.045 -13.94 38.386 \Hc -11.016 34.104 -7.846 29.998 -4.616 25.944 
		\Hc -2.487 23.272 -0.33 20.622 1.753 17.913 \Hc 3.11 16.148 4.436 14.356 5.662 12.496 
		\Hc 8.115 8.772 10.325 4.57 10.325 0 
		\Hm 59.219 0 \Hc 59.219 -5.125 62.77 -9.756 66.121 -13.336 
		\Hm 59.219 0 \Hc 59.219 5.125 62.77 9.756 66.121 13.336 
		\Hm -28.609 -61.193 \Hc -27.229 -57.008 -25.608 -52.903 -23.736 -48.913 
		\Hc -21.957 -45.121 -19.952 -41.438 -17.784 -37.854 \Hc -15.253 -33.671 -12.498 -29.632 -9.719 -25.611 
		\Hc -7.901 -22.979 -6.07 -20.353 -4.342 -17.66 \Hc -3.236 -15.937 -2.171 -14.185 -1.211 -12.376 
		\Hc 0.83 -8.534 2.4 -4.406 2.4 0 
		\Hm -28.609 61.193 \Hc -27.229 57.008 -25.608 52.903 -23.736 48.913 
		\Hc -21.957 45.121 -19.952 41.438 -17.784 37.854 \Hc -15.253 33.671 -12.498 29.632 -9.719 25.611 
		\Hc -7.901 22.979 -6.07 20.353 -4.342 17.66 \Hc -3.236 15.937 -2.171 14.185 -1.211 12.376 
		\Hc 0.83 8.534 2.4 4.406 2.4 0 
		\Hm 64.093 -0 \Hc 64.093 -3.207 65.232 -6.237 66.852 -8.962 
		\Hm 64.093 0 \Hc 64.093 3.207 65.232 6.237 66.852 8.962 
		\Hm -31.117 -59.864 \Hc -29.943 -55.64 -28.545 -51.479 -26.9 -47.415 
		\Hc -25.401 -43.715 -23.698 -40.101 -21.846 -36.566 \Hc -19.714 -32.499 -17.383 -28.544 -15.062 -24.583 
		\Hc -13.578 -22.051 -12.098 -19.513 -10.731 -16.914 \Hc -7.962 -11.651 -5.607 -6.046 -5.607 -0 
		\Hm -31.117 59.864 \Hc -29.943 55.64 -28.545 51.479 -26.9 47.415 
		\Hc -25.401 43.715 -23.698 40.101 -21.846 36.566 \Hc -19.714 32.499 -17.383 28.544 -15.062 24.583 
		\Hc -13.578 22.051 -12.098 19.513 -10.731 16.914 \Hc -7.962 11.651 -5.607 6.046 -5.607 0 
		\Hm -33.761 -58.47 \Hc -32.815 -54.157 -31.665 -49.888 -30.27 -45.697 
		\Hc -29.038 -41.998 -27.614 -38.366 -26.046 -34.797 \Hc -24.319 -30.869 -22.416 -27.024 -20.544 -23.165 
		\Hc -19.455 -20.919 -18.378 -18.665 -17.39 -16.373 \Hc -15.133 -11.14 -13.38 -5.756 -13.38 -0 
		\Hm -33.761 58.47 \Hc -32.815 54.157 -31.665 49.888 -30.27 45.697 
		\Hc -29.038 41.998 -27.614 38.366 -26.046 34.797 \Hc -24.319 30.869 -22.416 27.024 -20.544 23.165 
		\Hc -19.455 20.919 -18.378 18.665 -17.39 16.373 \Hc -15.133 11.14 -13.38 5.756 -13.38 0 
		\Hm -64.826 18.645 \Hc -61.587 12.893 -59.745 6.63 -59.745 0 
		\Hm -64.826 -18.645 \Hc -61.587 -12.893 -59.745 -6.63 -59.745 -0 
		\Hm -39.765 -54.521 \Hc -39.408 -49.112 -38.933 -43.708 -38.213 -38.334 
		\Hc -37.73 -34.724 -37.13 -31.132 -36.415 -27.561 \Hc -35.808 -24.526 -35.117 -21.509 -34.429 -18.491 
		\Hc -33.62 -14.94 -32.821 -11.381 -32.31 -7.773 \Hc -31.945 -5.198 -31.734 -2.602 -31.734 0 
		\Hm -39.765 54.521 \Hc -39.408 49.112 -38.933 43.708 -38.213 38.334 
		\Hc -37.73 34.724 -37.13 31.132 -36.415 27.561 \Hc -35.808 24.526 -35.117 21.509 -34.429 18.491 
		\Hc -33.62 14.94 -32.821 11.381 -32.31 7.773 \Hc -31.945 5.198 -31.734 2.602 -31.734 0 
		\Hm -60.54 29.755 \Hc -58.383 28.814 -55.776 27.967 -53.431 28.659 
		\Hc -51.15 29.333 -49.68 31.338 -48.679 33.385 \Hc -47.53 35.737 -46.821 38.411 -46.279 40.962 
		\Hc -45.61 44.11 -45.172 47.305 -44.818 50.502 
		\Hm -60.54 -29.755 \Hc -58.383 -28.814 -55.776 -27.967 -53.431 -28.659 
		\Hc -51.15 -29.333 -49.68 -31.338 -48.679 -33.385 \Hc -47.53 -35.737 -46.821 -38.411 -46.279 -40.962 
		\Hc -45.61 -44.11 -45.172 -47.305 -44.818 -50.502 
	}
	\def\HIcritical{%
		\Hm -22.547 -63.698 \Hc -19.857 -57.698 -16.59 -51.969 -12.812 -46.588 
		\Hc -4.513 -34.766 6.142 -24.627 17.223 -15.436 \Hc 21.414 -11.96 25.701 -8.6 30.045 -5.318 
		\Hc 32.421 -3.523 34.809 -1.744 37.222 -0 
		\Hm -22.547 63.698 \Hc -19.857 57.698 -16.59 51.969 -12.812 46.588 
		\Hc -4.513 34.766 6.142 24.627 17.223 15.436 \Hc 21.414 11.96 25.701 8.6 30.045 5.318 
		\Hc 32.421 3.523 34.809 1.744 37.222 0 
		\Hm 37.222 -0 \Hl 40.123 -2.097 
		\Hc 42.063 -3.49 44.011 -4.872 45.966 -6.244 \Hc 52.158 -10.589 58.417 -14.837 64.716 -19.025 
		\Hm 37.222 0 \Hl 40.123 2.097 
		\Hc 42.063 3.49 44.011 4.872 45.966 6.244 \Hc 52.158 10.589 58.417 14.837 64.716 19.025 
		\Hm -62.848 24.513 \Hc -57.664 19.308 -52.873 13.586 -49.49 7.029 
		\Hc -48.322 4.764 -47.345 2.413 -46.528 0 
		\Hm -62.848 -24.513 \Hc -57.664 -19.308 -52.873 -13.586 -49.49 -7.029 
		\Hc -48.322 -4.764 -47.345 -2.413 -46.528 -0 
		\Hm -46.528 0 \Hl -46.337 0.583 
		\Hl -45.953 1.838 \Hc -45.49 3.419 -45.1 5.022 -44.77 6.637 
		\Hc -44.016 10.329 -43.568 14.078 -43.252 17.831 \Hc -42.946 21.449 -42.763 25.077 -42.625 28.705 
		\Hc -42.322 36.705 -42.228 44.713 -42.153 52.717 
		\Hm -46.528 -0 \Hl -46.337 -0.583 
		\Hl -45.953 -1.838 \Hc -45.49 -3.419 -45.1 -5.022 -44.77 -6.637 
		\Hc -44.016 -10.329 -43.568 -14.078 -43.252 -17.831 \Hc -42.946 -21.449 -42.763 -25.077 -42.625 -28.705 
		\Hc -42.322 -36.705 -42.228 -44.713 -42.153 -52.717 
	}
	\def\HImarkers{%
		\HBmark{-46.5278}{0.0000}{0}
		\HBmark{37.2222}{0.0000}{0}
	}
	
	\resizebox{\dimexpr\linewidth-.1pt\relax}{!}{\HBthird}\par
	\setlength{\abovecaptionskip}{8pt}%
	\caption{Level curves of $h_b$.}
	\label{fig:hb-contours}
\end{figure}
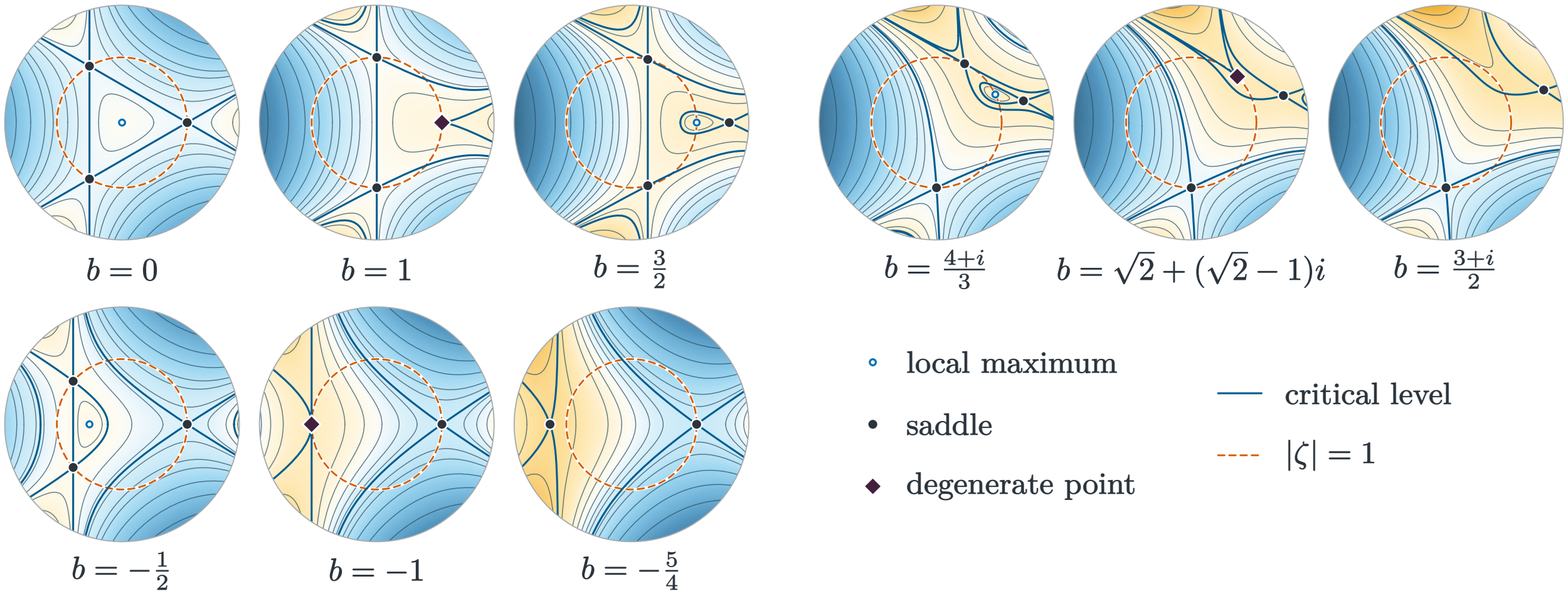

	\begin{lemma}
		\label{lem:trace} Let $b \in \mathbb C$.
		\begin{enumerate}
			\item If $b \in \mathcal D$, choose $U \in \SU(3)$ with trace $b$. A point $\zeta \in \C$ is a critical point of $h_b$ if and only if $\zeta=b$ or $\zeta$ is an eigenvalue of $U$.
			\item If $b \notin \mathcal D$, then $h_b$ has exactly two critical points, one at $b$ and one on the unit circle $S^1$.
		\end{enumerate}
		For every $b \in \C$ at least one critical point of $h_b$ is nondegenerate. Every critical point of $h_b$ is nondegenerate if and only if $b \notin \partial \mathcal{D} \cup S^1$.
	\end{lemma}
	
	\begin{proof}
		The critical point equation for $h_b$ gives
		\begin{equation}\label{eq:hbcrit}
			\overline{\zeta(\zeta-b)}=\zeta-b.
		\end{equation}
		Taking absolute values, we must have $\zeta=b$ or $\lvert \zeta \rvert=1$. For $\zeta$ on the unit circle, we have
		$\overline{\zeta}=1/\zeta$, so the critical point equation becomes
		\begin{equation*}
			p_{b}(\zeta)=\zeta^{3}-b\zeta^{2}+\bar b\zeta-1=0.
		\end{equation*}
		Statements (1) and (2) then follow from the discussion above.
		
		The Hessian determinant of $h_{b}$ is $1-\lvert 2 \zeta - b \rvert^{2}$. At
		$\zeta = b$ this is $1-|b|^{2}$. For a critical point $\lambda\in S^{1}$, using
		$\overline{\lambda-b}=\lambda(\lambda-b)$, we get
		\begin{equation*}
			1-|2\lambda-b|^{2}=(b-\lambda)p_{b}'(\lambda).
		\end{equation*}
		Thus a critical point $\lambda \neq b$ is degenerate if and only if it is a repeated root of $p_b.$ It follows that every critical point of $h_b$ is nondegenerate if and only if  $b \notin \partial \mathcal{D} \cup S^1.$ 
		
		Finally, if $\lvert b \rvert = 1$, then $p_{b}(\zeta) = (\zeta - b)(\zeta^{2} + \overline{b})$. At least one root
		of the second factor differs from $b$ and hence gives a nondegenerate
		critical point.
	\end{proof}
	
	For $b$ away from the two curves $\partial \mathcal{D}$ and $S^1 \subset \C$, $h_{b}$ has four critical points if $b$ lies inside $\mathcal{D}$ and two if $b$ lies outside. On the curves there are three distinct critical points, except at the cusps of $\mathcal{D}$ and the points of tangency between $\partial \mathcal{D}$ and $S^1$, where there are two.
	
	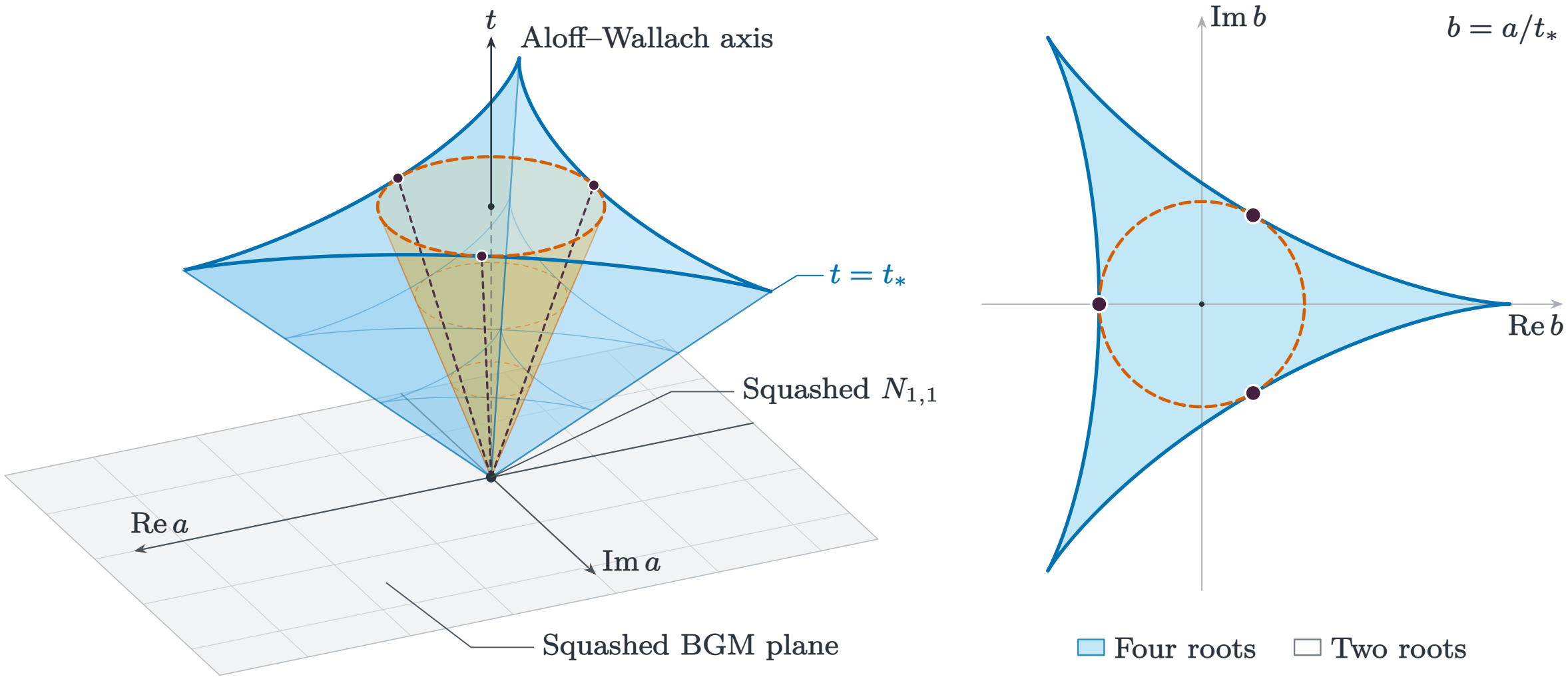
\begin{figure}[!tb]
		\centering
		\begin{tikzpicture}[x=1cm, y=1cm, line join=round, line cap=round]
			\path[use as bounding box] (0,0) rectangle (16.17,7.36); \obliqueview\sectionview\figurekey
		\end{tikzpicture}
		\caption{The bifurcation diagram for the quadratic part of  \eqref{eq:nicefcritexpand}.}
		\label{fig:trace}
	\end{figure}
	
	\begin{proof}[Proof of Theorem~\ref{thm:bifurcation}]
		Let $r = \lvert a \rvert + t.$ First, observe that every small solution of  \eqref{eq:nicefcritexpand} satisfies
		$\lvert z \rvert \leq 2r$. Indeed, if $\lvert z \rvert > 2r$, then
		\begin{equation*}
			\big|\overline{z(z-a)}-t(z-a)\big|\ge (|z|-t)|z-a|\ge\tfrac14|z|^{2},
		\end{equation*}
		whereas $R=O(|z|^{3})$. In particular, the origin $z = 0$ is an isolated critical point when $s=0$.
		
		For $s \neq 0,$ define $A, T, Z$ by $(a,t,z) = (rA,rT,rZ).$ Thus the direction of $(a,t)$ is represented by a point in the compact set
		\begin{equation*}
			\left\lbrace (A,T) \in \C \times \R \mid \lvert A \rvert + T = 1, T \geq 0 \right\rbrace.
		\end{equation*}
		 Dividing the critical point equation \eqref{eq:nicefcritexpand} by $r^{2}$ gives
		\begin{equation*}
			\overline{Z(Z-A)}-T(Z-A)+O(r)=0,
		\end{equation*}
		where the error is $O(r)$ in $C^1$ on $\lvert Z \rvert \leq 2,$ uniformly in $(A,T)$. For $T>0,$ the limiting
		equation as $r \to 0$ is the critical point equation \eqref{eq:hbcrit} for $h_b$ with $b=A/T$ and $\zeta=Z/T$. For $T=0,$ the limiting equation has two simple roots $0$ and $A$.
		
		By Lemma \ref{lem:trace}, the limiting equation has at least one simple root in every direction. Thus, by compactness and the implicit function theorem, $f_s$ has a nondegenerate critical point for every sufficiently small $s \neq 0.$ At $s = 0,$ the leading term of the critical point equation is $\overline{z}^2,$ which has degree $-2,$ so for small nonzero $s$ there must be at least one extra critical point in addition to the nondegenerate one just described. 
		
		The bound $\lvert z \rvert \leq 2r$ gives $\lvert u \rvert = O(\lvert x \rvert + \varepsilon^2)$. Since $w_{0,\varepsilon}(0) = 0,$ smooth dependence in Theorem \ref{thm:transverseLS} gives
		\begin{equation*}
			\lVert \psi - \chi_s \rVert_{C^m} = \lVert J_s \Psi(u) + w_s(J_s \Psi(u)) \rVert_{C^m} \leq C_m\left( \lvert u \rvert + \lvert x \rvert \right).
		\end{equation*}
		This proves (1).
		
		Next, on any compact set of directions for which all roots of the limiting equation are simple, the number of roots is unchanged for $r$ sufficiently small, again by compactness and the implicit function theorem. Taking $A = b / (1 + \lvert b \rvert),$ $T = 1/(1 + \lvert b \rvert)$ for $b \in K$ gives (2).
		
		Finally, for (3), take any $0 < c < 1/3.$ On the compact set of directions with $T \leq c \lvert A \rvert,$ either $T = 0$ or $\lvert A / T \rvert > 3.$ In either case the limiting equation has exactly two simple roots by Lemma \ref{lem:trace}, since the deltoid $\mathcal{D}$ is a subset of the closed disc of radius $3.$  
	\end{proof}
	
	On the squashed BGM plane $t=0$, the two critical points for $a\ne0$ are $z = 0$ and $z = a+O(|a|^{2})$. On the Aloff--Wallach axis $a=0$, the four critical points for $t>0$
	are $z=0$ and $z=t\omega^{j}+O(t^{2})$, $j=0,1,2$. In both cases $z=0$ gives the previously known reference structure $\chi_{s}$. By \eqref{eq:leftweylact} the left Weyl
	group permutes the three nonzero solutions on the Aloff--Wallach axis transitively.
	
	\subsection{Metrics on the smooth quotients}
	\label{ssect:smoothquotients}
	
	We now consider parameters $s = (x,\varepsilon)$ for which the flow of $X_s$ generates a free circle action on $\SU(3).$ 
	
	Let $h = (1-\varepsilon, 1 + \varepsilon, -2).$ The flow of $X_s$ acts on an element $g \in \SU(3)$ as
	\begin{equation}\label{eq:Xsflowact}
		\exp(\rho A_x) g \exp(\rho H_{\varepsilon}) = \begin{bmatrix}
			e^{i \rho(x_1 + h_1)} g_{11} & e^{i \rho(x_1 + h_2)} g_{12} & e^{i \rho(x_1 + h_3)} g_{13} \\
			e^{i \rho(x_2 + h_1)} g_{21} & e^{i \rho(x_2 + h_2)} g_{22} & e^{i \rho(x_2 + h_3)} g_{23} \\
			e^{i \rho(x_3 + h_1)} g_{31} & e^{i \rho(x_3 + h_2)} g_{32} & e^{i \rho(x_3 + h_3)} g_{33}
		\end{bmatrix},
	\end{equation}
	so the flow is periodic if and only if each of $x_1, x_2, x_3, \varepsilon$ are rational. In this case, let $2 \pi m$ denote the least positive period of the flow, so that $n_{ij} = m (x_i + h_j)$ is an integer for each $1 \leq i, j \leq 3,$ and the action
	\begin{equation*}
		\lambda \cdot (g_{ij}) = (\lambda^{n_{ij}} g_{ij}), \quad \lambda \in S^1 \subset \C
	\end{equation*}
	 is effective. This action is free if and only if $\gcd(n_{i1},n_{j2}) = 1$ for all $i \neq j.$
	 
	For the rest of \S\ref{ssect:smoothquotients} we shall assume the circle action generated by $X_s$ is free and periodic, so $E_s$ is a smooth Eschenburg space. Every solution in Theorem~\ref{thm:bifurcation} descends to a
	nearly parallel $\G_{2}$-structure on $E_{s}$. These structures
	converge smoothly on transverse discs to the squashed structure $\varphi_{0}$ on $N_{1,1}$ as $s\to
	0$. Positive sectional curvature and properness are local, open conditions which
	hold for $(N, \varphi_{0})$ \cite{Bar,FKMS,Wilking}. Thus, for all sufficiently
	small $s$, the quotient metrics have positive sectional curvature and the
	nearly parallel $\G_2$-structures are proper. Their sectional curvature pinching ratio tends
	to that of the squashed metric, namely $1/37$ \cite{Puttmann}.
	
	\subsubsection{Isometries}
	
	For $u$ near $0$ in $W$, let $g_{s,u}$ be the transverse metric associated to
	the $4$-form
	\begin{equation*}
		\Phi_{s}\pi^{*}\bigl(\chi_{s}+J_{s}\Psi(u)+w_{s}(J_{s}\Psi(u))\bigr)
	\end{equation*}
	of \eqref{eq:reducedfunction}, and let $g_{s,u}$ also denote the induced metric on
	$E_{s}$. Recall that $\mathrm{U}(2)<\SU(3)$ is the
	subgroup preserving the span of $e_3 = (0,0,1)$.
	
	\begin{proposition}
		\label{prop:isometries} Suppose $s=(x,\varepsilon)$ is sufficiently small and
		the flow $X_s$ induces a free circle action. For critical points $u,v$ of $f_{s}$ sufficiently
		close to the origin, we have
		\begin{equation}
			\label{eq:isometrycriterion}(E_{s},g_{s,u})\: \text{ is isometric to }(E_{s},g_{s,v}) \quad\Longleftrightarrow
			\quad v=\sigma u\ \text{for some }\sigma\in\mathrm{S}_{3}\text{ such that }
			\sigma x=x.
		\end{equation}
		The identity component of the isometry group of $(E_{s},g_{s,u})$ is induced
		by the action on $P$ of the group
		\begin{equation*}
			K_{s,u}=C_{\SU(3)}(A_{x},A_{u})\times C_{\mathrm{U}(2)}(H_{\varepsilon}),
		\end{equation*}
		where $C_{\SU(3)}(A_{x},A_{u})$ denotes the common centralizer of the pair $(A_x,A_u)$ with respect to the adjoint action and an element $(h_{L},h_{R}) \in K_{s,u}$ acts on $\SU(3)$ via
		$(h_{L},h_{R}) \cdot g=h_{L}gh_{R}^{-1}$.
	\end{proposition}
	
	\begin{proof}
		The `$\impliedby$' direction of \eqref{eq:isometrycriterion} follows from the left Weyl
		action \eqref{eq:leftweylact}. Conversely, suppose $f: (E_s, g_{s,u}) \to (E_s, g_{s,v})$ is an isometry. We will use the volumes of three naturally defined associative submanifolds of $(E_s,g_{s,u})$ to prove $v = \sigma u$ for some $\sigma \in \mathrm{S}_3$ stabilizing $x.$
		
		Killing vector fields for $(E_s,g_{s,u})$ may be lifted to sections of $E = \ker \theta$ to give vector fields on $P$ commuting with $X_s.$ Since the metrics $g_{s,u}$ converge smoothly to $g_0$ on transverse discs, any sequence of such lifts with unit $C^1$-norm on $P$ has a subsequence converging smoothly to the lift of a nonzero Killing field on $(N,g_0).$ Thus, for $(s,u)$ sufficiently small, we have a $\mathrm{T}^4$-equivariant injection
		\begin{equation}\label{eq:isominject}
			\mathfrak{isom}(E_s,g_{s,u}) \to \mathfrak{isom}(N,g_0).
		\end{equation}
		By Shankar \cite[\S4.8]{ShankarIso}, $\mathfrak{isom}(N,g_0) \cong \mathfrak{su}(3)_{L}\oplus\mathfrak{su}(2)_{R}.$ Thus, if $\mathrm{T}$ denotes the $3$-torus subgroup of $\mathrm{Isom}(E_s,g_{s,u})$ induced by the $\mathrm{T}^4$-action on $P,$ we have that $\mathrm{T}$ is a maximal torus in $\mathrm{Isom}(E_s,g_{s,u}).$ Applying the same argument with $v$ in place of $u,$ we find $\mathrm{T}$ is a maximal torus in $\mathrm{Isom}(E_s,g_{s,v})$ as well. By conjugacy of maximal tori, we may assume $f$ normalizes $\mathrm{T}.$
		
		For $1 \leq i,j \leq 3$, let
		\begin{equation*}
			\begin{aligned}
				F_{ij} &= \left\lbrace [g] \in E_s \mid g \left( \mathrm{span}_\C e_j \right) = \mathrm{span}_\C e_i \right\rbrace \subset E_s \\
				S_{ij} &= \left\lbrace g \in \SU(3) \mid g e_j = e_i \right\rbrace \subset \SU(3).
			\end{aligned}
		\end{equation*}
		For example,
		\begin{equation*}
			\pi_s^{-1}(F_{33}) = \left\lbrace \begin{bmatrix}
				h & 0 \\
				0 & (\det h)^{-1} 
			\end{bmatrix}\mid h \in \mathrm{U}(2) \right\rbrace, \quad S_{33} = \left\lbrace \begin{bmatrix}
			h & 0 \\
			0 & 1 
			\end{bmatrix} \mid h \in \mathrm{SU}(2) \right\rbrace.
		\end{equation*}
		Let $B_k = i (I - 3 e_k \otimes e_k^*) \in \mathfrak{su}(3).$ The $\mathfrak{t}^4$-stabilizer of an element $g \in P$ consists of pairs $(D_L, D_R)$ of diagonal matrices satisfying $D_L g = g D_R,$ so if $g$ has a positive-dimensional stabilizer in $\mathfrak{t}^4,$ $g$ must map some $\mathrm{span}_\C e_j$ to some $\mathrm{span}_\C e_i,$ so $g \in \pi_s^{-1}(F_{ij}).$ Conversely, if $g \in \pi^{-1}_s(F_{ij}),$ its $\mathfrak{t}^4$-stabilizer contains $(B_i,B_j).$ It follows that the closures of the components of the set of two-dimensional $T$-orbits in $E_s$ are exactly the $F_{ij}.$ In particular, $f$ permutes the $F_{ij}.$
		
		 Now, by the explicit form of the action \eqref{eq:Xsflowact}, the restriction of $\pi_s$ to $S_{ij} \cong S^3$ covers $F_{ij}$ with degree $m \lvert x_i + h_j \rvert$. The three $F_{ij}$ having the largest fundamental groups are the $F_{i3},$ whose fundamental groups have order $m(2-x_i).$ It follows that $f(F_{i3}) = F_{\sigma(i) 3}$ for some $\sigma \in \mathrm{S}_3$ fixing $x.$
		 
		 Next, each $F_{i3}$ is a component of the fixed point set of the circle action generated by $(B_i,B_3).$ Since this circle acts by $\G_2$-automorphisms, the $F_{i3}$ are associative submanifolds for the transverse $\G_2$-structure $\varphi_{s,u}.$ Let
		 \begin{equation*}
		 	V_i(s,u) = \int_{S_{i3}} \varphi_{s,u} = m (2 - x_i) \mathrm{Vol}(F_{i3}, g_{s,u}),
		 \end{equation*}
		 a smooth function of $(s,u)$ for $(s,u)$ small. We have $D_u \varphi_{0,0}[y] = \pi^* \gamma_{A_y},$ by \eqref{eq:dual-differential} and \eqref{eq:kernel-coordinate}, and since $g e_3 = e_i$ for $g \in S_{i3},$ the $E_8$-coefficient of $g^{-1} A_y g$ is $-\tfrac{1}{2} y_i.$ It follows from \eqref{eq:AS-form} that
		 \begin{equation*}
		 	D_u V_i(0,0)[y] = \int_{S_{i3}} \pi^* \gamma_{A_y} = - \tfrac{1}{2} y_i V_{i}(0,0).
		 \end{equation*}
		 Thus, by the inverse function theorem, any two of the $V_i(s,u)$ determine $u \in W$ for $s$ small. Since $V_{\sigma(i)}(s,v)=V_{i}(s,u)=V_{\sigma(i)}(s,\sigma u)$ by isometry
		and Weyl equivariance, we have $v=\sigma u$. This proves the `$\implies$' direction of \eqref{eq:isometrycriterion}. In particular, taking $u = v,$ the argument above shows that any isometry normalizing $\mathrm{T}$ permutes the $F_{i3}$ by an element of $\mathrm{S}_3$ stabilizing both $x$ and $u.$
		
		We now prove the second part of the result. By construction, $K_{s,u}$ preserves both $\chi_s$ and $\Psi(u)$. The projections $\Pi_s$ and $p_s$ and the slice gradient preserve $K_{s,u}$-invariance, and hence we may solve the range equation in the $K_{s,u}$-invariant subspace. So, by uniqueness, $K_{s,u}$ acts by isometries. Conversely, let $\alpha$ be a root of $\mathrm{Isom}(E_s,g_{s,u})$ pulled back to $\mathfrak{t}^4.$ By the injection \eqref{eq:isominject}, writing an element of $\mathfrak{t}^4$ as $(A_y,A_z),$ $\alpha(A_y,A_z)$ is either $y_i - y_j$ or $\pm(z_1-z_2).$ Since $\alpha(A_x,-H_{\varepsilon}) = 0,$ we must have $x_i = x_j$ in the first case and $\varepsilon = 0$ in the second. In the first case, the Weyl reflection associated to $\alpha$ must swap $F_{i3}$ and $F_{j3},$ so $u_i = u_j.$ Thus, in either case $\alpha$ is a root of $K_{s,u},$ and we are done.
	\end{proof}
	
	In particular, on the squashed BGM plane $\varepsilon=0$ with $x\ne0$, the two solutions of Theorem \ref{thm:bifurcation} give the squashed BGM metric and a second isometry class, since no	permutation takes $0$ to a nonzero element of $W$. For curvature of the BGM metrics	under squashing, see Dearricott \cite{Dearricott}.
	
	The Lens spaces $F_{ij}$ appearing in the proof of Proposition \ref{prop:isometries} were also considered by Florit and Ziller in their study of isometric circle actions on Eschenburg spaces \cite{FloritZiller}[\S3].
	
	\begin{proof}[Proof of Corollary~\ref{cor:aloffwallach}]
		Take $x=0$ and $\varepsilon=(\ell-k)/(k+\ell)$, so that $E_{s}=N_{k,\ell}$. By uniqueness, the solution $z=t+O(t^{2})$ is fixed by $z\mapsto\bar z$, so $u_{2}=u_{3}$. Thus $K_{s,u}=\mathrm{U}(2)_{L}\times\mathrm{T}^{2}_{R}$ by Proposition~\ref{prop:isometries}, where the left $\mathrm{U}(2)$ preserves the first coordinate line. The defining circle lies in $\mathrm{T}^2_R$, so the action on $N_{k,\ell}$ factors	through $\mathrm{U}(2)\times S^{1}$.
		
		If $(h_{L},h_{R})$ fixes $g\in P$, then $h_{R}=g^{-1}h_{L}g$ preserves the span of $g^{-1}e_{1}$. In particular, taking an element $g$ with all entries in the first row nonzero gives $h_{R}$ scalar, so $h_L = h_R$ and $(h_L,h_R)$ acts trivially on $P$. The generic stabilizer on $P$ is therefore finite, so the principal orbits on $N_{k,\ell}$ have dimension $5$, giving cohomogeneity two.
	\end{proof}
	
	\subsubsection{Eschenburg spaces}
	
	To prove Corollary~\ref{cor:eschenburg}, we will choose a sequence of smooth quotients approaching the Aloff--Wallach axis in the sense that $a/t \to 0,$ while keeping the entries of $x$ distinct. By Theorem \ref{thm:bifurcation} and Proposition \ref{prop:isometries}, we then obtain four non-isometric metrics. In fact, we will see that these four metrics have distinct volumes.
	
	\begin{proof}[Proof of Corollary~\ref{cor:eschenburg}]
		Let $k$ be a positive multiple of $30$ and set
		\begin{equation*}
			n = k^3 + 2, \quad d = k^2, \quad m = n + d/2,
		\end{equation*}
		and take
		\begin{equation*}
			x = \left( 1/m, 0, -1/m \right), \quad \varepsilon = \frac{d}{2m}.
		\end{equation*}
		The weights of the circle action \eqref{eq:Xsflowact} are $n_{ij} = p_i - q_j,$ for
		\begin{equation}
			\label{ann:weights}p=(1,0,-1),\qquad q=(-n,-n-d,2n+d),
		\end{equation}
		and the action is free if and only if $\gcd(n+r,n+d+r') = 1$ for all distinct $r,r' \in \left\lbrace 1, 0, -1 \right\rbrace.$ If a prime divides
		both $n+r$ and $n+d+r'$, then $k^{2}\equiv r-r'$ and $k^{3}\equiv-2-r$ modulo
		this prime. Thus it divides $(2+r)^{2}-(r-r')^{3}\in\{1,2,3,5,8,9\}$, hence $3
		0$ and hence $k$. It would then divide two distinct elements $2+r$ and
		$2+r'$ of $\{1,2,3\}$, a contradiction. This proves freeness.
		
		By the cohomology calculation of Eschenburg \cite{EscCoh,CEZ}, $H^{4}(E_{s}
		;\Z)$ is cyclic of order
		\begin{equation*}
			\bigg|\sum_{i<j}p_{i}p_{j}-\sum_{i<j}q_{i}q_{j}\bigg|=3n^{2}+3nd+d^{2}-1.
		\end{equation*}
		These orders increase strictly with $k$ and are congruent to $2$ modulo $3$.
		Thus the spaces have distinct homotopy types and none is homotopy equivalent
		to a compact homogeneous space \cite[Theorem~3.2]{Shankar}.
		
		Now $\lvert a \rvert$ has order $k^{-3}$ and $t$ has order $k^{-2}$, so $b = a/t \to 0$ as $ k \to \infty$. Thus, for $k$ sufficiently large, Theorem \ref{thm:bifurcation}(2) gives four nearly parallel $\G_2$-structures. Since $A_x$ and $H_\varepsilon$ both have distinct eigenvalues, Proposition \ref{prop:isometries} implies that the four metrics are pairwise non-isometric and have connected isometry group \(\mathrm T^3\), giving cohomogeneity four.
		
		It remains to distinguish the four volumes. The least period of $X_{s}$ is $2
		\pi m$ by freeness. Since $\vartheta_{s}(X_{s})=1$, integration along the fibres
		in \eqref{ann:H-volume} gives, at a critical point $u$ of $f_{s}$,
		\begin{equation}
			\label{ann:quotient-volume}f_{s}(u)=\pi m\Vol(E_{s},g_{s,u}).
		\end{equation}
		With the normalization of \S\ref{ssect:bif-diagram}, the reduced function is $h_b+O(t)$. The critical points of $h_0$ are $0$ and the three cube roots of unity $1,\omega,\omega^2$. Since these are all nondegenerate, we have critical points $\omega^{j-1}+O(k^{-1}),$ $j=1,2,3$ with corresponding critical values
		\begin{equation*}
		\begin{aligned}
			h_b(\omega^{j-1})+O(k^{-2})
			&=-\frac16+\frac{1}{2t}\Re(\bar a\omega^{j-1})+O(k^{-2})\\
			&=-\frac16+\frac{p_j}{4mt}+O(k^{-2}),
		\end{aligned}
		\end{equation*}
		where the last equality follows from the definition of $c: W \to \C$. Since $mt$ has order $k$ and the $p_j$ are distinct, these three critical values are distinct for $k$ sufficiently large. The remaining critical value tends to zero, proving the result.
	\end{proof}
	
	After rescaling to unit volume the scalar curvatures of the four metrics of Corollary \ref{cor:eschenburg} are distinct, since the
	scalar curvature is multiplied by $\Vol(E_{s},g_{s,u})^{2/7}$. As a consequence, these four metrics belong to different connected components of the unit-volume	Einstein moduli space \cite[p.~29]{Anderson}.
	
	\begin{remark}
		Along \eqref{ann:weights} the transverse volume integral tends to
		$2\pi\Vol(N_{1,1},g_{0})$. Thus by \eqref{ann:quotient-volume}, for each of the
		four quotient metrics
		\begin{equation*}
			(n+d/2)\,\Vol(E_{s},g_{s,u}) \to \Vol(N_{1,1},g_{0}).
		\end{equation*}
		The volumes $\Vol(E_{s},g_{s,u})$ tend to zero as $k \to \infty$ while the curvature on a transverse disc approaches that of $g_0$.
	\end{remark}
	
	\section{Concluding remarks}
	
	We finish with some remarks on questions raised by this construction and other
	applications of the proof technique.
	
	\subsection{Deformations of associated objects}
	
	Nearly parallel $\G_{2}$-structures are host to special minimal submanifolds (associative
	submanifolds) and gauge-theoretic objects ($\G_{2}$-instantons). For the
	squashed nearly parallel $\G_{2}$-structure on $N_{1,1}$, compact associative submanifolds
	are constructed in \cite{BM}, and $\G_{2}$-instantons are constructed in
	\cite{BO}. It would be interesting to understand what happens to these objects
	along the branches of Theorem~\ref{thm:bifurcation}.
	
	Another source of associative submanifolds for the nearly parallel $\G_2$-structures considered in this article comes from the work of Russo and Swann on nearly parallel $\G_2$-structures with $\mathrm{T}^3$-symmetry \cite{RussoSwann}, since the structures we construct on smooth quotients are all symmetric under a $\mathrm{T}^3$ action.
	
	\subsection{\texorpdfstring{AC $\mathrm{Spin}(7)$-metrics}{AC Spin(7)-metrics}}
	
	As mentioned in \S\ref{sect:intro}, nearly parallel $\G_{2}$-structures give
	rise to conical $\mathrm{Spin}(7)$-metrics. Thus, nearly parallel $\G_{2}$-structures
	provide model ends for asymptotically conical $\mathrm{Spin}(7)$-metrics. For example,
	the Bryant--Salamon construction \cite{BryantSalamon}, applied to the orbi-spinor
	bundle of $\mathbb{CP}^{2}$, gives a complete orbifold metric asymptotic to the
	cone over the squashed nearly parallel $\G_{2}$-structure on $N_{1,1}$ \cite{CGLP,Fowdar}.
	It would be interesting to know whether the cones over the inhomogeneous
	nearly parallel $\G_{2}$-structures of Corollaries~\ref{cor:eschenburg} and~\ref{cor:aloffwallach}
	arise as the asymptotic cones of complete $\mathrm{Spin}(7)$-manifolds or -orbifolds.
	
	\subsection{\texorpdfstring{Partial $\G_{2}$-structures}{Partial G2-structures}}
	
	In this article, transverse $\G_{2}$-structures are defined with respect to a fixed
	corank-$7$ foliation $(P,\mathcal{F}),$ equivalently a fixed corank-7 integrable
	distribution $K < TP$. Alternatively, one may define a similar notion on a $k+7$-dimensional
	manifold without reference to a fixed distribution as follows.
	
	\begin{definition}
		Let $M$ be a manifold of dimension $k+7$. A \emph{partial $\G_{2}$-structure}
		on $M$ is a $3$-form $\varphi \in \Omega^{3}(M)$ which is pointwise of the form
		$A^{*} \phi,$ where $\phi$ is the standard $3$-form on $\R^{7}$ and $A : T_{p}
		M \to \R^{7}$ is a surjective linear map.
	\end{definition}
	
	Let $(M,\varphi)$ be a partial $\G_{2}$-structure in this sense. Define the kernel
	distribution $K < TM$ by
	\begin{equation*}
		K_{p} = \left\lbrace v \in T_{p}M \mid v \lrcorner \varphi = 0 \right\rbrace.
	\end{equation*}
	The distribution $K$ has rank $k.$ Let $Q$ denote the rank $7$ bundle $TM/K.$ Forms
	on $Q$ may be identified with forms on $M$ annihilating $K.$ In this way,
	$\varphi$ defines a positive $3$-form in $\Gamma(\Lambda^{3} Q^{*}),$ which
	shall also be denoted $\varphi.$ Standard seven-dimensional algebra then gives
	a Riemannian metric $g_{\varphi}\in \Gamma(\mathrm{Sym}^{2} Q^{*})$, an orientation
	$\mathrm{vol}_{\varphi} \in \Gamma(\Lambda^{7} Q^{*})$, a Hodge star operator
	$*_{\varphi}$ and a $4$-form
	$\psi = *_{\varphi}\varphi \in \Gamma(\Lambda^{4} Q^{*})$.
	
	A partial $\G_{2}$-structure may be equivalently thought of as a $\G$-structure
	$\mathcal{B}\to M$, for the group
	\begin{equation*}
		\left\lbrace
		\begin{bmatrix}
			g & A \\
			0 & h
		\end{bmatrix}
		\mid g \in \mathrm{GL}(k,\R), h \in \G_{2}, A \in \operatorname{Hom}(\R^{7},\R
		^{k}) \right\rbrace \cong (\mathrm{GL}(k,\R) \times \G_{2}) \ltimes \operatorname{Hom}
		(\R^{7},\R^{k}).
	\end{equation*}
	The inclusions $\G_{2} < \SO(7) < \mathrm{GL}(7,\R)$ give a chain of subgroups
	\begin{equation*}
		\begin{aligned}
			& (\mathrm{GL}(k,\R) \times \G_{2}) \ltimes \operatorname{Hom}(\R^{7},\R^{k})              \\
			& < (\mathrm{GL}(k,\R) \times \SO(7)) \ltimes \operatorname{Hom}(\R^{7},\R^{k})            \\
			& < (\mathrm{GL}(k,\R) \times \mathrm{GL}(7,\R)) \ltimes \operatorname{Hom}(\R^{7},\R^{k})
		\end{aligned}
	\end{equation*}
	and the invariants of a partial $\G_{2}$-structure may be arranged according to
	the order of their appearance in this sequence. There are interesting
	relationships between the invariants in this sequence. For example, if
	$\varphi$ satisfies $d \varphi = 0$ or $d *_{\varphi}\varphi = 0,$ then it is
	straightforward to show the distribution $K$ is integrable. Indeed, $\varphi$
	and $*_{\varphi}\varphi$ have the same kernel $K$, since contraction with either
	form is injective on each fibre of $Q$. If $\alpha$ denotes whichever of the
	two forms is closed, then for $X,Y\in\Gamma(K)$ Cartan's formula gives
	\begin{equation*}
		[X,Y] \lrcorner \alpha = \mathcal{L}_{X}(Y \lrcorner \alpha)-Y \lrcorner (\mathcal{L}
		_{X}\alpha)=0.
	\end{equation*}
	In particular, if $d\varphi=\tau\psi$ for a nonzero constant $\tau$, then $d\psi
	=0$, so $K$ is integrable. Moreover,
	$\mathcal{L}_{X}\varphi=\tau(X \lrcorner \psi)=0$ for every $X\in\Gamma(K)$, so
	$\varphi$ is transverse for the foliation defined by $K.$ Thus $\varphi$ is a transverse
	nearly parallel $\G_{2}$-structure for the foliation defined by $K$ in the sense
	of Definition \ref{defn:transNPG2}.
	
	We will not pursue the investigation of partial $\G_{2}$-structures further here,
	but we regard the results of this article as giving an indication that these
	are interesting structures with applications to ordinary $\G_{2}$ geometry.
	
	\subsection{Hidden deformations of Einstein metrics}
	
	The underlying technique behind the results in this article (namely, to allow deformations
	varying a foliation) is applicable to other geometric problems, in particular,
	to the deformation theory of Einstein metrics. The situation for the nearly parallel
	deformation theory of the squashed Aloff--Wallach space $N_{1,1},$ where first-order
	deformations exist but all are obstructed, is common in the deformation theory
	of Einstein metrics with positive Einstein constant. Examples include the Einstein
	product metric on $\mathbb{CP}^{2m}\times\mathbb{CP}^{1}$ \cite{Koiso}, the bi-invariant
	metric on $\SU(2m+1)$ for $m\geq 1$ \cite{BHMW}, and the symmetric metric on the
	complex Grassmannian $\mathrm{Gr}_{k}(\C^{n})$ for $n$ odd and $2\leq k\leq n-2$
	\cite{HSS}.
	
	Let us say an Einstein metric $(M,g)$ admits a \emph{hidden deformation} if
	there is a compact manifold $P$ and a non-trivial family of foliations
	$(P, \mathcal{F}_{s})$ for a parameter $s$ such that the leaf space of
	$\mathcal{F}_{0}$ is diffeomorphic to $M$ and each foliation
	$(P,\mathcal{F}_{s})$ admits a transverse Einstein metric $g_{s}$ with
	$g_{0} = \pi^{*}g,$ where $\pi: P \to M$ is the quotient map. Techniques similar
	to those used to prove Theorem \ref{thm:bifurcation} may be applied to prove the
	existence of hidden deformations and bifurcations of known Einstein metrics,
	giving rise to many new Einstein metrics. In the article \cite{BallHidden},
	this construction will be studied systematically for known examples of normal
	homogeneous Einstein metrics.
	
	\subsubsection*{The nearly K\"ahler case}
	
	The deformation theory of the homogeneous nearly K\"ahler metric on the flag manifold
	$\SU(3) / \mathrm{T}^{2}$ parallels that of the squashed nearly parallel structure
	on $N_{1,1}$ \cite{foscoloNKdef}. It is natural then to wonder if the
	technique of this article can be used to prove the existence of new nearly K\"ahler
	metrics on smooth $6$-manifolds. It turns out that, while a bifurcation result
	similar to Theorem \ref{thm:bifurcation} holds among the class of foliations
	of $\SU(3)$ by $2$-parameter subgroups of $\mathrm{T}^{4},$ none of these
	foliations near the foliation defining $\SU(3)/\mathrm{T}^{2}$ has a smooth
	leaf space \cite{ZillerBiquotients}.
	
	\bibliographystyle{amsplain}
	\bibliography{np-bifurcation}
\end{document}